\documentclass[11pt,reqno]{amsart}
\ifdefined\pdfgentounicode
\input{glyphtounicode}
\fi
\usepackage[T1]{fontenc}
\usepackage{lmodern,amssymb,mathtools,microtype}
\usepackage[a4paper,left=28mm,right=28mm,top=28mm,bottom=28mm,
            headheight=14pt,headsep=12pt]{geometry}
\usepackage{needspace,etoolbox}
\usepackage[hidelinks]{hyperref}
\numberwithin{equation}{section}
\allowdisplaybreaks[1]
\newtheorem{theorem}{Theorem}
\newtheorem*{conjecture}{Conjecture}
\newtheorem*{question}{Question}
\newtheorem{proposition}{Proposition}
\newtheorem{lemma}{Lemma}[section]
\newtheorem{corollary}[lemma]{Corollary}
\theoremstyle{remark}
\newtheorem*{remark}{Remark}

\BeforeBeginEnvironment{theorem}{\Needspace{4\baselineskip}}
\BeforeBeginEnvironment{question}{\Needspace{7\baselineskip}}
\BeforeBeginEnvironment{proposition}{\Needspace{4\baselineskip}}
\BeforeBeginEnvironment{lemma}{\Needspace{4\baselineskip}}
\BeforeBeginEnvironment{corollary}{\Needspace{4\baselineskip}}
\DeclareMathOperator{\Kl}{Kl}
\newcommand{\dd}{\,\mathrm{d}}
\renewcommand{\Re}{\operatorname{Re}}
\newcommand{\1}{\mathbf 1}

\makeatletter
\newcommand{\lowerequationtag}[1]{%
  \let\savedtagform@\tagform@
  \def\tagform@##1{\raisebox{-#1}{\savedtagform@{##1}}}}
\renewcommand{\subsection}{\Needspace{4\baselineskip}%
  \@startsection{subsection}{2}{\z@}%
  {.95\baselineskip plus .25\baselineskip minus .15\baselineskip}%
  {.45\baselineskip}{\normalfont\bfseries}}
\@ifundefined{subjclassname@2020}{%
  \@namedef{subjclassname@2020}{2020 Mathematics Subject Classification}}{}
\makeatother
\title[Signs of Kloosterman sums]{Signs of Kloosterman sums on squarefree moduli\\
with at most three prime factors}
\author{Guang Hu}
\address[Guang Hu]{School of Mathematics, Shandong University, 27 Shanda
Nanlu, Jinan, Shandong, P.~R.~China; Institute of Algebra, Dresden
University of Technology, 01069 Dresden, Germany}
\email{huguang@mail.ustc.edu.cn}
\author{Jinghai Liu}
\address[Jinghai Liu]{Data Science Institute, Shandong University,
Jinan 250100, Shandong, China}
\email{jinghail35@gmail.com}
\author{Yu Zhang}
\address[Yu Zhang]{School of Mathematics and Statistics, Huaiyin Normal
University, Huai'an, Jiangsu 223300, People's Republic of China}
\email{yzhang@hytc.edu.cn}
\date{}
\hypersetup{
 pdftitle={Signs of Kloosterman sums on squarefree moduli with at most three prime factors},
 pdfauthor={Guang Hu, Jinghai Liu, Yu Zhang}
}

\begin{document}
\begin{abstract}
Let $\mu$ be the M\"obius function, $\omega(n)$ be the number of distinct
prime factors of $n$, and $\Kl(1;n)$ be the normalized Kloosterman sum.
For all sufficiently large $X$ and each $\sigma\in\{-1,1\}$, we prove that
\[
 \#\{n\in\mathbb Z\cap(X,2X] : \mu^2(n)=1,\ \omega(n)\le3,\
     \sigma\Kl(1;n)>0\}\gg\frac{X}{\log X}.
\]
Using a quadratic divisor weight and marginal Sato--Tate laws, we obtain
a lower bound for the first absolute moment of the weighted Kloosterman sums
over moduli with two or three prime factors. Second-moment estimates
and a Fourier representation of the limiting weight show that the total
contribution from moduli with at least four prime factors is smaller than
this lower bound. Cancellation in the weighted sum then gives the result
for both signs.
\end{abstract}
\maketitle

\section{Introduction}

Kloosterman sums were introduced by Kloosterman~\cite{Kloosterman1926}
in his study of the representation of large positive integers by diagonal
quadratic forms in four variables.
For $n\ge2$, put $e_n(t)=\exp(2\pi\mathrm{i}t/n)$. For
$x\in(\mathbb Z/n\mathbb Z)^\times$, let $\bar x$ be the unique residue
class modulo $n$ satisfying
\[
 x\bar x\equiv1\pmod n.
\]
For $b\in\mathbb Z$ define
\[
 \Kl(b;n)=\frac1{\sqrt n}\sum_{x\in(\mathbb Z/n\mathbb Z)^\times}
                      e_n(x+b\bar x).
\]
In particular, we set $\Kl(b;1)=1$. Write $\mathbb P$ for the set of primes. For a nonzero integer $b$ and
$p\in\mathbb P$ with $p\nmid b$, Weil's bound \cite[(1.1)]{FM2007}
gives a unique angle $\theta_p(b)\in[0,\pi]$ such that
$\Kl(b;p)=2\cos\theta_p(b)$. Katz~\cite{Katz1980}
conjectured that, for each fixed $b$,
these angles are equidistributed with respect to the Sato--Tate measure
as $p$ varies.

\begin{conjecture}[Katz]
For every nonzero integer $b$ and every interval $I\subseteq[0,\pi]$,
\begin{equation}\label{eq:katz-equidistribution}
 \lim_{X\to\infty}
 \frac{\#\{p\in\mathbb P:p\le X,\ p\nmid b,\ \theta_p(b)\in I\}}
      {\#\{p\in\mathbb P:p\le X,\ p\nmid b\}}
 =\frac2\pi\int_I\sin^2 t\dd t.
\end{equation}
\end{conjecture}

Katz also posed the following question concerning the signs of these sums.

\begin{question}[Katz {\cite[Question~1.2.5.1]{Katz1980}}]
For each fixed nonzero integer $b$, does the limit
\[
 \lim_{X\to\infty}
 \frac{\#\{p\in\mathbb P:p\le X,\ p\nmid b,\ \Kl(b;p)>0\}}
      {\#\{p\in\mathbb P:p\le X,\ p\nmid b\}}
\]
exist? If so, is it equal to $1/2$?
\end{question}

For each fixed nonzero $b$, Katz's conjecture predicts that the limit in
the question above exists and equals $1/2$. To see why, recall that
$\Kl(b;p)=2\cos\theta_p(b)$. Angles in $[0,\pi/2)$ give positive sums,
and angles in $(\pi/2,\pi]$ give negative sums. Each interval has
Sato--Tate measure $1/2$. Thus, when $b=1$,
\eqref{eq:katz-equidistribution} predicts that each sign occurs for half
of the primes in the limit:
\begin{equation}\label{eq:katz-sign-density}
 \lim_{X\to\infty}
 \frac{\#\{p\in\mathbb P:p\le X,\ \sigma\Kl(1;p)>0\}}
      {\#\{p\in\mathbb P:p\le X\}}
 =\frac12
 \qquad (\sigma\in\{-1,1\}).
\end{equation}
However, even for $b=1$, no unconditional proof is known that $\Kl(1;p)$ takes
each sign infinitely often as $p$ runs through the primes (see \cite{XLII}).

Let $\mu$ be the M\"obius function and $\omega(n)$ be the number of distinct
prime factors of $n$. For each integer $r\ge1$, put
\[
 \mathcal P_r=\{n\in\mathbb Z_{\ge2}:\mu^2(n)=1,\ \omega(n)\le r\}.
\]
The first significant progress was made by Fouvry and Michel
\cite[Theorems~1.2 and 1.3]{FM2007}, who proved that, for
all sufficiently large $X$ and each $\sigma\in\{-1,1\}$,
\begin{equation}\label{eq:history-fm}
 \#\{n\in\mathcal P_{23}\cap(X,2X]:\sigma\Kl(1;n)>0\}
 \gg \frac{X}{\log X}.
\end{equation}

Sivak-Fischler \cite[Theorem~1.4]{SF2009} and
Matom\"aki \cite[Theorem~1.1]{Mat2011} proved that the same lower bound
holds for squarefree moduli with at most $18$ and $15$ prime factors,
respectively.

Xi \cite[Theorem~1]{Xi2015} showed that \eqref{eq:history-fm} also
holds for squarefree moduli with at most $10$ prime factors. In
a subsequent work \cite{Xi2018}, with a revised proof in
\cite[Theorem~1.1]{Xi2022}, he showed that, for all sufficiently large
$X$, each sign occurs for $\gg X/\log X$ squarefree moduli $n\le X$
with at most $7$ prime factors.

Drappeau and Maynard \cite[Corollary~1.3]{DM2019} showed that if there
exist primitive real Dirichlet characters $\chi$ of arbitrarily large
conductor $q$ for which $L(1,\chi)\log q$ is sufficiently small, then
$\Kl(1;n)$ takes both signs infinitely often as $n$ ranges over products
of two distinct primes. The recent results announced by OpenAI~\cite{OpenAI2026}
and discussed by Banks~\cite{Banks2026} do not show that the condition in
Drappeau and Maynard's Corollary~1.3 is met.

Zhang and Zhong \cite[Theorem~1.2]{ZZ2026} proved that
$\Kl(1;n)$ changes sign infinitely often on squarefree moduli with at
most $6$ prime factors. Xiao \cite[Theorem~1.1]{Xiao2026} showed that,
for all sufficiently large $X$, each sign occurs for $\gg X/\log X$
squarefree moduli $n\in(X,2X]$ with at most $5$ prime factors.

More recently, Xiao and Li \cite[Theorem~1.1]{XLII} obtained the same lower bound for
squarefree moduli with at most $4$ prime factors. They used the Selberg
sieve weight $L_R(n)^2$, where
\[
 L_R(n)=\sum_{\substack{d\mid n\\d\le R}}\mu(d)
 \left(\frac{\log(R/d)}{\log R}\right)^2
\]
and
\[
 R=X^{1/4+o(1)}.
\]
In their proof, moduli with $2$ or $3$ prime factors supplied the lower
bound, and they estimated separately the contribution from moduli with
at least $5$ prime factors.

In this paper, we start from the observation that $L_R(n)\ge0$ whenever
$n\in\mathcal P_3$ and $1<R<n$. This allows us to use the divisor sum
itself without squaring it. Fix a sufficiently small $\epsilon>0$, and
let $\theta=\theta(\epsilon)$ be the exponent defined below in \eqref{eq:scales}.
For $X\ge2$, we use the divisor sum $L_R(n)$ above to form the weight
\begin{equation}\label{eq:intro-sieve-weight}
 W_{X,\epsilon}(n)=\1_{P^-(n)>X^\epsilon}L_R(n),
 \qquad R=X^\theta.
\end{equation}
Here $P^-(n)$ denotes the least prime factor of $n$.

Expanding $L_R(n)^2$ gives pairs of divisors $d_1,d_2\le R$ of $n$,
whose least common multiple can be of order $R^2$. With the unsquared sum,
the divisor variable runs only up to $R$, so we can take $\theta$
arbitrarily close to $1/2$ from below.
At the limiting cutoff $R=\sqrt n$, we have $L_{\sqrt n}(n)=0$ for every
squarefree $n$ with $\omega(n)$ even and $\omega(n)\ge4$.
We use this vanishing to prove the following theorem.

\enlargethispage{\baselineskip}
\Needspace{5\baselineskip}
\begin{theorem}\label{thm:main}
For all sufficiently large $X$ and each $\sigma\in\{-1,1\}$,
\[
 \#\{n\in\mathcal P_3\cap(X,2X]:\sigma\Kl(1;n)>0\}
 \gg \frac{X}{\log X}.
\]
\end{theorem}

\begin{remark}
In a recent preprint~\cite{MatXi}, Matom\"aki and Xi independently obtain
a result very similar to ours, using a different method.
\end{remark}

\subsection{Notation and parameters}\label{subsec:notation}

For an integer $k\ge0$, write $[k]=\{1,\ldots,k\}$, with
$[0]=\varnothing$. For $x=(x_1,\ldots,x_k)$ and $J\subseteq[k]$, put
$x_J=\sum_{i\in J}x_i$, with $x_\varnothing=0$. For $t\in\mathbb R$,
write $t_+=\max(t,0)$.

For $x=(x_1,\ldots,x_k)\in\mathbb C^k$, write
$\|x\|_2=(\sum_{i=1}^k|x_i|^2)^{1/2}$. For $x\in\mathbb R^k$ and
$E\subseteq\mathbb R^k$, put
$\operatorname{dist}(x,E)=\inf_{y\in E}\|x-y\|_2$, with
$\operatorname{dist}(x,\varnothing)=\infty$.

For $k\ge1$, let $n=p_1\cdots p_k$ be a product of primes. Its logarithmic
coordinates $a_i=\log p_i/\log n$ satisfy $\sum_{i=1}^k a_i=1$.
For $a\in\mathbb R^k$, define the limiting divisor weight by
\begin{equation}\label{eq:limiting-weight}
 \Delta_k(a)=\sum_{J\subseteq[k]}(-1)^{|J|}(1-2a_J)_+^2.
\end{equation}
If $p_1,\ldots,p_k$ are distinct, then
\[
 L_{\sqrt n}(n)=\Delta_k(a).
\]

For an integer $n>1$, let $P^-(n)$ and $P^+(n)$ denote its least and
greatest prime factors, respectively. Set $P^-(1)=\infty$ and $P^+(1)=1$.
For positive integers $d,e$, write $[d,e]$ for their least common multiple.
For a set $E$, let $\1_E$ denote its indicator function. For $x\in\mathbb R$,
put $\Phi(x)=x_+^2$.

For an open subset $\Omega$ of an affine Euclidean space, let
$C_c(\Omega)=C_c(\Omega;\mathbb C)$ denote the space of continuous
complex-valued functions with compact support in $\Omega$. The support is
the closure in $\Omega$ of the nonzero set. For an integer $r\ge1$, the spaces
$C_c^r(\Omega)$ and $C_c^\infty(\Omega)$ consist of functions in
$C_c(\Omega)$ that are $r$ times continuously differentiable and smooth,
respectively.

Fix $g\in C_c^\infty(\mathbb R)$ with $g\ge0$,
$\operatorname{supp}g\subset(1,2)$ and $\int_1^2g(t)\dd t=1$.
For $0<\epsilon<1$, define
\begin{equation}\label{eq:scales}
 \ell_0=\lceil\log^2(1/\epsilon)\rceil,\qquad
 d_\epsilon=4(\ell_0+1)\epsilon,\qquad \theta=\tfrac12-2d_\epsilon .
\end{equation}
Throughout the rest of the paper, we take $\epsilon$ sufficiently small that $d_\epsilon\le1/8$.

For a function $f:\mathbb R\to\mathbb C$ and $b>0$, define the backward
difference by $\nabla_b f(x)=f(x)-f(x-b)$.

\Needspace{8\baselineskip}
\section{Reduction to sieve estimates}\label{sec:reduction}

We reduce the proof of Theorem~\ref{thm:main} to two estimates for
weighted sums of Kloosterman~sums.

\subsection{Sieve weights and sign detection}

For $X\ge2$ and $\sigma\in\{-1,1\}$, write
\[
 N_\sigma(X)=\#\{n\in\mathcal P_3\cap(X,2X]:\sigma\Kl(1;n)>0\}.
\]

We begin with an identity for iterated backward differences.

\begin{lemma}\label{lem:finite-difference}
Let $r\ge0$ be an integer, let $b_1,\ldots,b_r>0$, and let
$f:\mathbb R\to\mathbb C$. For every $x\in\mathbb R$,
\begin{equation}\label{eq:finite-difference}
 \left(\prod_{i=1}^r\nabla_{b_i}\right) f(x)
 =\sum_{J\subseteq[r]}(-1)^{|J|}
       f\left(x-\sum_{i\in J}b_i\right).
\end{equation}
\end{lemma}
\begin{proof}
For $r=0$, both sides of \eqref{eq:finite-difference} equal $f(x)$. Suppose
\eqref{eq:finite-difference} holds for $r\ge0$, all positive $b_i$ and all $f$.
Applying it to $\nabla_{b_{r+1}}f$ gives
\[
 \begin{aligned}
 \left(\prod_{i=1}^{r+1}\nabla_{b_i}\right)f(x)
 &=\sum_{J\subseteq[r]}(-1)^{|J|}
 \left(f\left(x-\sum_{i\in J}b_i\right)
       -f\left(x-\sum_{i\in J}b_i-b_{r+1}\right)\right)\\
 &=\sum_{J\subseteq[r+1]}(-1)^{|J|}
       f\left(x-\sum_{i\in J}b_i\right).
 \end{aligned}
\]
For each $J\subseteq[r]$, the two terms in the summand correspond to
$J$ and $J\cup\{r+1\}$, respectively. This proves
\eqref{eq:finite-difference} by induction.
\end{proof}

Our choice of $\epsilon$ gives $1/4\le\theta<1/2$. For $X\ge2$ and an integer $n\ge1$, define

\begin{equation}\label{eq:weight}
 W_{X,\epsilon}(n)=\1_{P^-(n)>X^\epsilon}L_{X^\theta}(n),
\end{equation}
where
\begin{equation}\label{eq:divisor-weight-definition}
 L_{X^\theta}(n)=\sum_{d\mid n}\mu(d)
     \left(1-\frac{\log d}{\theta\log X}\right)_+^2.
\end{equation}
\Needspace{10\baselineskip}
\begin{lemma}\label{lem:quadratic}
For every integer $n\ge2$, the following statements hold:
\begin{enumerate}
\item[(i)] $|L_{X^\theta}(n)|\le2^{\omega(n)}$.
\item[(ii)] If $\omega(n)\le3$, then
 $0\le W_{X,\epsilon}(n)\le L_{X^\theta}(n)\le2^{\omega(n)}$.
\end{enumerate}
\end{lemma}
\begin{proof}
Write $r=\omega(n)$ and $\{p\in\mathbb P:p\mid n\}=\{p_1,\ldots,p_r\}$,
where $p_1<\cdots<p_r$. Put $b_i=\log p_i/(\theta\log X)>0$ for $1\le i\le r$.
By \eqref{eq:divisor-weight-definition} and
Lemma~\ref{lem:finite-difference},
\begin{equation}\label{eq:divisor-differences}
 \begin{aligned}[b]
 L_{X^\theta}(n)
 &=\sum_{J\subseteq[r]}(-1)^{|J|}
       \Phi\left(1-\sum_{i\in J}b_i\right)\\
 &=\left(\prod_{i=1}^r\nabla_{b_i}\right)\Phi(1).
 \end{aligned}
\end{equation}
For $J\subseteq[r]$, $0\le\Phi(1-\sum_{i\in J}b_i)\le1$.
The first equality in \eqref{eq:divisor-differences} therefore gives
\begin{equation}\label{eq:divisor-weight-bound}
 |L_{X^\theta}(n)|\le\sum_{J\subseteq[r]}1=2^r.
\end{equation}
This proves (i). For (ii), $\Phi'(x)=2x_+$ gives, for $b,c,u>0$,
\begin{equation}\label{eq:fd-bound}
 \begin{aligned}[b]
 \nabla_b\Phi(x)&=2\int_0^b(x-s)_+\dd s,\\
 \nabla_c\nabla_b\Phi(x)&=2\int_0^b\!\int_0^c\1_{s+t<x}\dd t\dd s
                    ,\\
 \nabla_u\nabla_c\nabla_b\Phi(x)&=2\int_0^b\!\int_0^c
                    \1_{x-u\le s+t<x}\dd t\dd s .
 \end{aligned}
\end{equation}
If $r\le3$, \eqref{eq:divisor-differences} and \eqref{eq:fd-bound}
give $L_{X^\theta}(n)\ge0$. Together with \eqref{eq:weight} and
\eqref{eq:divisor-weight-bound}, this yields
\[
 0\le W_{X,\epsilon}(n)\le L_{X^\theta}(n)\le2^r.
\]
\end{proof}

\begin{lemma}[{\cite[(1.1)]{FM2007}}]\label{lem:weil}
For every prime $p$ and integer $b$,
\begin{equation}\label{eq:weil-prime}
 |\Kl(b;p)|\le2.
\end{equation}
\end{lemma}

\begin{lemma}[{\cite[(1.3)]{FM2007}}]\label{lem:kl-multiplicativity}
Let $m,n\ge2$ be coprime integers and let $b\in\mathbb Z$. If
$n\bar n\equiv1\pmod m$ and $m\bar m\equiv1\pmod n$, then
\[
 \Kl(b;mn)=\Kl(b\bar n^{\,2};m)\Kl(b\bar m^{\,2};n).
\]
\end{lemma}

For a squarefree integer $n\ge2$ and $p\mid n$, define $\overline{n/p}$ by
$(n/p)\overline{n/p}\equiv1\pmod p$. Repeated application of
Lemma~\ref{lem:kl-multiplicativity} gives
\begin{equation}\label{eq:kl-factorization}
 \Kl(1;n)=\prod_{p\mid n}\Kl\bigl(\overline{n/p}^{\,2};p\bigr).
\end{equation}
Lemmas~\ref{lem:weil} and~\ref{lem:kl-multiplicativity} give
\begin{equation}\label{eq:squarefree-kl}
 |\Kl(1;n)|\le2^{\omega(n)}.
\end{equation}

For each $X\ge2$, put
\begin{equation}\label{eq:signed-sum-definition}
 \mathcal A_\epsilon(X)=\sum_{n\ge2}t_n
\end{equation}
and
\begin{equation}\label{eq:weighted-term}
 t_n=\mu^2(n)g(n/X)W_{X,\epsilon}(n)\Kl(1;n).
\end{equation}
For an integer $k\ge1$, define
\begin{equation}\label{eq:absolute-layers}
 M_{k,\epsilon}(X)=\frac{\log X}{X}
      \sum_{\substack{n\ge2\\\omega(n)=k}}|t_n|.
\end{equation}

\begin{lemma}\label{lem:sign}
For $X\ge2$ and $\sigma\in\{-1,1\}$,
\begin{equation}\label{eq:criterion}
 128\|g\|_\infty\frac{\log X}{X}N_\sigma(X)
 \ge \sigma\frac{\log X}{X}\mathcal A_\epsilon(X)
       +\sum_{k=1}^3 M_{k,\epsilon}(X)-\sum_{k\ge4}M_{k,\epsilon}(X).
\end{equation}
\end{lemma}

\begin{proof}
By \eqref{eq:weighted-term}, \eqref{eq:weight} and the support of $g$, we have
\[
 t_n\ne0\quad\Longrightarrow\quad
 \mu^2(n)=1,\qquad X<n<2X,\qquad P^-(n)>X^\epsilon.
\]
If $t_n\ne0$ and $\omega(n)=k$, then
$X^{k\epsilon}<(P^-(n))^k\le n<2X\le X^2$.
Thus \eqref{eq:absolute-layers} gives, for $k\ge2/\epsilon$,
\begin{equation}\label{eq:finite-layers}
 M_{k,\epsilon}(X)=0.
\end{equation}
For $\omega(n)\le3$, \eqref{eq:weighted-term},
Lemma~\ref{lem:quadratic}(ii) and \eqref{eq:squarefree-kl} give
\begin{equation}\label{eq:small-factor-term-bound}
 |t_n|\le4^{\omega(n)}\|g\|_\infty\le64\|g\|_\infty
\end{equation}
and
\begin{equation}\label{eq:term-of-prescribed-sign}
 \sigma t_n+|t_n|=2|t_n|\1_{\sigma\Kl(1;n)>0}.
\end{equation}
For $\omega(n)\ge4$, we have $\sigma t_n-|t_n|\le0$.
By \eqref{eq:finite-layers}, only finitely many terms in $\sum_{k\ge4}M_{k,\epsilon}(X)$ can be nonzero.

Therefore \eqref{eq:signed-sum-definition}, \eqref{eq:absolute-layers},
\eqref{eq:small-factor-term-bound} and \eqref{eq:term-of-prescribed-sign} give
\begin{align*}
 \sigma\frac{\log X}{X}\mathcal A_\epsilon(X)
   +\sum_{k=1}^3M_{k,\epsilon}(X)&-\sum_{k\ge4}M_{k,\epsilon}(X)\nonumber\\
 &\quad=\frac{\log X}{X}\left(
   \sum_{\substack{n\ge2\\\omega(n)\le3}}(\sigma t_n+|t_n|)
   +\sum_{\substack{n\ge2\\\omega(n)\ge4}}(\sigma t_n-|t_n|)\right)\nonumber\\
 &\quad\le\frac{2\log X}{X}
   \sum_{\substack{n\in\mathcal P_3\cap(X,2X]\\\sigma\Kl(1;n)>0}}|t_n|\nonumber\\
 &\quad\le128\|g\|_\infty\frac{\log X}{X}N_\sigma(X).
\end{align*}

\end{proof}

\Needspace{9\baselineskip}
\subsection{\texorpdfstring{Proof of Theorem~\ref{thm:main}}{Proof of Theorem 1}}

To prove Theorem~\ref{thm:main}, we require the following two propositions.

\begin{proposition}\label{prop:signed}
For each fixed $\epsilon$ as in \eqref{eq:scales},
\begin{equation}\label{eq:signed-W}
 \limsup_{X\to\infty}\frac{\log X}{X}|\mathcal A_\epsilon(X)|
 \ll_g \epsilon^{-4}4^{-\ell_0}.
\end{equation}
\end{proposition}

\begin{proposition}\label{prop:layers}
With $M_{k,\epsilon}(X)$ as in \eqref{eq:absolute-layers},
\begin{equation}\label{eq:layer-excess}
 \liminf_{\epsilon\to0^+}\liminf_{X\to\infty}
 \left(\sum_{k=1}^3 M_{k,\epsilon}(X)-\sum_{k\ge4}M_{k,\epsilon}(X)\right)
 \ge\frac1{250}.
\end{equation}
\end{proposition}

Proposition~\ref{prop:signed} is proved in Section~\ref{sec:sieve}
and Proposition~\ref{prop:layers} in Section~\ref{sec:transfer}.

\begin{proof}[\normalfont\bfseries Proof of Theorem~\ref{thm:main}]
Fix $\sigma\in\{-1,1\}$. In \eqref{eq:criterion}, we use
$\sigma\mathcal A_\epsilon(X)\ge-|\mathcal A_\epsilon(X)|$.
Taking the lower limit as $X\to\infty$ and applying \eqref{eq:signed-W}
to $(\log X)|\mathcal A_\epsilon(X)|/X$, we obtain
\begin{multline}\label{eq:fixed-cutoff-count}
	 128\|g\|_\infty\liminf_{X\to\infty}\frac{\log X}{X}N_\sigma(X)
	\ge\liminf_{X\to\infty}
	\left(\sum_{k=1}^3 M_{k,\epsilon}(X)-\sum_{k\ge4}M_{k,\epsilon}(X)\right)\\
	-O_g(\epsilon^{-4}4^{-\ell_0}).
\end{multline}

Put $L=\log(1/\epsilon)$. By \eqref{eq:scales}, we have $\ell_0\ge L^2$. Hence, as $\epsilon\to0^+$,
\[
 0\le\epsilon^{-4}4^{-\ell_0}
 \le\exp\!\bigl(4L-(\log 4)L^2\bigr)\longrightarrow0.
\]
Letting $\epsilon\to0^+$ in \eqref{eq:fixed-cutoff-count} and applying
\eqref{eq:layer-excess}, we obtain
\[
 128\|g\|_\infty\liminf_{X\to\infty}\frac{\log X}{X}N_\sigma(X)
 \ge \frac1{250}.\qedhere
\]
\end{proof}

\section{\texorpdfstring{An estimate for $\mathcal A_\epsilon(X)$}{An estimate for A\string_\unichar{1013}(X)}}\label{sec:sieve}

To prove Proposition~\ref{prop:signed}, we approximate the indicator
$\1_{P^-(n)>X^\epsilon}$ by a sieve majorant. We apply Xi's estimate
\cite[Lemma~9]{Xi2015} to the resulting weighted sum and bound the error
of approximation.

\subsection{The sieve approximation}

Throughout this section fix $\epsilon$ as in \eqref{eq:scales} and take
$X\ge2^{1/\epsilon}$. For $j\ge0$ put
$$
 \mathcal J_j=\bigl(X^{\epsilon2^{-j-1}},X^{\epsilon2^{-j}}\bigr]$$
and
$$
 m_j(n)=\#\{p\mid n:p\in\mathcal J_j\}.
$$
For $j\ge1$, put $\ell_j=\ell_0+j$. Set
\[
 J_X=\{j\ge0:X^{\epsilon2^{-j}}\ge2\}.
\]
Then
\[
 \mathbb P\cap(1,X^\epsilon]
 =\bigcup_{j\in J_X}(\mathbb P\cap\mathcal J_j).
\]
Clearly, the intervals $\mathcal J_j$ are pairwise disjoint.
Following the Brun--Hooley sieve (see Hooley~\cite[(1)]{Hooley1994}
and Ford and Halberstam~\cite[(2)]{FordHalberstam2000}), we define
\[
 H(n)=\prod_{j\in J_X}\sum_{i=0}^{2\ell_j}(-1)^i\binom{m_j(n)}{i},
\]
and
\[
 J(n)=\{j\in J_X:m_j(n)>0\},
\]
where $\binom ri=0$ for integers $r,i\ge0$ with $i>r$. The following lemma
shows that $H(n)$ majorizes $\1_{P^-(n)>X^\epsilon}$ and gives a formula
for $H(n)-\1_{P^-(n)>X^\epsilon}$.

\begin{lemma}\label{lem:brun-majorant}
For $n\ge1$,
\begin{equation}\label{eq:sieve-remainder}
 \lowerequationtag{6pt}
 H(n)-\1_{P^-(n)>X^\epsilon}=
 \begin{cases}
 0,&J(n)=\varnothing,\\
 \displaystyle\prod_{j\in J(n)}\binom{m_j(n)-1}{2\ell_j},&J(n)\ne\varnothing.
 \end{cases}
\end{equation}
In particular, $H(n)\ge\1_{P^-(n)>X^\epsilon}$.
\end{lemma}
\begin{proof}
For $m\ge1$ and $h\ge0$, Pascal's identity gives
\begin{equation}\label{eq:binomial-partial-sum}
 \begin{aligned}[b]
 \sum_{i=0}^{h}(-1)^i\binom mi
 &=\sum_{i=0}^{h}(-1)^i\binom{m-1}{i}
   -\sum_{i=0}^{h-1}(-1)^i\binom{m-1}{i}\\
 &=(-1)^h\binom{m-1}{h}.
 \end{aligned}
\end{equation}
\Needspace{12\baselineskip}
If $J(n)=\varnothing$, then $P^-(n)>X^\epsilon$ and the definition of $H(n)$ gives
\[
 H(n)-\1_{P^-(n)>X^\epsilon}=0.
\]
If $J(n)\ne\varnothing$, then $P^-(n)\le X^\epsilon$. Since $m_j(n)=0$ for
$j\in J_X\setminus J(n)$, \eqref{eq:binomial-partial-sum} gives
\begin{align}
 H(n)-\1_{P^-(n)>X^\epsilon}
 &=\prod_{j\in J(n)}\sum_{i=0}^{2\ell_j}(-1)^i\binom{m_j(n)}{i}\nonumber\\
 &=\prod_{j\in J(n)}\binom{m_j(n)-1}{2\ell_j}.
 \end{align}

\end{proof}

For $e\ge1$, define
\[
 \eta_e=\mu(e)\1_{P^+(e)\le X^\epsilon}
               \prod_{j\in J_X}\1_{m_j(e)\le2\ell_j}.
\]
The following lemma identifies $\eta_n$ as the M\"obius transform of $H(n)$
and bounds $|\eta_n|$.

\begin{lemma}\label{lem:majorant-divisors}
For $n\ge1$,
\[
 H(n)=\sum_{e\mid n}\eta_e,\qquad
 |\eta_n|\le\mu^2(n)\1_{n\le X^{d_\epsilon}}.
\]
Consequently, $\eta_n=\sum_{e\mid n}\mu(n/e)H(e)$.
\end{lemma}
\begin{proof}
For $j\in J_X$, we have
\begin{equation}\label{eq:majorant-local-expansion}
 \sum_{i=0}^{2\ell_j}(-1)^i\binom{m_j(n)}{i}
 =\sum_{\substack{e_j\mid n\\\omega(e_j)\le2\ell_j}}
   \mu(e_j)\prod_{p\mid e_j}\1_{p\in\mathcal J_j}.
\end{equation}
The intervals $\mathcal J_j$ are pairwise disjoint and cover all primes up
to $X^\epsilon$. Multiplying \eqref{eq:majorant-local-expansion} over
$j\in J_X$ therefore gives
\[
 \begin{aligned}
 H(n)&=\sum_{e\mid n}\mu(e)\1_{P^+(e)\le X^\epsilon}
       \prod_{j\in J_X}\1_{m_j(e)\le2\ell_j}\\
     &=\sum_{e\mid n}\eta_e.
 \end{aligned}
\]
M\"obius inversion gives the stated formula for $\eta_n$.
If $\eta_n\ne0$, then $n$ is squarefree, $P^+(n)\le X^\epsilon$,
and $m_j(n)\le2\ell_j$ for $j\in J_X$. Hence
\[
 \begin{aligned}
 n&=\prod_{j\in J_X}\prod_{\substack{p\mid n\\p\in\mathcal J_j}}p\\
  &\le X^{\epsilon\sum_{j\in J_X}2^{-j}m_j(n)}\\
  &\le X^{d_\epsilon}.
 \end{aligned}
\]
Since $|\eta_n|\le\mu^2(n)$, we conclude that
$|\eta_n|\le\mu^2(n)\1_{n\le X^{d_\epsilon}}$.
\end{proof}

Xi \cite{Xi2015} proved the following average estimate for
Kloosterman sums over squarefree moduli subject to divisibility conditions.
For the underlying method, see Fouvry and Michel~\cite[Proposition~2.1]{FM2007},
who adapted the proof of Theorem~8 of Deshouillers and
Iwaniec~\cite[Section~7.1]{DeshouillersIwaniec1982}.

\begin{lemma}[{\cite[Lemma~9]{Xi2015}}]\label{lem:signed-level}
Let $G$ be a fixed smooth function supported in $[1,2]$. For each $A>0$
there exists $B=B(A)>0$ such that
\[
 \sum_{q\le\sqrt X(\log X)^{-B}}3^{\omega(q)}
 \biggl|\sum_{\substack{n\ge1\\q\mid n}}
       \mu^2(n)G(n/X)\Kl(1;n)\biggr|\ll_{A,G}X(\log X)^{-A}.
\]
\end{lemma}

\begin{lemma}\label{lem:signed-majorant}
For fixed $\epsilon$ and sufficiently large $X$,
\begin{equation}\label{eq:signed-H-bound}
 \biggl|\sum_{n\ge2}\mu^2(n)g(n/X)L_{X^\theta}(n)H(n)\Kl(1;n)\biggr|
 \ll_g\frac{X}{(\log X)^2}.
\end{equation}
\end{lemma}
\begin{proof}
Put
$$\tau_q=\sum_{[d,e]=q}\lambda_d\eta_e $$
where
$$\lambda_d=\mu(d)(1-\log d/(\theta\log X))_+^2.$$
By Lemma~\ref{lem:majorant-divisors},
\begin{equation}\label{eq:combined-divisor-weight}
 L_{X^\theta}(n)H(n)
 =\sum_{d\mid n}\sum_{e\mid n}\lambda_d\eta_e
 =\sum_{q\mid n}\tau_q .
\end{equation}
If $\lambda_d\eta_e\ne0$, then $d,e$ and $q=[d,e]$ are squarefree.
Since $d<X^\theta$ and $e\le X^{d_\epsilon}$, we have
\[
 q\le de<X^{\theta+d_\epsilon}=X^{1/2-d_\epsilon}.
\]
For squarefree $q$ there are $3^{\omega(q)}$ pairs of squarefree integers
$d,e$ with $[d,e]=q$. Since $|\lambda_d|,|\eta_e|\le1$, it follows that
\begin{equation}\label{eq:lcm-coefficient-bound}
 \begin{aligned}[b]
 |\tau_q|
 &\le\1_{q\le X^{1/2-d_\epsilon}}\sum_{[d,e]=q}\mu^2(d)\mu^2(e)\\
 &=3^{\omega(q)}\mu^2(q)\1_{q\le X^{1/2-d_\epsilon}}.
 \end{aligned}
\end{equation}
\Needspace{8\baselineskip}
By \eqref{eq:combined-divisor-weight} and
\eqref{eq:lcm-coefficient-bound}, we obtain
\[
 \begin{aligned}
 \biggl|\sum_{n\ge2}\mu^2(n)g(n/X)L_{X^\theta}(n)H(n)\Kl(1;n)\biggr|&=\biggl|\sum_{q\le X^{1/2-d_\epsilon}}\tau_q
       \sum_{\substack{n\ge1\\q\mid n}}\mu^2(n)g(n/X)\Kl(1;n)\biggr|\\
 &\le\sum_{q\le X^{1/2-d_\epsilon}}3^{\omega(q)}
       \biggl|\sum_{\substack{n\ge1\\q\mid n}}\mu^2(n)g(n/X)\Kl(1;n)\biggr|.
 \end{aligned}
\]
As $d_\epsilon>0$, applying Lemma~\ref{lem:signed-level} with $G=g$, $A=2$ gives that \eqref{eq:signed-H-bound} holds for sufficiently
large $X$.
\end{proof}

\subsection{The error term}

To estimate the error in replacing $\1_{P^-(n)>X^\epsilon}$ by $H(n)$, put
\[
 \mathfrak{E}_\epsilon(X)=
 \sum_{n\ge2}\mu^2(n)g(n/X)|L_{X^\theta}(n)\Kl(1;n)|
       \bigl(H(n)-\1_{P^-(n)>X^\epsilon}\bigr).
\]
We bound $\mathfrak{E}_\epsilon(X)$ by first considering the terms with
$J(n)=S$ for each nonempty $S\subseteq J_X$.

\begin{lemma}\label{lem:mean-remainder}
For $X\ge2^{1/\epsilon}$, we have
\begin{equation}\label{eq:remainder-sum}
 \mathfrak{E}_\epsilon(X)
 \ll_g\epsilon^{-4}4^{-\ell_0}\frac{X}{\log X}.
\end{equation}
\end{lemma}
\begin{proof}
Fix $\varnothing\ne S\subseteq J_X$ and put
\[
 \mathfrak{E}_{\epsilon,S}(X)=
 \sum_{\substack{n\ge2\\J(n)=S}}\mu^2(n)g(n/X)
 |L_{X^\theta}(n)\Kl(1;n)|
 \bigl(H(n)-\1_{P^-(n)>X^\epsilon}\bigr).
\]
For $n$ with $J(n)=S$, \eqref{eq:sieve-remainder} gives
\[
 H(n)-\1_{P^-(n)>X^\epsilon}
 =\prod_{j\in S}\binom{m_j(n)-1}{2\ell_j}\ge0.
\]
The product is zero if $m_j(n)\le2\ell_j$ for some $j\in S$.
Otherwise, $m_j(n)\ge2\ell_j+1$ for $j\in S$, and
$\binom{m_j(n)-1}{2\ell_j}\le2^{m_j(n)-1}\le4^{m_j(n)-\ell_j}$.
Therefore, we know
\[
 0\le H(n)-\1_{P^-(n)>X^\epsilon}
 \le \prod_{j\in S}4^{m_j(n)-\ell_j}.
\]
Let $f_S$ be the multiplicative function supported on squarefree integers
with $f_S(1)=1$ and
\begin{equation}\label{eq:remainder-prime-definition}
 \lowerequationtag{15.5pt}
 f_S(p)=
 \begin{cases}
 16,&p\in\mathcal J_j,\ j\in S,\\
 0,&p\in\mathcal J_j,\ j\in J_X\setminus S,\\
 4,&p>X^\epsilon.
 \end{cases}
\end{equation}
For a squarefree integer $n$ with $J(n)=S$,
$f_S(n)=4^{\omega(n)}\prod_{j\in S}4^{m_j(n)}$.
By Lemma~\ref{lem:quadratic}(i) and \eqref{eq:squarefree-kl},
\begin{equation}\label{eq:class-remainder}
 \mathfrak{E}_{\epsilon,S}(X)
 \le\|g\|_\infty\,4^{-\sum_{j\in S}\ell_j}\sum_{X<n\le2X}f_S(n).
\end{equation}
Since $f_S(p)\le16$ and $\sum_{p\le z}\log p\ll z$,
\begin{equation}\label{eq:remainder-logarithmic-sum}
 \begin{aligned}[b]
 (\log X)\sum_{X<n\le2X}f_S(n)
 &\le\sum_{n\le2X}f_S(n)\log n\\
 &=\sum_{m\le2X}f_S(m)
           \sum_{\substack{p\le 2X/m\\p\nmid m}}f_S(p)\log p\\
 &\ll X\sum_{m\le2X}\frac{f_S(m)}m .
 \end{aligned}
\end{equation}
For $2\le y\le z$, Mertens' estimate~\cite{Mertens1874} gives
\begin{equation}\label{eq:mertens-reciprocal-interval}
 \sum_{y<p\le z}\frac1p
 =\log\!\left(\frac{\log z}{\log y}\right)
  +O\!\left(\frac1{\log y}\right).
\end{equation}
For $j\in J_X$ with $X^{\epsilon2^{-j-1}}\ge2$,
\eqref{eq:mertens-reciprocal-interval} gives
\begin{equation}\label{eq:remainder-prime-large}
 \sum_{p\in\mathcal J_j}\frac1p
 =\log2+O\!\left(\frac{2^{j+1}}{\epsilon\log X}\right).
\end{equation}
If $X^{\epsilon2^{-j-1}}<2$, then $\mathcal J_j\subset(1,4)$, so
\begin{equation}\label{eq:remainder-prime-small}
 \sum_{p\in\mathcal J_j}\frac1p\le\frac12+\frac13.
\end{equation}
For $j\in J_X$, the inequality $X^{\epsilon2^{-j-1}}\ge2$ implies
$2^{j+1}/(\epsilon\log X)\le1/\log2$.
Hence $\sum_{p\in\mathcal J_j}1/p\ll1$ for $j\in J_X$ by
\eqref{eq:remainder-prime-large} and \eqref{eq:remainder-prime-small}.
By \eqref{eq:remainder-prime-definition} and
\eqref{eq:mertens-reciprocal-interval}, we obtain
\begin{equation}\label{eq:remainder-prime-sum}
 \begin{aligned}[b]
 \sum_{p\le2X}\frac{f_S(p)}p
 &\le 16\sum_{j\in S}\sum_{p\in\mathcal J_j}\frac1p
      +4\sum_{X^\epsilon<p\le2X}\frac1p\\
 &\le C|S|+4\log(2/\epsilon)+C,
 \end{aligned}
\end{equation}
where $C>0$ is an absolute constant. Furthermore,
\begin{equation}\label{eq:remainder-euler-product}
 \begin{aligned}[b]
 \sum_{m\le2X}\frac{f_S(m)}m
 &\le\prod_{p\le2X}\left(1+\frac{f_S(p)}p\right)\\
 &\le\exp\!\left(\sum_{p\le2X}\frac{f_S(p)}p\right)\\
 &\ll\epsilon^{-4}e^{C|S|}.
 \end{aligned}
\end{equation}
Combining \eqref{eq:remainder-logarithmic-sum} with
\eqref{eq:remainder-euler-product} yields
\begin{equation}\label{eq:class-mean}
 \sum_{X<n\le2X}f_S(n)\ll \frac{X}{\log X}\epsilon^{-4}e^{C|S|}.
\end{equation}
Since $\ell_j=\ell_0+j$, the sum over $S\subseteq J_X$ factors as
\begin{equation}\label{eq:remainder-subset-sum}
 \begin{aligned}[b]
 \sum_{S\subseteq J_X}e^{C|S|}4^{-\sum_{j\in S}\ell_j}-1
 &=\prod_{j\in J_X}(1+e^C4^{-(\ell_0+j)})-1\\
 &\le \exp\!\left(\tfrac43e^C4^{-\ell_0}\right)-1\\
 &\ll 4^{-\ell_0}
 \end{aligned}
\end{equation}
By \eqref{eq:sieve-remainder}, the terms with $J(n)=\varnothing$ vanish.
Thus \eqref{eq:class-remainder}, \eqref{eq:class-mean} and
\eqref{eq:remainder-subset-sum} give
\[
 \begin{aligned}
 \mathfrak{E}_\epsilon(X)
 &=\sum_{\substack{S\subseteq J_X\\S\ne\varnothing}}
   \mathfrak{E}_{\epsilon,S}(X)\\
 &\ll_g \epsilon^{-4}\frac{X}{\log X}
       \left(\sum_{S\subseteq J_X}e^{C|S|}4^{-\sum_{j\in S}\ell_j}-1\right)\\
 &\ll_g \epsilon^{-4}4^{-\ell_0}\frac{X}{\log X}.
 \end{aligned}
\]
\end{proof}

\begin{proof}[Proof of Proposition~\ref{prop:signed}]
In the sum given by \eqref{eq:signed-sum-definition} and \eqref{eq:weighted-term},
write the indicator $\1_{P^-(n)>X^\epsilon}$ in \eqref{eq:weight} as
$H(n)-(H(n)-\1_{P^-(n)>X^\epsilon})$.
By \eqref{eq:sieve-remainder} and $g\ge0$,
\begin{equation}
 |\mathcal A_\epsilon(X)|\le
 \biggl|\sum_{n\ge2}\mu^2(n)g(n/X)L_{X^\theta}(n)H(n)\Kl(1;n)\biggr|
 +\mathfrak{E}_\epsilon(X).
\end{equation}
For fixed $\epsilon$, \eqref{eq:signed-H-bound} and
\eqref{eq:remainder-sum} give
\[
 \begin{aligned}
 \limsup_{X\to\infty}\frac{\log X}{X}|\mathcal A_\epsilon(X)|
 \ll_g\lim_{X\to\infty}
 \left(\frac1{\log X}+\epsilon^{-4}4^{-\ell_0}\right)=\epsilon^{-4}4^{-\ell_0}.
 \end{aligned}
\]
This proves \eqref{eq:signed-W}.
\end{proof}

\section{Weighted sums over tuples of primes}\label{sec:local}

The moment estimates in Sections~\ref{sec:averages} and~\ref{sec:high}
involve primes $p_1<\cdots<p_k$ with $X<p_1\cdots p_k<2X$. We count
these tuples in logarithmic coordinates and approximate their weights on
products of short intervals.

\subsection{Asymptotic formulae in logarithmic coordinates}

Fix $k\ge2$ and write $\boldsymbol p=(p_1,\ldots,p_k)$ for a tuple of
primes. For $v\in(1,\infty)^k$, put
 $\mathbf a(v)=(a_1(v),\ldots,a_k(v)),$
where
 $$a_i(v)=\frac{\log v_i}{\log(v_1\cdots v_k)}.$$
The vector $\mathbf a(v)$ lies in the simplex
$\Sigma_k=\{a\in(0,\infty)^k:\sum_{i=1}^k a_i=1\}$.
Writing $a_k=1-\sum_{i<k}a_i$, we equip $\Sigma_k$ with the measure $\dd a=\dd a_1\cdots\dd a_{k-1}$ and
\begin{equation}\label{eq:simplex-density}
 \dd\nu_k(a)=\frac{\dd a}{a_1\cdots a_k}.
\end{equation}
For $X\ge2$ and bounded functions $f:\Sigma_k\to\mathbb C$, define
\[
 \Lambda_{k,X}(f)=\frac{\log X}{X}\sum_{\boldsymbol p\in\mathbb P^k}
     g\!\left(\frac{p_1\cdots p_k}{X}\right)f(\mathbf a(\boldsymbol p)).
\]

We first bound the number of tuples with all prime factors larger than
$X^\xi$. Write $\pi(y)=\#\{p\in\mathbb P:p\le y\}$. 
\begin{lemma}\label{lem:prime-tuple-bound}
For $X\ge2$ and $0<\xi<1/(2k)$,
\begin{equation}\label{eq:freeze-count}
 \#\{\boldsymbol p\in\mathbb P^k:\min_{1\le i\le k}p_i>X^\xi,\
                        p_1\cdots p_k\le3X\}\ll_{k,\xi}\frac X{\log X}.
\end{equation}
\end{lemma}
\begin{proof}
Fix primes $p_1,\ldots,p_{k-1}>X^\xi$ and put $q=p_1\cdots p_{k-1}$.
If $p_k>X^\xi$ and $qp_k\le3X$, then $q<3X^{1-\xi}$ and
$\log(3X/q)>\xi\log X$. Therefore, the prime number theorem gives
\[
 \#\{p_k\in\mathbb P:p_k>X^\xi,\ qp_k\le3X\}
 \ll_\xi\frac X{q\log X}.
\]
By the prime number theorem and partial summation, we have that
$\sum_{X^\xi<p\le3X}p^{-1}\ll_\xi1$. Hence
\[
 \begin{aligned}
 \#\{\boldsymbol p\in\mathbb P^k:\min_{1\le i\le k}p_i>X^\xi,\
                        p_1\cdots p_k\le3X\}
 &\ll_\xi\frac X{\log X}\left(\sum_{X^\xi<p\le3X}\frac1p\right)^{k-1}\\
 &\ll_{k,\xi}\frac X{\log X}.
 \end{aligned}
\]
\end{proof}

\begin{lemma}\label{lem:continuous-prime-limit}
For $f\in C_c(\Sigma_k)$, we have
\begin{equation}\label{eq:continuous-prime-limit}
 \lim_{X\to\infty}\Lambda_{k,X}(f)=\int_{\Sigma_k}f\dd\nu_k.
\end{equation}
\end{lemma}

\begin{proof}
Fix a function $f\in C_c^1(\Sigma_k)$ that is not
identically zero. We estimate $\Lambda_{k,X}(f)$ by partial summation.
Choose $0<\xi<1/(2k)$ such that
$a_i\ge2\xi$ on $\operatorname{supp}f$ for every $i$. Take $X$ large
enough that $X^\xi\ge2$. Put
$G_X(v)=g(v_1\cdots v_k/X)f(\mathbf a(v))$. For $1\le i\le k$,
$\operatorname{supp}(\partial_{v_i}G_X)\subseteq\operatorname{supp}G_X$.
On $\operatorname{supp}G_X$, the product $v_1\cdots v_k$ lies in $(X,2X)$
and $X^{2\xi}<(v_1\cdots v_k)^{2\xi}\le v_i<2X$.
The chain rule gives
\begin{multline}\label{eq:prime-test-derivative}
 v_i\partial_{v_i}G_X(v)
 =\frac{v_1\cdots v_k}{X}
       g'\!\left(\frac{v_1\cdots v_k}{X}\right)f(\mathbf a(v))\\
 +\frac{g(v_1\cdots v_k/X)}{\log(v_1\cdots v_k)}\sum_{j<k}
       (\delta_{ij}-a_j(v))\,\partial_{a_j}f(\mathbf a(v)).
\end{multline}
In particular, $v_i\partial_{v_i}G_X(v)\ll_{k,f,g}1$.

Fix the other coordinates in $[X^\xi,2X]$.
Define $E(y):=\pi(y)-\int_2^y\dd v/\log v$. Then the prime number theorem gives
$|E(y)|\ll y e^{-C_0\sqrt{\xi\log X}}$ on $[X^\xi,2X]$
for some absolute constant $C_0>0$.
Partial summation in $v_i$ and \eqref{eq:prime-test-derivative} yield
\begin{equation}\label{eq:prime-count-one}
 \begin{aligned}[b]
 \left|\int_{X^\xi}^{2X}G_X(v)\,\mathrm dE(v_i)\right|
 &=\left|\int_{X^\xi}^{2X} E(v_i)\partial_{v_i}G_X(v)\dd v_i\right|\\
 &\ll_{k,f,g,\xi}e^{-C_0\sqrt{\xi\log X}}
     \int_{X/\prod_{j\ne i}v_j}^{2X/\prod_{j\ne i}v_j}\dd v_i\\
 &=\frac{Xe^{-C_0\sqrt{\xi\log X}}}{\prod_{j\ne i}v_j}.
 \end{aligned}
\end{equation}
The bounds for $v_i$ in the second line of \eqref{eq:prime-count-one}
follow from $X<v_1\cdots v_k<2X$. Replacing the factors $\mathrm d\pi(v_i)$
successively by $\mathrm dv_i/\log v_i$, we obtain
\begin{equation}\label{eq:prime-count-stieltjes}
 \begin{aligned}[b]
 \frac X{\log X}\Lambda_{k,X}(f)
 &=\int_{[X^\xi,2X]^k}G_X(v)\prod_{j=1}^k\dd\pi(v_j)\\
 &=\int_{[X^\xi,2X]^k}G_X(v)\prod_{j=1}^k\frac{\dd v_j}{\log v_j}
   +\sum_{i=1}^k \mathfrak{R}_i(X),
 \end{aligned}
\end{equation}
where, for $1\le i\le k$,
\[
 \mathfrak{R}_i(X)=\int_{[X^\xi,2X]^k}G_X(v)
 \left(\prod_{j<i}\frac{\dd v_j}{\log v_j}\right)\dd E(v_i)
 \left(\prod_{j>i}\dd\pi(v_j)\right).
\]
Combining the prime number theorem with partial summation gives
\begin{equation}\label{eq:reciprocal-prime-measures}
 \sum_{X^\xi\le p\le2X}\frac1p+
       \int_{X^\xi}^{2X}\frac{\dd v}{v\log v}\ll_\xi1 .
\end{equation}
For $1\le i\le k$, \eqref{eq:prime-count-one} and
\eqref{eq:reciprocal-prime-measures} imply
\begin{equation}\label{eq:prime-count-summand}
 \begin{aligned}[b]
 |\mathfrak{R}_i(X)|&\ll_{k,f,g,\xi}Xe^{-C_0\sqrt{\xi\log X}}
 \left(\int_{X^\xi}^{2X}\frac{\dd v}{v\log v}\right)^{i-1}\left(\sum_{X^\xi\le p\le2X}\frac1p\right)^{k-i}\\
 &\ll_{k,f,g,\xi}Xe^{-C_0\sqrt{\xi\log X}}.
 \end{aligned}
\end{equation}
By \eqref{eq:prime-count-stieltjes} and \eqref{eq:prime-count-summand}, we have
\begin{equation}\label{eq:prime-count-all}
 \frac X{\log X}\Lambda_{k,X}(f)
 =\int_{(1,\infty)^k} G_X(v)\prod_{i=1}^k\frac{\dd v_i}{\log v_i}
   +O_{k,f,g,\xi}\!\left(Xe^{-C_0\sqrt{\xi\log X}}\right).
\end{equation}

For $u>0$ and $a\in\Sigma_k$, we set
$v=(e^{u a_1},\ldots,e^{u a_k})$. Write $a_k=1-\sum_{j<k}a_j$.
Let $\mathrm{Id}_{k-1}$ denote the $(k-1)$-dimensional identity matrix.
The Jacobian determinant of $(a_1,\ldots,a_{k-1},u)\mapsto(\log v_i)_{i=1}^k$ is
\begin{equation}\label{eq:log-coordinate-jacobian}
 \lowerequationtag{6.5pt}
 \det\begin{pmatrix}
 u \mathrm{Id}_{k-1} & (a_1,\ldots,a_{k-1})^{\mathsf T}\\
 -u\, (1,\ldots,1) & a_k
 \end{pmatrix}
 =u^{k-1}.
\end{equation}
By \eqref{eq:log-coordinate-jacobian} and \eqref{eq:simplex-density},
\[
 \begin{aligned}
 \prod_i\frac{\dd v_i}{\log v_i}
 =\frac{e^u u^{k-1}}{u^k\prod_i a_i}\dd u\dd a=\frac{e^u}{u}\dd u\dd\nu_k(a).
 \end{aligned}
\]
With $s=e^u/X$, the main term in \eqref{eq:prime-count-all} satisfies
\begin{equation}\label{eq:prime-integral-factorization}
 \begin{aligned}[b]
 \int_{(1,\infty)^k}G_X(v)\prod_{i=1}^k\frac{\dd v_i}{\log v_i}
 &=\left(\int_0^\infty g(e^u/X)\frac{e^u}{u}\dd u\right)
   \int_{\Sigma_k}f\dd\nu_k\\
 &=X\left(\int_1^2\frac{g(s)}{\log(Xs)}\dd s\right)
   \int_{\Sigma_k}f\dd\nu_k.
 \end{aligned}
\end{equation}
Since $g\ge0$ and $\int_1^2g(s)\dd s=1$,
\begin{equation}\label{eq:smooth-weight-normalization}
 \left|\int_1^2g(s)\frac{\log X}{\log(Xs)}\dd s-1\right|
 =\int_1^2g(s)\frac{\log s}{\log(Xs)}\dd s\le\frac{\log2}{\log X}.
\end{equation}
Combining \eqref{eq:prime-count-all}, \eqref{eq:prime-integral-factorization}
and \eqref{eq:smooth-weight-normalization}, we obtain
\begin{equation}\label{eq:count-smooth}
 \begin{aligned}[b]
 \Lambda_{k,X}(f)
 &=\left(\int_1^2 g(s)\frac{\log X}{\log(Xs)}\dd s\right)
       \int_{\Sigma_k}f\dd\nu_k
     +O_{k,f,g,\xi}\left((\log X)e^{-C_0\sqrt{\xi\log X}}\right)\\
 &=\int_{\Sigma_k}f\dd\nu_k
   +O_{k,f,g,\xi}\!\left(\frac1{\log X}
          +(\log X)e^{-C_0\sqrt{\xi\log X}}\right).
 \end{aligned}
\end{equation}

Now let $f\in C_c(\Sigma_k)$. Choose nonzero $f_m\in C_c^1(\Sigma_k)$
converging uniformly to $f$, and a compact set $K\subset\Sigma_k$ such that
$\operatorname{supp}f\subset K$ and $\operatorname{supp}f_m\subset K$ for
every $m$. Since $K$ is compact, there is $0<\xi<1/(2k)$ such that
$a_i\ge2\xi$ for all $a\in K$ and $1\le i\le k$.
If $X<p_1\cdots p_k<2X$ and $\mathbf a(\boldsymbol p)\in K$, then
$p_i=(p_1\cdots p_k)^{a_i(\boldsymbol p)}>X^\xi$ for $1\le i\le k$.
Lemma~\ref{lem:prime-tuple-bound} therefore gives
\begin{equation}\label{eq:compact-prime-tuple-count}
 \#\{\boldsymbol p\in\mathbb P^k:X<p_1\cdots p_k<2X,\
                   \mathbf a(\boldsymbol p)\in K\}
 \ll_{k,K}\frac{X}{\log X}.
\end{equation}
By \eqref{eq:compact-prime-tuple-count},

\begin{align}\label{eq:continuous-approx-bounds}
 |\Lambda_{k,X}(f-f_m)|&\ll_{k,g,K}\|f-f_m\|_\infty.
\end{align}
Moreover, \eqref{eq:simplex-density} gives
 \begin{align}\label{eq:continuous-integral-error}
 \left|\int_{\Sigma_k}(f-f_m)\dd\nu_k\right|&\le\nu_k(K)\|f-f_m\|_\infty.
 \end{align}

For every $m$, \eqref{eq:count-smooth} gives
\[
 \lim_{X\to\infty}\Lambda_{k,X}(f_m)
 =\int_{\Sigma_k}f_m\dd\nu_k.
\]
Since $\nu_k(K)<\infty$, \eqref{eq:continuous-approx-bounds} and
\eqref{eq:continuous-integral-error} imply
\[
 \limsup_{X\to\infty}\left|\Lambda_{k,X}(f)-\int_{\Sigma_k}f\dd\nu_k\right|
 \ll_{k,g,K}\|f-f_m\|_\infty .
\]
Letting $m\to\infty$ proves \eqref{eq:continuous-prime-limit}.
\end{proof}

We now restrict the sum to tuples of primes with $p_1<\cdots<p_k$.
Since the logarithm preserves order, we set
\begin{equation}\label{eq:ordered-simplex}
 \mathcal N_k=\{\boldsymbol p\in\mathbb P^k:p_1<\cdots<p_k\},\qquad
 \mathcal S_k=\{a\in\Sigma_k:a_1<\cdots<a_k\}.
\end{equation}
Given a bounded measurable function $\psi:\Sigma_k\to\mathbb C$ and a
bounded function $V:\mathcal N_k\to\mathbb C$, define
\begin{equation}\label{eq:test}
 S_{k,X}(\psi,V)=\frac{\log X}{X}\sum_{\boldsymbol p\in\mathcal N_k}
 g\!\left(\frac{p_1\cdots p_k}{X}\right)
 \psi(\mathbf a(\boldsymbol p))V(\boldsymbol p).
\end{equation}

Write $\mathcal E(f)$ for the set of points of $\Sigma_k$ at which $f$ is
discontinuous in the relative topology.

\begin{lemma}\label{lem:prime-count}
Let $\phi:\Sigma_k\to\mathbb C$ be bounded and measurable with compact
support. If $\nu_k(\mathcal E(\phi))=0$, then
\begin{equation}\label{eq:count}
 \lim_{X\to\infty} S_{k,X}(\phi,1)=\int_{\mathcal S_k}\phi\dd\nu_k .
\end{equation}
\end{lemma}

\begin{proof}
By linearity, it suffices to consider real-valued $\phi$. Set
$f=\phi\1_{\mathcal S_k}$. For $\boldsymbol p\in\mathbb P^k$,
\eqref{eq:ordered-simplex} gives
$\mathbf a(\boldsymbol p)\in\mathcal S_k\iff
\boldsymbol p\in\mathcal N_k$. Hence \eqref{eq:test} yields
\begin{equation}\label{eq:restricted-prime-sum}
 \Lambda_{k,X}(f)=S_{k,X}(\phi,1).
\end{equation}

The indicator of $\mathcal S_k$ is locally constant wherever the coordinates
are distinct. Hence
\[
 \mathcal E(f)\subseteq\mathcal E(\phi)\cup
 \bigcup_{1\le i<j\le k}\{a\in\Sigma_k:a_i=a_j\}.
\]
Fix $i<j$. With the other independent coordinates fixed, $a_i=a_j$
determines at most one value of $a_i$. For $j=k$, the equation reads
$2a_i=1-\sum_{\ell<k,\,\ell\ne i}a_\ell$. Tonelli's theorem now gives
\begin{equation}\label{eq:diagonal-null-calculation}
 \begin{aligned}[b]
 \nu_k(\{a\in\Sigma_k:a_i=a_j\})
 &=\int_{(0,1)^{k-2}}\!
   \left(\int_{\{a_i:\,a\in\Sigma_k,\,a_i=a_j\}}
            \frac{\mathrm d a_i}{a_1\cdots a_k}\right)
   \prod_{\substack{\ell<k\\\ell\ne i}}\dd a_\ell\\
 &=0.
 \end{aligned}
\end{equation}
Since $\nu_k(\mathcal E(\phi))=0$ by hypothesis, it follows that
\begin{equation}\label{eq:restricted-discontinuity}
 \nu_k(\mathcal E(f))=0.
\end{equation}

To apply Lemma~\ref{lem:continuous-prime-limit}, we bound $f$ by continuous
functions from above and below. We may assume $M=\|f\|_\infty>0$. For $m\ge1$ put
\begin{equation}\label{eq:lipschitz-envelopes}
 f_m^+(a)=\sup_{b\in\Sigma_k}\{f(b)-m\|a-b\|_2\},\qquad
 f_m^-(a)=\inf_{b\in\Sigma_k}\{f(b)+m\|a-b\|_2\}.
\end{equation}
By \eqref{eq:lipschitz-envelopes} and the triangle inequality, $f_m^+$ and
$f_m^-$ are continuous and satisfy
\[
 -M\le f_m^-\le f\le f_m^+\le M.
\]
Fix $a\in\Sigma_k$ and put
$\mathcal G_{a,m}=\{b\in\Sigma_k:\|a-b\|_2\le2M/m\}$. If
$b\in\Sigma_k\setminus\mathcal G_{a,m}$, then
\[
 f(b)-m\|a-b\|_2<-M\le f(a)\le M<f(b)+m\|a-b\|_2.
\]
Since $a\in\mathcal G_{a,m}$, the supremum and infimum in
\eqref{eq:lipschitz-envelopes} may be restricted to $\mathcal G_{a,m}$.
Thus
\[
 \begin{aligned}
 f_m^+(a)-f(a)
 &=\sup_{b\in\mathcal G_{a,m}}
    \bigl(f(b)-f(a)-m\|a-b\|_2\bigr),\\
 f(a)-f_m^-(a)
 &=\sup_{b\in\mathcal G_{a,m}}
    \bigl(f(a)-f(b)-m\|a-b\|_2\bigr).
 \end{aligned}
\]
Since $m\|a-b\|_2\ge0$, it follows that
\begin{equation}\label{eq:envelope-oscillation}
 f_m^+(a)-f_m^-(a)
 \le2\sup_{b\in\mathcal G_{a,m}}|f(b)-f(a)|.
\end{equation}
Since $f$ has compact support and $f_m^\pm(a)=0$ when
$\operatorname{dist}(a,\operatorname{supp}f)>2M/m$, the supports of $f_m^\pm$
lie in a common compact subset of $\Sigma_k$ for sufficiently large $m$.

At any continuity point of $f$, \eqref{eq:envelope-oscillation}
gives $f_m^+(a)-f_m^-(a)\to0$. On the discontinuity set,
\eqref{eq:restricted-discontinuity} gives, for every $m$,
\[
 0\le\int_{\mathcal E(f)}(f_m^+-f_m^-)\dd\nu_k
 \le2M\nu_k(\mathcal E(f))=0.
\]
Dominated convergence~\cite[Ch.~2]{Folland} therefore gives
\begin{equation}\label{eq:envelope-gap}
 \lim_{m\to\infty}\int_{\Sigma_k}(f_m^+-f_m^-)\dd\nu_k=0.
\end{equation}
Since $g\ge0$, Lemma~\ref{lem:continuous-prime-limit} gives, for all
sufficiently large $m$,
\begin{equation}\label{eq:envelope-squeeze}
 \int_{\Sigma_k}f_m^-\dd\nu_k
 \le\liminf_{X\to\infty}\Lambda_{k,X}(f)
 \le\limsup_{X\to\infty}\Lambda_{k,X}(f)
 \le\int_{\Sigma_k}f_m^+\dd\nu_k.
\end{equation}
By \eqref{eq:envelope-gap} and \eqref{eq:envelope-squeeze}, letting
$m\to\infty$ gives
\[
 \lim_{X\to\infty}\Lambda_{k,X}(f)
 =\int_{\Sigma_k}f\dd\nu_k
 =\int_{\mathcal S_k}\phi\dd\nu_k.
\]
Together with \eqref{eq:restricted-prime-sum}, this proves \eqref{eq:count}.
\end{proof}

\subsection{Approximation of the weights}

The weights used in Section~\ref{sec:transfer} may be discontinuous on
the boundary of the open set where a moment estimate is known.

\begin{lemma}\label{lem:cutoff}
Let $U\subseteq\mathcal S_k$ be open in $\Sigma_k$ and suppose
$\nu_k(\partial U)=0$, with the boundary taken in $\Sigma_k$.
Let $V:\mathcal N_k\to[0,\infty)$ be bounded and let $c\ge0$.
Let $\psi:\Sigma_k\to[0,\infty)$ be bounded and compactly supported in
$\Sigma_k$. Assume that $\psi$ is continuous on $U$ and vanishes outside $U$.
Suppose that every nonnegative $\phi\in C_c(\Sigma_k)$ supported in $U$ satisfies
\begin{equation}\label{eq:extension-upper}
 \limsup_{X\to\infty}S_{k,X}(\phi,V)
 \le c\int_{\mathcal S_k}\phi\dd\nu_k.
\end{equation}
Then
\[
 \limsup_{X\to\infty}S_{k,X}(\psi,V)
 \le c\int_{\mathcal S_k}\psi\dd\nu_k.
\]
If, instead of \eqref{eq:extension-upper}, every nonnegative
$\phi\in C_c(\Sigma_k)$ supported in $U$ satisfies
\begin{equation}\label{eq:extension-lower}
 \liminf_{X\to\infty}S_{k,X}(\phi,V)
 \ge c\int_{\mathcal S_k}\phi\dd\nu_k,
\end{equation}
then
\[
 \liminf_{X\to\infty}S_{k,X}(\psi,V)
 \ge c\int_{\mathcal S_k}\psi\dd\nu_k.
\]
\end{lemma}
\begin{proof}
Write $\rho(a)=\operatorname{dist}(a,\Sigma_k\setminus U)$. For $m\ge1$ put
\[
 \psi_m(a)=\psi(a)\min\{1,(m\rho(a)-1)_+\}.
\]
\begin{samepage}
If $a\in\Sigma_k$ satisfies $\rho(a)<1/m$, then
$(m\rho(a)-1)_+=0$ and hence $\psi_m(a)=0$. Thus $\psi_m$ is continuous
across $\partial U$ and
\begin{equation}\label{eq:cutoff-support}
 \operatorname{supp}\psi_m\subseteq\operatorname{supp}\psi\cap
 \{a\in\Sigma_k:\rho(a)\ge1/m\}\subseteq U.
\end{equation}
The middle set is compact since it is closed in $\operatorname{supp}\psi$, which is compact.
\end{samepage}
Continuity of $\psi$ on $U$ gives $\psi_m\in C_c(\Sigma_k)$.

\begin{samepage}
Since $\rho(a)>0$ for $a\in U$ and $\psi=0$ outside $U$, for every
$a\in\Sigma_k$ we have, as $m\to\infty$,
\begin{equation}\label{eq:cutoff-approximation}
 0\le\psi_m(a)\longrightarrow\psi(a).
\end{equation}
\end{samepage}

The difference $\psi-\psi_m$ has compact support and is continuous off
$\partial U$. As $\nu_k(\partial U)=0$, Lemma~\ref{lem:prime-count}
applies to $\psi-\psi_m$. Since $g\ge0$, $0\le\psi_m\le\psi$ and
$0\le V\le\|V\|_\infty$, we obtain
\begin{equation}\label{eq:cutoff-error}
 \begin{aligned}[b]
 \limsup_{X\to\infty}
    \bigl(S_{k,X}(\psi,V)-S_{k,X}(\psi_m,V)\bigr)
 &\le\|V\|_\infty\lim_{X\to\infty}S_{k,X}(\psi-\psi_m,1)\\
 &=\|V\|_\infty\int_{\mathcal S_k}(\psi-\psi_m)\dd\nu_k .
 \end{aligned}
\end{equation}
The compact support of $\psi$ has finite $\nu_k$-measure. Thus
$\|\psi\|_\infty\1_{\operatorname{supp}\psi}$ is an integrable bound
in \eqref{eq:cutoff-approximation}, and dominated convergence yields
\begin{equation}\label{eq:cutoff-integral}
 \lim_{m\to\infty}\int_{\mathcal S_k}(\psi-\psi_m)\dd\nu_k=0.
\end{equation}

Under the upper-bound hypothesis, \eqref{eq:extension-upper} and
\eqref{eq:cutoff-error} give
\[
 \limsup_{X\to\infty}S_{k,X}(\psi,V)
 \le c\int_{\mathcal S_k}\psi_m\dd\nu_k+
     \|V\|_\infty\int_{\mathcal S_k}(\psi-\psi_m)\dd\nu_k .
\]
The right-hand side tends to $c\int_{\mathcal S_k}\psi\dd\nu_k$
by \eqref{eq:cutoff-integral}.

For the lower bound, $S_{k,X}(\psi_m,V)\le S_{k,X}(\psi,V)$ for every $m$.
By \eqref{eq:extension-lower} and \eqref{eq:cutoff-integral},
\[
 \begin{aligned}
 \liminf_{X\to\infty}S_{k,X}(\psi,V)
 \ge c\sup_{m\ge1}\int_{\mathcal S_k}\psi_m\dd\nu_k=c\int_{\mathcal S_k}\psi\dd\nu_k .
 \end{aligned}
\] \qedhere
\end{proof}

We next approximate the weights by constants on products of short intervals.
Fix $0<\xi<1/(2k)$ and let $h=1/\log X$ for $X>e$. The intervals
$(X^\xi(1+h)^j,X^\xi(1+h)^{j+1}]$, $j=0,1,\ldots$, partition
$(X^\xi,\infty)$. Given $j_1,\ldots,j_k\ge0$, put
\[
 P_i=X^\xi(1+h)^{j_i},\qquad \mathcal I_i=(P_i,(1+h)P_i],\qquad
 \mathcal B=\prod_{i=1}^k\mathcal I_i .
\]
These Cartesian products partition $(X^\xi,\infty)^k$. The prime tuples
in each product satisfy
\begin{equation}\label{eq:prime-tuples-in-interval-product}
 \mathbb P^k\cap\mathcal B=\prod_{i=1}^k(\mathbb P\cap\mathcal I_i),
 \qquad N_{\mathcal B}=\prod_{i=1}^kN_i,
\end{equation}
where $N_i=\#(\mathbb P\cap\mathcal I_i)$ and
$N_{\mathcal B}=\#(\mathbb P^k\cap\mathcal B)$.

Write $P=P_1\cdots P_k$ and $b=\mathbf a(P_1,\ldots,P_k)$.
If $X<v_1\cdots v_k<2X$ for some $v\in\mathcal B$, then
$X/(1+h)^k<P<2X$. We therefore restrict attention to
\[
 \mathcal M_X=\{\mathcal B:X/(1+h)^k\le P\le 2X\}.
\]
For $\mathcal B\in\mathcal M_X$, each $P_i\le2X$, so
$j_i\le\log(2X/X^\xi)/\log(1+h)\ll(\log X)^2$. In particular,
\begin{equation}\label{eq:interval-product-count}
 \#\mathcal M_X\ll_k(\log X)^{2k}.
\end{equation}

\begin{samepage}
\begin{lemma}\label{lem:freeze}
Let $f\in C_c(\Sigma_k)$ have support in $\mathcal S_k$ with
$\min_i a_i>2\xi$ on its support. Let $V:\mathcal N_k\to\mathbb C$ be bounded,
and set $V(\boldsymbol p)=0$ for
$\boldsymbol p\in\mathbb P^k\setminus\mathcal N_k$. As $X\to\infty$,
\begin{equation}\label{eq:freeze}
 \begin{aligned}[b]
 \frac X{\log X}S_{k,X}(f,V)
 =\sum_{\substack{\mathcal B\in\mathcal M_X\\w_{\mathcal B}(f)\ne0}}w_{\mathcal B}(f)
       \sum_{\boldsymbol p\in\mathbb P^k\cap\mathcal B}V(\boldsymbol p)+o_{k,f,g,\xi}\left(X\|V\|_\infty/\log X\right),
 \end{aligned}
\end{equation}
where $w_{\mathcal B}(f)=g(P/X)f(b)$. For sufficiently large $X$, every
$\mathcal B\in\mathcal M_X$ with $w_{\mathcal B}(f)\ne0$ satisfies
$\mathbb P^k\cap\mathcal B\subset\mathcal N_k$.
\end{lemma}
\end{samepage}
\begin{proof}
We may assume $f\ne0$. For $\boldsymbol p\in\mathcal N_k$, write
$n=p_1\cdots p_k$. By \eqref{eq:test},
\[
 \mathcal U_{k,X}(f,V):=\sum_{\boldsymbol p\in\mathcal N_k}
 g(n/X)f(\mathbf a(\boldsymbol p))V(\boldsymbol p)
 =\frac X{\log X}S_{k,X}(f,V).
\]
For $\boldsymbol p\in\mathcal N_k$ with
$g(n/X)f(\mathbf a(\boldsymbol p))V(\boldsymbol p)\ne0$, the support of $g$
gives $X<n<2X$. By the support condition on $f$, for $1\le i\le k$, we have
\[
 p_i=n^{a_i(\boldsymbol p)}>X^{2\xi}>X^\xi.
\]
The partition of $(X^\xi,\infty)$ therefore places $\boldsymbol p$ in
a unique product $\mathcal B$. Since
\[
 \frac{X}{(1+h)^k}<\frac{n}{(1+h)^k}\le P<n<2X,
\]
this product belongs to $\mathcal M_X$. Hence
\begin{equation}\label{eq:freeze-labelled}
 \mathcal U_{k,X}(f,V)
 =\sum_{\mathcal B\in\mathcal M_X}
  \sum_{\boldsymbol p\in\mathcal N_k\cap\mathcal B}
  g(n/X)f(\mathbf a(\boldsymbol p))V(\boldsymbol p).
\end{equation}

For $\mathcal B\in\mathcal M_X$ and $v\in\mathcal B$, write $t=v_1\cdots v_k$.
For sufficiently large $X$, we have
\begin{equation}\label{eq:freeze-range}
 \frac X2\le\frac{X}{(1+h)^k}\le P<t\le(1+h)^kP\le3X.
\end{equation}
The products $\mathcal B$ are pairwise disjoint, and
$\min_i p_i>X^\xi$ for every $\boldsymbol p\in\mathbb P^k\cap\mathcal B$.
Thus \eqref{eq:freeze-range} and \eqref{eq:freeze-count} give
\[
 \sum_{\mathcal B\in\mathcal M_X}N_{\mathcal B}\ll_{k,\xi}\frac X{\log X}.
\]

We next compare the weight at $v\in\mathcal B$ with
$w_{\mathcal B}(f)$. Fix $\mathcal B\in\mathcal M_X$ and let $v\in\mathcal B$.
For $1\le i\le k$, we have $v_i\in\mathcal I_i=(P_i,(1+h)P_i]$.
Putting $u_i=\log(v_i/P_i)$, we obtain
\[
 v_i=P_i e^{u_i},\qquad 0<u_i\le\log(1+h)\le h.
\]
Since $t=P\exp(\sum_r u_r)$ and $P\le2X$, we have
\begin{equation}\label{eq:freeze-product}
 \frac{t-P}{X}
 =\frac PX\left(e^{\sum_r u_r}-1\right)
 \le2(e^{kh}-1)\ll_k h.
\end{equation}
For $i\in[k]$, $\log t=\log P+\sum_r u_r$ gives
\[
 \begin{aligned}
 a_i(v)-b_i
 =\frac{\log P_i+u_i}{\log P+\sum_r u_r}-b_i=\frac{u_i-b_i\sum_r u_r}{\log P+\sum_r u_r}.
 \end{aligned}
\]
Since $0<b_i<1$ and $0<u_r\le h$, we know
\[
 \left|u_i-b_i\sum_r u_r\right|
 \le u_i+b_i\sum_r u_r\le(k+1)h.
\]
By \eqref{eq:freeze-range}, $\log t\ge\log(X/2)$. Hence
\begin{equation}\label{eq:freeze-coordinate-distance}
 \begin{aligned}[b]
 \|\mathbf a(v)-b\|_2
 \le\frac{\sqrt{k}(k+1)h}{\log(X/2)}\ll_k\frac h{\log X}.
 \end{aligned}
\end{equation}
Since $t>P$ and $w_{\mathcal B}(f)=g(P/X)f(b)$, we get
\begin{equation}\label{eq:weight-variation}
 \begin{aligned}[b]
 |g(t/X)f(\mathbf a(v))-w_{\mathcal B}(f)|&\le\|f\|_\infty|g(t/X)-g(P/X)|
       +\|g\|_\infty|f(\mathbf a(v))-f(b)|\\
 &\le\|g'\|_\infty\|f\|_\infty\frac{t-P}{X}
       +\|g\|_\infty|f(\mathbf a(v))-f(b)|.
 \end{aligned}
\end{equation}
By \eqref{eq:freeze-product}, \eqref{eq:freeze-coordinate-distance} and
the uniform continuity of $f$, \eqref{eq:weight-variation} gives
\begin{equation}\label{eq:freeze-uniform}
 \begin{aligned}[b]
 \sup_{\mathcal B\in\mathcal M_X}\sup_{v\in\mathcal B}
       |g(t/X)f(\mathbf a(v))-w_{\mathcal B}(f)|&\le C_{k,f,g}h+\|g\|_\infty
       \sup_{\substack{a,c\in\Sigma_k\\\|a-c\|_2\le C_kh/\log X}}
       |f(a)-f(c)|\\
 &=o_{k,f,g}(1).
 \end{aligned}
\end{equation}
Combining \eqref{eq:freeze-labelled} with \eqref{eq:freeze-uniform}, we obtain
\begin{equation}\label{eq:total-weight-error}
 \biggl|\mathcal U_{k,X}(f,V)
 -\sum_{\mathcal B\in\mathcal M_X}w_{\mathcal B}(f)
 \sum_{\boldsymbol p\in\mathcal N_k\cap\mathcal B}V(\boldsymbol p)\biggr|\le\|V\|_\infty
 \,o_{k,f,g}(1)\sum_{\mathcal B\in\mathcal M_X}N_{\mathcal B}.
\end{equation}
To compare the inner sums in \eqref{eq:total-weight-error} and
\eqref{eq:freeze}, note that the compact support of $f$ in $\mathcal S_k$
gives
\[
 \delta=\min_{\substack{a\in\operatorname{supp}f\\1\le i<k}}
          (a_{i+1}-a_i)>0.
\]
For $\mathcal B\in\mathcal M_X$ with $w_{\mathcal B}(f)\ne0$,
we have $b\in\operatorname{supp}f$. By \eqref{eq:freeze-range}, for
$1\le i<k$ and sufficiently large $X$,
\begin{equation}\label{eq:ordered-interval-separation}
 \frac{P_{i+1}}{P_i}=P^{b_{i+1}-b_i}
 \ge(X/2)^\delta>1+h.
\end{equation}
Thus $\mathcal N_k\cap\mathcal B=\mathbb P^k\cap\mathcal B$, and
\eqref{eq:freeze-count} and \eqref{eq:total-weight-error} give \eqref{eq:freeze}.
\end{proof}

\section{\texorpdfstring{Lower bounds for $S_{k,X}(\phi,Y)$ when $k=2,3$}
  {Lower bounds for S\string_\{k,X\}(\unichar{981},Y) when k=2,3}}\label{sec:averages}

For $k\ge2$ and $\boldsymbol p\in\mathcal N_k$, put
$n=p_1\cdots p_k$, $n_i=n/p_i$, and
\[
 Z_i(\boldsymbol p)=\Kl(\bar n_i^{\,2};p_i),\qquad
 Y(\boldsymbol p)=|\Kl(1;p_1\cdots p_k)|.
\]
By \eqref{eq:kl-factorization} and Lemma~\ref{lem:weil},
\begin{equation}\label{eq:product}
 \Kl(1;n)=\prod_{i=1}^kZ_i(\boldsymbol p),\qquad
 Y(\boldsymbol p)=\prod_{i=1}^k|Z_i(\boldsymbol p)|,\qquad |Z_i(\boldsymbol p)|\le2 .
\end{equation}

For $k\in\{2,3\}$ we estimate the first absolute moment of
$\Kl(1;p_1\cdots p_k)$ on the corresponding regions
\begin{equation}\label{eq:lower-regions}
 \mathcal R_2=\{a\in\mathcal S_2:4a_1>3a_2\},\qquad
 \mathcal R_3=\{a\in\mathcal S_3:2a_2>a_3\}.
\end{equation}

Write
\begin{equation}\label{eq:lower-constants}
 \kappa_2=\frac49,\qquad \kappa_3=\frac27.
\end{equation}

To bound $M_{2,\epsilon}(X)$ and $M_{3,\epsilon}(X)$ from below in
Section~\ref{sec:transfer}, we use the following estimate for
$S_{k,X}(\phi,Y)$. Its proof is given at the end of
Section~\ref{subsec:lower-short-intervals}.

\begin{proposition}\label{prop:low-moments}
Let $k\in\{2,3\}$ and $0\le\phi\in C_c(\Sigma_k)$ with
$\operatorname{supp}\phi\subset\mathcal R_k$. Then
\begin{equation}\label{eq:low}
 \liminf_{X\to\infty}S_{k,X}(\phi,Y)
 \ge\kappa_k\int_{\mathcal S_k}\phi\dd\nu_k .
\end{equation}
\end{proposition}

\subsection{Chebyshev moments over products of short intervals}

Let $k\in\{2,3\}$ and fix $0<\xi<1/8$. For
$\mathcal B=\mathcal I_1\times\cdots\times\mathcal I_k\in\mathcal M_X$,
write $P=P_1\cdots P_k$ and $b_i=\log P_i/\log P$ for $1\le i\le k$.
For $k=2$, we call $\mathcal B$ admissible if and only if all the following
inequalities hold:
\begin{equation}\label{eq:admissible-exponents-two}
 b_1\ge2\xi,\qquad b_2-b_1\ge2\xi,\qquad
 b_1-\tfrac34b_2\ge2\xi.
\end{equation}
For $k=3$, we call $\mathcal B$ admissible if and only if all the following
inequalities hold:
\begin{equation}\label{eq:admissible-exponents-three}
 b_1\ge2\xi,\quad b_2-b_1\ge2\xi,\quad
 b_3-b_2\ge2\xi,\quad b_2-\tfrac12b_3\ge2\xi.
\end{equation}
For admissible $\mathcal B$ and sufficiently large $X$, the intervals
$\mathcal I_i$ are disjoint and occur in increasing order, since
$P_{i+1}/P_i=P^{b_{i+1}-b_i}\ge P^{2\xi}>1+h$.
Since $X^\xi\le P_i\le 2X$ and $h=1/\log X$, the prime number theorem gives,
uniformly for admissible $\mathcal B$,
\begin{equation}\label{eq:primes-in-short-intervals}
 N_i=\pi\bigl((1+h)P_i\bigr)-\pi(P_i)
 \asymp_\xi\frac{P_i}{(\log X)^2}.
\end{equation}
Since $\mathcal B\in\mathcal M_X$, we have $P=P_1\cdots P_k\asymp X$.
Thus $P_i=P^{b_i}\asymp X^{b_i}$ for $1\le i\le k$. Equations
\eqref{eq:prime-tuples-in-interval-product} and
\eqref{eq:primes-in-short-intervals} give
\[
 N_{\mathcal B}=\prod_{i=1}^kN_i
 \asymp_{k,\xi}\frac{P}{(\log X)^{2k}}.
\]
Thus $N_{\mathcal B}>0$ for all sufficiently large $X$. For a
function $F$ on the prime tuples in $\mathcal B$, write
\begin{equation}\label{eq:normalized-tuple-average}
 \langle F\rangle_{\mathcal B}
 =\frac1{N_{\mathcal B}}\sum_{\boldsymbol p\in\mathbb P^k\cap\mathcal B}
 F(\boldsymbol p).
\end{equation}

We now express the Chebyshev moments of $Z_i/2$ on $\mathcal B$ as sums
over the remaining primes. For $j\ge0$, the Chebyshev polynomial of the second kind is
\[
 U_j(x)=\sum_{r=0}^{\lfloor j/2\rfloor}
 (-1)^r\binom{j-r}{r}(2x)^{j-2r}.
\]
For $0<t<\pi$,
\[
 U_j(\cos t)=\frac{\sin((j+1)t)}{\sin t}
 =\sum_{v=0}^j e^{\mathrm{i}(j-2v)t}.
\]
Hence $|U_j(x)|\le j+1$ on $[-1,1]$. For a prime $p$, $j\in\mathbb Z_{\ge1}$ and $x\in\mathbb Z/p\mathbb Z$, define
\[
 T_{p,j}(x)=
 \begin{cases}
 U_j\!\left(\Kl(\bar x^{\,2};p)/2\right),&x\ne0,\\
 0,&x=0.
 \end{cases}
\]
By Lemma~\ref{lem:weil} and $Z_i(\boldsymbol p)=\Kl(\bar n_i^{\,2};p_i)$,
\begin{equation}\label{eq:local-trace}
 \|T_{p,j}\|_\infty\le j+1,\qquad
 U_j(Z_i(\boldsymbol p)/2)=T_{p_i,j}(n_i).
\end{equation}
For $p\nmid b$, the Kloosterman sum $\Kl(b;p)$ is real. Weil's bound
therefore gives $\Kl(b;p)=2\cos\theta_p(b)$
with $\theta_p(b)\in[0,\pi]$. For $x\ne0$, it follows that
\[
 T_{p,j}(x)=U_j(\cos\theta_p(\bar x^2)).
\]
This agrees with \cite[\S3]{Xi2015}, since $u\mapsto\bar u$ interchanges
the two arguments of the Kloosterman sum.

With two prime factors $p_1$ and $p_2$, the identity in \eqref{eq:local-trace} becomes
\[
 U_j(Z_1/2)=T_{p_1,j}(p_2),\qquad
 U_j(Z_2/2)=T_{p_2,j}(p_1).
\]
To bound the resulting sums over primes, we use the following estimate
due to Xi. See also Fouvry, Kowalski and Michel
\cite[Theorem~1.5 and the proof of Theorem~5.2]{FouvryKowalskiMichel2014}.

\begin{lemma}[{\cite[Lemma~1]{Xi2015}}]\label{lem:prime-variable}
Let $p$ be prime, $j\ge1$ an integer and $\eta>0$. There is $\delta=\delta(\eta)>0$
such that, for $N>p^{3/4+\eta}$,
\[
 \biggl|\sum_{\substack{N<\ell\le2N\\ \ell\ \mathrm{prime},\ (\ell,p)=1}}
 T_{p,j}(\ell)\biggr|
 \ll_{\eta,j}Np^{-\delta}.
\]
The implied constant may be taken to grow at most polynomially in $j$.
\end{lemma}

With three prime factors, fixing $p_i$ leaves the product of two primes
in the argument of $T_{p_i,j}$. Write $m\sim M$ for $M<m\le2M$ and
$\ell\sim N$ for $N<\ell\le2N$.
For complex coefficient sequences $\boldsymbol\alpha=(\alpha_m)_{m\sim M}$
and $\boldsymbol\beta=(\beta_\ell)_{\ell\sim N}$, put
\[
 \|\boldsymbol\alpha\|_2
 =\left(\sum_{m\sim M}|\alpha_m|^2\right)^{1/2}
 \quad\text{and}\quad
 \|\boldsymbol\beta\|_2
 =\left(\sum_{\ell\sim N}|\beta_\ell|^2\right)^{1/2}.
\]

The first estimate below is due to Michel~\cite[Corollary~2.11]{Michel1995},
with the range of $M$ and $N$ corrected in \cite[Section~7.1]{FM2007}.
The second follows from Fouvry, Kowalski and Michel
\cite[Theorem~1.17(1)]{FouvryKowalskiMichel2014}.

\begin{lemma}[{\cite[Lemma~2 and the subsequent remark]{Xi2015}}]\label{lem:prime-bilinear}
Let $p$ be prime, $j\ge1$ an integer, and $(\alpha_m)_{m\sim M}$,
$(\beta_\ell)_{\ell\sim N}$ complex sequences.
For $1\le M,N\le p$,
\[
 \Biggl|\sum_{\substack{m\sim M,\ \ell\sim N\\(m\ell,p)=1}}
       \alpha_m\beta_\ell T_{p,j}(m\ell)\Biggr|
 \ll_j \|\boldsymbol\alpha\|_2\|\boldsymbol\beta\|_2\sqrt{MN}\left(N^{-1/2}+p^{1/4}M^{-1/2}\sqrt{\log p}\right).
\]
For arbitrary $M,N\ge1$ one has
\begin{equation}\label{eq:single}
 \begin{aligned}[b]
 \Biggl|\sum_{\substack{m\sim M,\ \ell\sim N\\(m\ell,p)=1}}
       \alpha_m\beta_\ell T_{p,j}(m\ell)\Biggr|
 &\ll_j \|\boldsymbol\alpha\|_2\|\boldsymbol\beta\|_2\sqrt{MN}\\
 &\quad\times\left(p^{-1/4}+N^{-1/2}
                    +p^{1/4}M^{-1/2}\sqrt{\log p}\right).
 \end{aligned}
\end{equation}
The implied constants may be taken to grow at most polynomially in $j$.
\end{lemma}

For products of local factors, we use the following estimate of Fouvry
and Michel, whose proof follows the argument of Michel
\cite[Theorem~4.1]{Michel1998}.
See also Fouvry and Iwaniec~\cite[Theorem~2]{FouvryIwaniec1992}.

\begin{lemma}[{\cite[Proposition~7.2]{FM2007}}]\label{lem:composite-bilinear}
Let $q=q_1\cdots q_s$ be a product of $s\ge1$ distinct primes, and
let $\boldsymbol d=(d_1,\ldots,d_s)$ consist of positive integers.
For $M,N\ge1$ take complex coefficients $\alpha_m$, $\beta_\ell$ and
$\gamma_{m,\ell}$ for $m\sim M$, $\ell\sim N$. Assume that
$m\equiv m'\pmod{\ell}$ implies $\gamma_{m,\ell}=\gamma_{m',\ell}$. Put
\begin{equation}\label{eq:bilinear-form-definition}
 \mathcal L_q=
 \sum_{\substack{m\sim M,\ \ell\sim N\\(m\ell,q)=1}}
   \alpha_m\beta_\ell\gamma_{m,\ell}\prod_{i=1}^s T_{q_i,d_i}(m\ell q/q_i).
\end{equation}
Write $\boldsymbol\gamma=(\gamma_{m,\ell})_{m\sim M,\,\ell\sim N}$ and
$\|\boldsymbol\gamma\|_\infty=\max_{m\sim M,\,\ell\sim N}|\gamma_{m,\ell}|$.
Then, with an absolute implied constant,
\begin{equation}\label{eq:bilinear}
 |\mathcal L_q|\ll
 C(\boldsymbol d)\|\boldsymbol\alpha\|_2\|\boldsymbol\beta\|_2\sqrt{MN}\|\boldsymbol\gamma\|_\infty
 \left(q^{-1/8}+(q/N^2)^{1/8}+(N/M)^{1/2}\right),
\end{equation}
where
\[
 C(\boldsymbol d)
 =2^s\left(5^s\prod_{i=1}^s(d_i+1)^4\right)^{1/4}
 =2^s5^{s/4}\prod_{i=1}^s(d_i+1).
\]
\end{lemma}

\begin{lemma}\label{lem:local-chebyshev-moments}
Let $k\in\{2,3\}$. For every fixed
$s,s_1,\ldots,s_{k-1}\in\mathbb Z_{\ge0}$, one has
\begin{equation}\label{eq:last-factor-moment}
 \lim_{X\to\infty}\sup_{\mathcal B}
 \Bigl|\bigl\langle U_s(Z_k/2)\bigr\rangle_{\mathcal B}-\1_{s=0}\Bigr|
 =0
\end{equation}
and
\begin{equation}\label{eq:joint-factor-moment}
 \lim_{X\to\infty}\sup_{\mathcal B}
 \Bigl|\Bigl\langle\prod_{i<k}U_{s_i}(Z_i/2)\Bigr\rangle_{\mathcal B}
       -\1_{s_1=\cdots=s_{k-1}=0}\Bigr|
 =0.
\end{equation}
In both suprema, $\mathcal B$ ranges over all admissible members of
$\mathcal M_X$. If this family is empty, we take both suprema to be $0$.
\end{lemma}
\begin{proof}
Let $\mathcal B\in\mathcal M_X$ be admissible.
For $k=2$, set $\eta=\xi/8$. By
\eqref{eq:admissible-exponents-two},
\[
 b_2-\tfrac34b_1
 =\bigl(b_1-\tfrac34b_2\bigr)+\tfrac74(b_2-b_1)\ge2\xi.
\]
Consequently, for both $(i,i')=(1,2)$ and $(i,i')=(2,1)$,
\[
 b_i-\tfrac34b_{i'}\ge2\xi.
\]
Fix either pair and let $p\in\mathbb P\cap\mathcal I_{i'}$. Since
$p\le(1+h)P_{i'}$, $0<b_{i'}<1$ and $P\asymp X$, we have
\[
 \frac{P_i}{p^{3/4+2\eta}}
 \ge\frac{P^{b_i-(3/4+2\eta)b_{i'}}}{(1+h)^{3/4+2\eta}}
 \gg_\xi X^{7\xi/4}.
\]
In particular, $P_i\ge p^{3/4+2\eta}$.
To apply Lemma~\ref{lem:prime-variable}, fix $s\ge1$ and
$P_i\le t\le(1+h)P_i$. Since $p\ge X^\xi$, we have
\[
 \frac{t}{2}\ge\frac{P_i}{2}\ge\frac12 p^{3/4+2\eta}>p^{3/4+\eta}.
\]
Define $j_*$ by
\[
 j_*=\max\{j\in\mathbb Z_{\ge0}:t/2^{j+1}>p^{3/4+\eta}\}.
\]
Then $p^{3/4+\eta}<t/2^{j_*+1}\le2p^{3/4+\eta}$.
\Needspace{8\baselineskip}
Applying Lemma~\ref{lem:prime-variable} and using \eqref{eq:local-trace},
we obtain, for some $\delta=\delta(\eta)>0$,
\begin{equation}\label{eq:dyadic-prime-partial-sum}
 \begin{aligned}[b]
 \biggl|\sum_{\substack{\ell\le t\\ \ell\in\mathbb P,\;(\ell,p)=1}}T_{p,s}(\ell)\biggr|
 &\le\sum_{j=0}^{j_*}
      \biggl|\sum_{\substack{t/2^{j+1}<\ell\le t/2^j\\ \ell\in\mathbb P,\;(\ell,p)=1}}T_{p,s}(\ell)\biggr|
      +\biggl|\sum_{\substack{\ell\le t/2^{j_*+1}\\ \ell\in\mathbb P,\;(\ell,p)=1}}T_{p,s}(\ell)\biggr|\\
 &\ll_{\eta,s}p^{-\delta}\sum_{j=0}^{j_*}\frac{t}{2^{j+1}}
              +(s+1)p^{3/4+\eta}\\
 &\ll_{\eta,s}t\,p^{-\delta}+p^{3/4+\eta}.
 \end{aligned}
\end{equation}
Let $\delta'=\xi\min(\delta,\eta)/2$. Since $T_{p,s}(p)=T_{p,s}(0)=0$
and $p\ge X^\xi$, \eqref{eq:dyadic-prime-partial-sum} gives
\begin{equation}\label{eq:prime-interval-cancel}
 \begin{aligned}[b]
 \biggl|\sum_{\ell\in\mathbb P\cap\mathcal I_i}T_{p,s}(\ell)\biggr|
 &\le\biggl|\sum_{\substack{\ell\le(1+h)P_i\\\ell\in\mathbb P}}T_{p,s}(\ell)\biggr|
 +\biggl|\sum_{\substack{\ell\le P_i\\\ell\in\mathbb P}}T_{p,s}(\ell)\biggr|\\
 &\ll_{\xi,s}P_iX^{-\delta'}.
 \end{aligned}
\end{equation}
The estimate \eqref{eq:prime-interval-cancel} holds uniformly for admissible
$\mathcal B$ and $p\in\mathbb P\cap\mathcal I_{i'}$. For
$\boldsymbol p\in\mathbb P^2\cap\mathcal B$, write $p=p_{i'}$ and
$\ell=p_i$. Then $n_{i'}=\ell$, so \eqref{eq:local-trace} gives
$U_s(Z_{i'}/2)=T_{p,s}(\ell)$. By \eqref{eq:normalized-tuple-average} and
$N_{\mathcal B}=N_iN_{i'}$, we have
\[
 \begin{aligned}
 \left|\left\langle U_s(Z_{i'}/2)\right\rangle_{\mathcal B}\right|
 &\le\frac{1}{N_iN_{i'}}
   \sum_{p\in\mathbb P\cap\mathcal I_{i'}}
   \left|\sum_{\substack{\ell\in\mathbb P\cap\mathcal I_i\\(\ell,p)=1}}
         T_{p,s}(\ell)\right|.
 \end{aligned}
\]
Since $\#(\mathbb P\cap\mathcal I_{i'})=N_{i'}$,
\eqref{eq:prime-interval-cancel} and \eqref{eq:primes-in-short-intervals}
give, uniformly for admissible $\mathcal B$,
\begin{equation}\label{eq:two-prime-marginal-moment}
 \left|\left\langle U_s(Z_{i'}/2)\right\rangle_{\mathcal B}\right|
 \ll_{\xi,s}\frac{P_i}{N_i}X^{-\delta'}
 \ll_{\xi,s}(\log X)^2X^{-\delta'}.
\end{equation}
Taking $i'=2$ in \eqref{eq:two-prime-marginal-moment} proves
\eqref{eq:last-factor-moment} for $s\ge1$.
Taking $i'=1$ and $s=s_1$ in \eqref{eq:two-prime-marginal-moment} proves
\eqref{eq:joint-factor-moment} for $s_1\ge1$. The cases $s=0$ and
$s_1=0$ follow from $U_0=1$.

For $k=3$, fix $1\le i\le3$, $s\ge1$, and
$p\in\mathbb P\cap\mathcal I_i$. To estimate
$\langle U_s(Z_i/2)\rangle_{\mathcal B}$, choose $M,N$ according to $i$:
\[
 \begin{array}{lll}
 \text{(i)}   & i=1: & M=P_3,\quad N=P_2,\\
 \text{(ii)}  & i=2: & M=P_3,\quad N=P_1,\\
 \text{(iii)} & i=3: & M=P_2,\quad N=P_1.
 \end{array}
\]
The admissibility conditions \eqref{eq:admissible-exponents-three} imply
\[
 2b_3-b_1\ge2\xi,\qquad 2b_3-b_2\ge2\xi,\qquad
 2b_2-b_3\ge4\xi.
\]
Since $P_j=P^{b_j}$ and $P\asymp X$, we have
\begin{equation}\label{eq:three-prime-lengths}
 p,\ N,\ M^2/p\gg_\xi X^\xi.
\end{equation}
For $m\sim M$ and $\ell\sim N$, take
\[
 \alpha_m=\1_{m\in\mathbb P\cap(M,(1+h)M]},\qquad
 \beta_\ell=\1_{\ell\in\mathbb P\cap(N,(1+h)N]}.
\]
For $\boldsymbol p\in\mathbb P^3\cap\mathcal B$ with $p_i=p$, write
$n_i=m\ell$, where $\alpha_m=\beta_\ell=1$. Then
\eqref{eq:local-trace} gives
\[
 U_s(Z_i/2)=T_{p,s}(m\ell).
\]
The intervals $\mathcal I_j$ are disjoint, so $(m\ell,p)=1$ whenever
$\alpha_m\beta_\ell\ne0$. Since $h\le1$, the definitions of
$\boldsymbol\alpha$ and $\boldsymbol\beta$ give
\[
 \|\boldsymbol\alpha\|_2^2\le2M,\qquad
 \|\boldsymbol\beta\|_2^2\le2N.
\]
Since $p\le(1+h)P_i\le4X$, \eqref{eq:three-prime-lengths} gives
\[
 p^{-1/4}+N^{-1/2}+p^{1/4}M^{-1/2}\sqrt{\log p}
 \ll_\xi X^{-\xi/8}.
\]
Consequently, \eqref{eq:single} yields
\begin{equation}\label{eq:single-factor-bilinear}
 \biggl|\sum_{\substack{m\sim M,\,\ell\sim N\\(m\ell,p)=1}}
       \alpha_m\beta_\ell T_{p,s}(m\ell)\biggr|
 \ll_{\xi,s}MN X^{-\xi/8}.
\end{equation}
The bound \eqref{eq:single-factor-bilinear} is uniform for
$p\in\mathbb P\cap\mathcal I_i$. By \eqref{eq:normalized-tuple-average},
we have
\[
 \begin{aligned}
 \left|\left\langle U_s(Z_i/2)\right\rangle_{\mathcal B}\right|
 &\le\frac{1}{N_{\mathcal B}}
   \sum_{p\in\mathbb P\cap\mathcal I_i}
   \left|\sum_{\substack{m\sim M,\,\ell\sim N\\(m\ell,p)=1}}
   \alpha_m\beta_\ell T_{p,s}(m\ell)\right|.
 \end{aligned}
\]
By \eqref{eq:primes-in-short-intervals},
\[
 \frac{N_{\mathcal B}}{N_i}
 =\prod_{j\ne i}N_j
 \asymp_\xi\prod_{j\ne i}\frac{P_j}{(\log X)^2}
 =\frac{MN}{(\log X)^4}.
\]
Thus \eqref{eq:single-factor-bilinear} gives, uniformly for admissible
$\mathcal B$,
\begin{equation}\label{eq:single-factor-moment}
 \left|\left\langle U_s(Z_i/2)\right\rangle_{\mathcal B}\right|
 \ll_{\xi,s}\frac{N_iMN}{N_{\mathcal B}}X^{-\xi/8}
 \ll_{\xi,s}(\log X)^4X^{-\xi/8}.
\end{equation}
Since $U_0=1$, \eqref{eq:single-factor-moment} with $i=3$ proves
\eqref{eq:last-factor-moment}. When $s_1s_2=0$,
\eqref{eq:joint-factor-moment} follows from $U_0=1$ and
\eqref{eq:single-factor-moment}.

It remains to prove \eqref{eq:joint-factor-moment} when $s_1,s_2\ge1$.
Here we follow the proof of Lemma~7.2 in \cite{FM2007}.
Fix $q\in\mathbb P\cap\mathcal I_1$, put $M=P_3$ and $N=P_2$, and define
\[
 \alpha_m=\1_{m\in\mathbb P\cap\mathcal I_3},\qquad
 \beta_\ell=\1_{\ell\in\mathbb P\cap\mathcal I_2},\qquad
 \gamma_{m,\ell}=
 \begin{cases}
 T_{\ell,s_2}(mq),&\ell\in\mathbb P\cap\mathcal I_2,\\
 0,&\text{otherwise}.
 \end{cases}
\]
The intervals are disjoint, so $(m\ell,q)=1$ whenever
$\alpha_m\beta_\ell\ne0$. For fixed $\ell$, the function
$m\mapsto\gamma_{m,\ell}$ is periodic modulo $\ell$, and
\eqref{eq:local-trace} gives
$\|\boldsymbol\gamma\|_\infty\le s_2+1$. Since $P_j=P^{b_j}$ and
$P\asymp X$, \eqref{eq:admissible-exponents-three} gives
\[
 \min\{q,N^2/q,M/N\}\gg_\xi X^\xi.
\]
For $\boldsymbol p\in\mathbb P^3\cap\mathcal B$ with $p_1=q$, write
$m=p_3$ and $\ell=p_2$. Then $n_1=m\ell$ and $n_2=mq$, so
\eqref{eq:local-trace} gives
\[
 U_{s_1}(Z_1/2)U_{s_2}(Z_2/2)
 =T_{q,s_1}(m\ell)T_{\ell,s_2}(mq).
\]
Since $\|\boldsymbol\alpha\|_2^2\le2M$ and
$\|\boldsymbol\beta\|_2^2\le2N$, \eqref{eq:bilinear} with
$s=1$, $q_1=q$ and $d_1=s_1$ gives
\begin{equation}\label{eq:mixed-factor-bilinear}
 \begin{aligned}[b]
 \left|\sum_{\ell\in\mathbb P\cap\mathcal I_2}\;
          \sum_{m\in\mathbb P\cap\mathcal I_3}
              T_{q,s_1}(m\ell)T_{\ell,s_2}(mq)\right|
 &\ll_{s_1,s_2} MN\bigl(q^{-1/8}+(q/N^2)^{1/8}+(N/M)^{1/2}\bigr)\\
 &\ll_{\xi,s_1,s_2} MN X^{-\xi/8}.
 \end{aligned}
\end{equation}
By \eqref{eq:normalized-tuple-average}, we have
\[
 \begin{aligned}
 \left|\left\langle U_{s_1}(Z_1/2)U_{s_2}(Z_2/2)
       \right\rangle_{\mathcal B}\right|
 &=\frac{1}{N_1N_2N_3}
   \left|\sum_{q\in\mathbb P\cap\mathcal I_1}\;
         \sum_{\ell\in\mathbb P\cap\mathcal I_2}\;
         \sum_{m\in\mathbb P\cap\mathcal I_3}
         T_{q,s_1}(m\ell)\,T_{\ell,s_2}(mq)\right|\\
 &\le\frac{1}{N_1N_2N_3}
   \sum_{q\in\mathbb P\cap\mathcal I_1}
   \left|\sum_{\ell\in\mathbb P\cap\mathcal I_2}
         \sum_{m\in\mathbb P\cap\mathcal I_3}
         T_{q,s_1}(m\ell)\,T_{\ell,s_2}(mq)\right|.
 \end{aligned}
\]
By \eqref{eq:primes-in-short-intervals},
\begin{equation}\label{eq:mixed-prime-count}
 N_2N_3\asymp_\xi\frac{MN}{(\log X)^4}.
\end{equation}
Combining \eqref{eq:mixed-prime-count} with
\eqref{eq:mixed-factor-bilinear} gives
\[
 \left|\left\langle U_{s_1}(Z_1/2)U_{s_2}(Z_2/2)
       \right\rangle_{\mathcal B}\right|
 \ll_{\xi,s_1,s_2}\frac{MN}{N_2N_3}X^{-\xi/8}
 \ll_{\xi,s_1,s_2}(\log X)^4X^{-\xi/8}.
\]
Together with the cases $s_1s_2=0$, this proves
\eqref{eq:joint-factor-moment} for $k=3$.
\end{proof}

\subsection{Marginal Sato--Tate laws}
We use Bernstein polynomials to extend \eqref{eq:last-factor-moment} and
\eqref{eq:joint-factor-moment} to continuous functions. This gives the
Sato--Tate law for $Z_k/2$ and the product Sato--Tate law for
$(Z_1/2,\ldots,Z_{k-1}/2)$.

For integers $d,m\ge1$, the polynomials
$U_0,\ldots,U_m$ form a basis for the polynomials of degree at most $m$,
since $\deg U_s=s$. The products $\prod_{i=1}^{d}U_{s_i}(t_i)$, with
$(s_1,\ldots,s_d)\in\{0,\ldots,m\}^d$, form a basis for the polynomials
of degree at most $m$ in each variable.

For $F\in C([-1,1]^d)$, define
\begin{multline*}
 (B_mF)(2x_1-1,\ldots,2x_d-1)
 =\sum_{r_1,\ldots,r_d=0}^m
 F(2r_1/m-1,\ldots,2r_d/m-1)\\
 \times\prod_{i=1}^d\binom{m}{r_i}x_i^{r_i}(1-x_i)^{m-r_i},
\end{multline*}
for $x_1,\ldots,x_d\in[0,1]$. The polynomial $B_mF$ has degree at most
$m$ in each variable. We use $d=1$ and $d=k-1$.

For $\rho>0$, write $\Omega_F(\rho)=
\sup_{\|x-y\|_\infty\le\rho}|F(x)-F(y)|$, where $x,y\in[-1,1]^d$.

For $u\in[0,1]$, define the binomial distribution
$\operatorname{Bin}(m,u)$ on $\{0,1,\ldots,m\}$ by
\[
 \operatorname{Bin}(m,u)(\{r\})
 =\frac{m!}{r!(m-r)!}u^r(1-u)^{m-r},
 \qquad r=0,\ldots,m.
\]

\begin{lemma}\label{lem:bernstein}
For $0<\rho<1$,
\begin{equation}\label{eq:bernstein-bound}
 \|B_mF-F\|_\infty\le
 \Omega_F(2\rho)+\frac{d\|F\|_\infty}{2m\rho^2}.
\end{equation}
In particular $\|B_mF-F\|_\infty\to0$ as $m\to\infty$.
\end{lemma}
\begin{proof}
Fix $x=(x_1,\ldots,x_d)\in[0,1]^d$, and let $J_1,\ldots,J_d$ be independent
random variables with $J_i\sim\operatorname{Bin}(m,x_i)$ for $1\le i\le d$.
Define the deterministic vector $t$ and the random vector $T$ by
\[
 t=(2x_1-1,\ldots,2x_d-1)\quad\text{and}\quad
 T=(2J_1/m-1,\ldots,2J_d/m-1).
\]
By independence and the definition of the Bernstein polynomial,
\[
 \begin{aligned}
 \mathbb E[F(T)]
 &=\sum_{r_1,\ldots,r_d=0}^{m}
 F(2r_1/m-1,\ldots,2r_d/m-1)
 \prod_{i=1}^{d}\binom{m}{r_i}x_i^{r_i}(1-x_i)^{m-r_i}\\
 &=(B_mF)(t).
 \end{aligned}
\]

Since $J_i\sim\operatorname{Bin}(m,x_i)$, we have
$\mathbb E[J_i/m]=x_i$ and
\[
 \operatorname{Var}(J_i/m)
 =\frac{\operatorname{Var}(J_i)}{m^2}
 =\frac{m x_i(1-x_i)}{m^2}
 =\frac{x_i(1-x_i)}{m}
 \le\frac{1}{4m}.
\]
For $0<\rho<1$, let
\[
 A=\left\{\max_{1\le i\le d}|J_i/m-x_i|\le\rho\right\}.
\]
By Chebyshev's inequality,
\begin{equation}\label{eq:bernstein-exception}
 \begin{aligned}[b]
 \Pr(A^c)
 &\le\sum_{i=1}^{d}\Pr\!\left(|J_i/m-x_i|>\rho\right)\\
 &\le\frac{1}{\rho^2}\sum_{i=1}^{d}\operatorname{Var}(J_i/m)\\
 &\le\frac{d}{4m\rho^2}.
 \end{aligned}
\end{equation}

\Needspace{5\baselineskip}
For every outcome in $A$, the definitions of $A$ and $T$ give
\[
 \|T-t\|_\infty
 =2\max_{1\le i\le d}|J_i/m-x_i|
 \le 2\rho.
\]
By the definition of $\Omega_F$, we obtain
$|F(T)-F(t)|\le\Omega_F(2\rho)$ on $A$. If $A^c$ occurs, the triangle inequality gives
\[
 |F(T)-F(t)|\le |F(T)|+|F(t)|\le 2\|F\|_\infty.
\]
Splitting the expectation over $A$ and $A^c$ and applying
\eqref{eq:bernstein-exception}, we obtain
\[
 \begin{aligned}
 |(B_mF)(t)-F(t)|
 &=\bigl|\mathbb E[F(T)-F(t)]\bigr|\\
 &\le\mathbb E\!\left[|F(T)-F(t)|\,\1_A\right]
     +\mathbb E\!\left[|F(T)-F(t)|\,\1_{A^c}\right]\\
 &\le\Omega_F(2\rho)\Pr(A)+2\|F\|_\infty\Pr(A^c)\\
 &\le\Omega_F(2\rho)+\frac{d\|F\|_\infty}{2m\rho^2}.
 \end{aligned}
\]
As $x$ ranges over $[0,1]^d$, the point $t$ ranges over $[-1,1]^d$.
The right-hand side is independent of $t$, so taking the supremum over $t$
gives \eqref{eq:bernstein-bound}.

For fixed $\rho$, letting $m\to\infty$ in \eqref{eq:bernstein-bound} gives
\[
 \limsup_{m\to\infty}\|B_mF-F\|_\infty\le\Omega_F(2\rho).
\]
Since $F$ is uniformly continuous on $[-1,1]^d$, we have
$\Omega_F(2\rho)\to0$ as $\rho\to0^+$. Hence $\|B_mF-F\|_\infty\to0$
as $m\to\infty$.
\end{proof}

Let $\mu_{\rm ST}$ be the Sato--Tate probability measure on $[-1,1]$,
with density $\dd\mu_{\rm ST}(t)=\frac2\pi\sqrt{1-t^2}\dd t$.
Its $d$-fold product on $[-1,1]^d$ is
$\dd\mu_{\rm ST}^{\otimes d}(t_1,\ldots,t_d)=\prod_{i=1}^d\dd\mu_{\rm ST}(t_i)$.

\begin{corollary}\label{cor:marginals}
Let $k\in\{2,3\}$, $0<\xi<1/8$, $f\in C([-1,1])$ and
$F\in C([-1,1]^{k-1})$ be fixed. Then, as $X\to\infty$, uniformly for
admissible $\mathcal B\in\mathcal M_X$, we have
\begin{equation}\label{eq:last-factor-test-limit}
 \left\langle f(Z_k/2)\right\rangle_{\mathcal B}
 =\int_{-1}^1 f(t)\dd\mu_{\rm ST}(t)+o(1)
\end{equation}
and
\begin{equation}\label{eq:joint-factor-test-limit}
 \left\langle F(Z_1/2,\ldots,Z_{k-1}/2)\right\rangle_{\mathcal B}
 =\int_{[-1,1]^{k-1}}F\dd\mu_{\rm ST}^{\otimes(k-1)}+o(1).
\end{equation}
\end{corollary}
\begin{proof}
For each integer $s\ge0$, the substitution $t=\cos v$ and the
orthogonality of the sine functions give
\begin{equation}\label{eq:st-chebyshev}
 \int_{-1}^{1}U_s(t)\dd\mu_{\rm ST}(t)
 =\frac{2}{\pi}\int_0^\pi\sin((s+1)v)\sin v\dd v
 =\1_{\{s=0\}}.
\end{equation}

\Needspace{9\baselineskip}
Fix an integer $m\ge1$ and put $d=k-1$. Expanding $B_mf$ and $B_mF$
in the corresponding Chebyshev bases, we obtain
$B_mf=\sum_{s=0}^{m}a_sU_s$ and
\begin{equation}\label{eq:bernstein-chebyshev-expansion}
 (B_mF)(t_1,\ldots,t_d)
 =\sum_{\boldsymbol s\in\{0,\ldots,m\}^d}
 c_{\boldsymbol s}\prod_{i=1}^{d}U_{s_i}(t_i),
\end{equation}
where $\boldsymbol s=(s_1,\ldots,s_d)$ and the coefficients depend only
on $f$, $F$ and $m$. By \eqref{eq:st-chebyshev} and the product structure
of $\mu_{\rm ST}^{\otimes d}$,
\[
 \int_{[-1,1]^d}\prod_{i=1}^{d}U_{s_i}(t_i)\dd\mu_{\rm ST}^{\otimes d}
 =\prod_{i=1}^{d}\1_{\{s_i=0\}}
 =\1_{\{\boldsymbol s=\boldsymbol 0\}}.
\]
\Needspace{11\baselineskip}
Since $U_0=1$, the expansions and \eqref{eq:st-chebyshev} give
\[
 \left\langle(B_mf)(Z_k/2)\right\rangle_{\mathcal B}
 -\int_{-1}^{1}B_mf\dd\mu_{\rm ST}
 =\sum_{s=1}^{m}a_s
 \left\langle U_s(Z_k/2)\right\rangle_{\mathcal B}
\]
and
\[
 \left\langle(B_mF)(Z_1/2,\ldots,Z_d/2)\right\rangle_{\mathcal B}
 -\int_{[-1,1]^d}B_mF\dd\mu_{\rm ST}^{\otimes d}
 =
 \sum_{\substack{\boldsymbol s\in\{0,\ldots,m\}^d\\
                  \boldsymbol s\ne\boldsymbol 0}}
 c_{\boldsymbol s}
 \left\langle\prod_{i=1}^{d}U_{s_i}(Z_i/2)\right\rangle_{\mathcal B}.
\]
\Needspace{9\baselineskip}
By \eqref{eq:last-factor-moment} and \eqref{eq:joint-factor-moment},
\begin{equation}\label{eq:polynomial-last-factor-limit}
 \lim_{X\to\infty}\sup_{\mathcal B}
 \left|\left\langle(B_mf)(Z_k/2)\right\rangle_{\mathcal B}
 -\int B_mf\dd\mu_{\rm ST}\right|=0
\end{equation}
and
\begin{equation}\label{eq:polynomial-moment-limit}
 \lim_{X\to\infty}\sup_{\mathcal B}
 \left|\left\langle(B_mF)(Z_1/2,\ldots,Z_d/2)\right\rangle_{\mathcal B}
 -\int B_mF\dd\mu_{\rm ST}^{\otimes d}\right|=0,
\end{equation}
where, for each $X$, the suprema are taken over all admissible
$\mathcal B\in\mathcal M_X$. If $\mathcal M_X$ contains no admissible
elements, the suprema are defined to be $0$.

By \eqref{eq:product} and \eqref{eq:normalized-tuple-average}, the
triangle inequality gives
\[
 \left|\left\langle f(Z_k/2)\right\rangle_{\mathcal B}
 -\int_{-1}^{1}f\dd\mu_{\rm ST}\right|
 \le 2\|f-B_mf\|_\infty
 +
 \left|\left\langle(B_mf)(Z_k/2)\right\rangle_{\mathcal B}
 -\int_{-1}^{1}B_mf\dd\mu_{\rm ST}\right|
\]
and
\begin{multline}\label{eq:polynomial-approximation-error}
 \left|\left\langle F(Z_1/2,\ldots,Z_d/2)\right\rangle_{\mathcal B}
 -\int_{[-1,1]^d}F\dd\mu_{\rm ST}^{\otimes d}\right|\\
 \le 2\|F-B_mF\|_\infty+
 \left|\left\langle(B_mF)(Z_1/2,\ldots,Z_d/2)\right\rangle_{\mathcal B}
 -\int_{[-1,1]^d}B_mF\dd\mu_{\rm ST}^{\otimes d}\right|.
\end{multline}
\Needspace{9\baselineskip}
For fixed $m$, applying
\eqref{eq:polynomial-last-factor-limit} and \eqref{eq:polynomial-moment-limit}
gives
\[
 \limsup_{X\to\infty}\sup_{\mathcal B}
 \left|\left\langle f(Z_k/2)\right\rangle_{\mathcal B}
 -\int f\dd\mu_{\rm ST}\right|
 \le 2\|f-B_mf\|_\infty
\]
and
\[
 \limsup_{X\to\infty}\sup_{\mathcal B}
 \left|\left\langle F(Z_1/2,\ldots,Z_d/2)\right\rangle_{\mathcal B}
 -\int F\dd\mu_{\rm ST}^{\otimes d}\right|
 \le 2\|F-B_mF\|_\infty.
\]
Letting $m\to\infty$ and applying Lemma~\ref{lem:bernstein} proves
\eqref{eq:last-factor-test-limit} and
\eqref{eq:joint-factor-test-limit}.
\end{proof}

\subsection{\texorpdfstring{A lower bound for $\langle Y\rangle_{\mathcal B}$}
  {A lower bound for \unichar{10216}Y\unichar{10217}\string_\unichar{8492}}}\label{subsec:lower-short-intervals}

To estimate $\langle Y\rangle_{\mathcal B}$ from below, we use the following
inequality, which allows us to apply the two parts of
Corollary~\ref{cor:marginals} separately. For a related approach based on
the rearrangement inequality, see Matom\"aki~\cite[Lemma~2.3]{Mat2011}.
For $k\in\{2,3\}$, let
$g_k\colon[0,1]\to[0,1]$ be continuous. Then for $x,y\in[0,1]$,
\begin{equation}\label{eq:st-pointwise-lower}
 xy\ge\int_0^y g_k(t)\dd t-\int_0^1(g_k(t)-x)_+\dd t.
\end{equation}
Indeed,
\[
 \int_0^y g_k(t)\dd t-xy
 =\int_0^y(g_k(t)-x)\dd t
 \le\int_0^1(g_k(t)-x)_+\dd t.
\]

For $k=2$ and $3$, we take
\[
 g_2(t)=\frac3{10}(1-t)+\frac58(1-t)^2,\qquad
 g_3(t)=\frac78(1-t)^4-3t(1-t)^9.
\]
For $0\le t\le1$, we have $0\le g_2(t)\le37/40$. Since
$0\le t(1-t)^5\le t(1-t)\le1/4$, we also have $0\le g_3(t)\le7/8$.
Thus both functions take values in $[0,1]$.

Let $\zeta_1,\zeta_2,\zeta_3$ be independent random variables with common
distribution given by the image of $\mu_{\rm ST}$ under $t\mapsto|t|$.
This distribution has density $\frac4\pi\sqrt{1-t^2}$ on $[0,1]$.
Write $Y_k=\prod_{a=2}^k\zeta_a$.

\begin{lemma}\label{lem:st-numerical}
Let $k\in\{2,3\}$ and let $\kappa_k$ be as in \eqref{eq:lower-constants}. Then
\begin{equation}\label{eq:st-test-lower}
 \int_0^1g_k(t)\Pr(Y_k\ge t)\dd t
 -\int_0^1\mathbb E[(g_k(t)-\zeta_1)_+]\dd t
 >\frac{\kappa_k}{2^k}.
\end{equation}
\end{lemma}
\begin{proof}
Write $A_k=\int_0^1g_k(t)\Pr(Y_k\ge t)\dd t$. To evaluate $A_k$,
let $m_j=\mathbb E[\zeta_1^j]$ for each integer $j\ge0$.
Using the density of $\zeta_1$ and substituting $u=x^2$, we obtain
\[
 \begin{aligned}
 m_j
 &=\frac4\pi\int_0^1 x^j\sqrt{1-x^2}\dd x\\
 &=\frac2\pi\int_0^1 u^{(j-1)/2}(1-u)^{1/2}\dd u\\
 &=\frac2\pi\,\mathrm B\!\left(\frac{j+1}{2},\frac32\right).
 \end{aligned}
\]
The recurrence formula $\mathrm B(a+1,b)=\frac{a}{a+b}\mathrm B(a,b)$ gives
\[
 m_{j+2}=\frac{j+1}{j+4}\,m_j,
 \qquad m_0=1,\qquad m_1=\frac4{3\pi}.
\]
Iterating this recurrence starting from $m_0$ and $m_1$, respectively,
we obtain, for each integer $r\ge0$,
\begin{equation}\label{eq:st-absolute-moments}
 m_{2r}=\frac{(2r)!}{4^r\,r!\,(r+1)!},\qquad
 m_{2r+1}=\frac{2^{2r+3}\,r!\,(r+1)!}{\pi(2r+3)!}.
\end{equation}
By independence, $\mathbb E[Y_k^j]=m_j^{\,k-1}$. Hence, for every
integer $j\ge0$,
\begin{equation}\label{eq:st-tail-moment}
 \int_0^1 t^j\Pr(Y_k\ge t)\dd t
 =\mathbb E\!\left[\int_0^{Y_k}t^j\dd t\right]
 =\frac{m_{j+1}^{\,k-1}}{j+1}.
\end{equation}
Applying \eqref{eq:st-tail-moment} to $g_2$ gives
\begin{equation}\label{eq:st-test-two}
 A_2=\frac{37}{40}m_1-\frac{31}{40}m_2+\frac5{24}m_3
    =\frac{121}{90\pi}-\frac{31}{160}.
\end{equation}
Similarly, expanding $g_3$ and using \eqref{eq:st-tail-moment}, we obtain
\begin{equation}\label{eq:st-test-three}
 A_3=\frac78\sum_{j=0}^4(-1)^j\binom4j\frac{m_{j+1}^{\,2}}{j+1}
       -3\sum_{j=0}^9(-1)^j\binom9j\frac{m_{j+2}^{\,2}}{j+2}.
\end{equation}

We next bound the second integral in \eqref{eq:st-test-lower}.
For $0\le z\le1$, the density of $\zeta_1$ gives
\begin{equation}\label{eq:st-positive-part-integral}
 \mathbb E[(z-\zeta_1)_+]
 =\frac4\pi\int_0^z(z-x)\sqrt{1-x^2}\dd x.
\end{equation}
The coefficients of $x^{2j}$ in the binomial expansion of
$\sqrt{1-x^2}$ are negative for $j\ge1$. Thus, for $0\le x\le1$,
\[
 \sqrt{1-x^2}\le 1-\frac{x^2}{2}-\frac{x^4}{8}
                     -\frac{x^6}{16}-\frac{5x^8}{128}.
\]
Inserting this bound into \eqref{eq:st-positive-part-integral} gives
\[
 \mathbb E[(z-\zeta_1)_+]\le\frac1\pi\left(2z^2-\frac{z^4}{6}-\frac{z^6}{60}
                              -\frac{z^8}{224}-\frac{z^{10}}{576}\right).
\]
For integers $n\ge0$, put $I_{k,n}=\int_0^1g_k(t)^n\dd t$.
Substituting $z=g_k(t)$ and integrating, we obtain
\begin{equation}\label{eq:st-test-correction}
 \int_0^1\mathbb E[(g_k(t)-\zeta_1)_+]\dd t\le\frac{C_k}{\pi},
\end{equation}
where
\[
 C_k=2I_{k,2}-\frac{I_{k,4}}6-\frac{I_{k,6}}{60}
               -\frac{I_{k,8}}{224}-\frac{I_{k,10}}{576}.
\]

The integrals $I_{k,n}$ can be evaluated explicitly. For $k=2$, the
binomial theorem gives
\begin{equation}\label{eq:st-test-powers-two}
 I_{2,n}=\sum_{j=0}^n\binom nj
 \left(\frac3{10}\right)^{n-j}\left(\frac58\right)^j\frac1{n+j+1}.
\end{equation}
For integers $0\le j\le n$, we have
\begin{equation}\label{eq:st-binomial-integral}
 \int_0^1t^j(1-t)^{4n+5j}\dd t
 =\mathrm B(j+1,4n+5j+1)
 =\frac{j!\,(4n+5j)!}{(4n+6j+1)!}.
\end{equation}
When $k=3$, expanding $g_3(t)^n$ and applying
\eqref{eq:st-binomial-integral} gives
\begin{equation}\label{eq:st-test-powers-three}
 I_{3,n}=\sum_{j=0}^n\binom nj
 \left(\frac78\right)^{n-j}(-3)^j
 \frac{j!\,(4n+5j)!}{(4n+6j+1)!}.
\end{equation}

By \eqref{eq:st-absolute-moments}, only the odd moments involve $\pi$,
and their squares all occur with positive coefficients in
\eqref{eq:st-test-three}. Thus, replacing $\pi$ by $355/113$ in
\eqref{eq:st-test-two} and \eqref{eq:st-test-three} gives lower bounds
for $A_2$ and $A_3$. Evaluating $C_2$ and $C_3$ by
\eqref{eq:st-test-powers-two} and \eqref{eq:st-test-powers-three},
respectively, we obtain the following bounds.
\[
 \begin{array}{c|c|c}
 k & \text{Lower bound for }A_k & \text{Upper bound for }C_k\\ \hline
 2 & 0.2341999 & 0.38648545\\
 3 & 0.0741913 & 0.12078110
 \end{array}
\]
Since $\pi>157/50$, we have
\[
 \begin{aligned}
 A_2-\frac{C_2}{\pi}
 &>0.2341999-0.38648545\cdot\frac{50}{157}>\frac19,\\
 A_3-\frac{C_3}{\pi}
 &>0.0741913-0.12078110\cdot\frac{50}{157}>\frac1{28}.
 \end{aligned}
\]
Together with \eqref{eq:st-test-correction} and \eqref{eq:lower-constants},
these inequalities prove \eqref{eq:st-test-lower}.
\end{proof}

\begin{lemma}\label{lem:local-absolute-moment}
Fix $k\in\{2,3\}$ and $0<\xi<1/8$. As $X\to\infty$, we have
\begin{equation}\label{eq:local-absolute-moment-lower}
 \sum_{\boldsymbol p\in\mathbb P^k\cap\mathcal B}
 |\Kl(1;p_1\cdots p_k)|
 \ge(\kappa_k-o_\xi(1))N_{\mathcal B}
\end{equation}
uniformly for admissible $\mathcal B\in\mathcal M_X$.
\end{lemma}
\begin{proof}
To apply Corollary~\ref{cor:marginals}, we define the continuous functions
\[
 f(t)=\int_0^1(g_k(v)-|t|)_+\dd v,\qquad
 F(t_1,\ldots,t_{k-1})=\int_0^{|t_1\cdots t_{k-1}|}g_k(v)\dd v,
\]
where $t,t_1,\ldots,t_{k-1}\in[-1,1]$.
In \eqref{eq:st-pointwise-lower}, take
\[
 x=\frac{|Z_k|}{2},\qquad
 y=\frac{|Z_1\cdots Z_{k-1}|}{2^{k-1}}.
\]
By \eqref{eq:product}, both $x$ and $y$ lie in $[0,1]$, and
\[
 xy=\frac{|Z_1\cdots Z_k|}{2^k}=\frac{Y}{2^k}.
\]
It follows from \eqref{eq:st-pointwise-lower} that
\begin{equation}\label{eq:local-separated-lower}
 2^{-k}Y\ge F(Z_1/2,\ldots,Z_{k-1}/2)-f(Z_k/2).
\end{equation}
Since $f$ and $F$ are continuous, Corollary~\ref{cor:marginals} and
Tonelli's theorem give, uniformly for admissible $\mathcal B$,
\begin{equation}\label{eq:local-last-factor}
 \begin{aligned}[b]
 \langle f(Z_k/2)\rangle_{\mathcal B}
 &=\mathbb E[f(\zeta_1)]+o_\xi(1)\\
 &=\int_0^1\mathbb E[(g_k(v)-\zeta_1)_+]\dd v+o_\xi(1)
 \end{aligned}
\end{equation}
and
\begin{equation}\label{eq:local-product-factor}
 \begin{aligned}[b]
 \langle F(Z_1/2,\ldots,Z_{k-1}/2)\rangle_{\mathcal B}
 &=\mathbb E\!\left[\int_0^{Y_k}g_k(v)\dd v\right]+o_\xi(1)\\
 &=\int_0^1g_k(v)\Pr(Y_k\ge v)\dd v+o_\xi(1).
 \end{aligned}
\end{equation}
Averaging \eqref{eq:local-separated-lower} over $\mathcal B$ and using
\eqref{eq:local-last-factor}, \eqref{eq:local-product-factor} and
Lemma~\ref{lem:st-numerical}, we obtain
\[
 \langle Y\rangle_{\mathcal B}\ge\kappa_k-o_\xi(1).
\]
By \eqref{eq:normalized-tuple-average}, this proves
\eqref{eq:local-absolute-moment-lower}.
\end{proof}

We sum \eqref{eq:local-absolute-moment-lower} with weights
$w_{\mathcal B}(\phi)$, following \cite[Sections~4.1--4.2]{Xi2015} and
\cite[Section~3.3]{XLII}.

\begin{proof}[Proof of Proposition~\ref{prop:low-moments}]
We may assume $\phi\ne0$. Since $\operatorname{supp}\phi$ is a compact
subset of $\mathcal R_k$, we can choose $0<\xi<1/8$ such that, for any
$a\in\operatorname{supp}\phi$,
\begin{equation}\label{eq:lower-support-margins}
 \begin{aligned}[b]
 \text{(i)}\quad k=2:\quad
 &a_1>4\xi,\quad a_2-a_1>4\xi,\quad a_1-\tfrac34a_2>4\xi,\\
 \text{(ii)}\quad k=3:\quad
 &a_1>4\xi,\quad a_2-a_1>4\xi,\quad a_3-a_2>4\xi,
 \quad a_2-\tfrac12a_3>4\xi.
 \end{aligned}
\end{equation}
Let $\mathcal B\in\mathcal M_X$ with $w_{\mathcal B}(\phi)>0$.
Then $\phi(b)>0$, so $b\in\operatorname{supp}\phi$. By
\eqref{eq:lower-support-margins}, $\mathcal B$ satisfies
\eqref{eq:admissible-exponents-two} if $k=2$ and
\eqref{eq:admissible-exponents-three} if $k=3$. Thus $\mathcal B$ is
admissible. For sufficiently large $X$, Lemma~\ref{lem:freeze} gives
$\mathbb P^k\cap\mathcal B\subset\mathcal N_k$. Hence
\eqref{eq:local-absolute-moment-lower} and \eqref{eq:product} yield
\begin{equation}\label{eq:local-weighted-moment-input}
 \sum_{\boldsymbol p\in\mathbb P^k\cap\mathcal B}Y(\boldsymbol p)
 \ge(\kappa_k-o_\xi(1))N_{\mathcal B}.
\end{equation}

Combining \eqref{eq:freeze} and \eqref{eq:count}, we obtain
\begin{equation}\label{eq:corollary-weighted-count}
 \frac{\log X}{X}\sum_{\mathcal B\in\mathcal M_X}
 w_{\mathcal B}(\phi)N_{\mathcal B}
 =S_{k,X}(\phi,1)+o(1)
 =\int_{\mathcal S_k}\phi\dd\nu_k+o(1).
\end{equation}
By \eqref{eq:product}, \eqref{eq:freeze} and
\eqref{eq:local-weighted-moment-input}, we obtain
\begin{equation}\label{eq:corollary-weighted-lower}
 \begin{aligned}[b]
 S_{k,X}(\phi,Y)
 &=\frac{\log X}{X}
 \sum_{\substack{\mathcal B\in\mathcal M_X\\w_{\mathcal B}(\phi)>0}}
 w_{\mathcal B}(\phi)
 \sum_{\boldsymbol p\in\mathbb P^k\cap\mathcal B}Y(\boldsymbol p)+o(1)\\
 &\ge(\kappa_k-o_\xi(1))\frac{\log X}{X}
 \sum_{\mathcal B\in\mathcal M_X}w_{\mathcal B}(\phi)N_{\mathcal B}-o(1).
 \end{aligned}
\end{equation}
Combining \eqref{eq:corollary-weighted-count} and
\eqref{eq:corollary-weighted-lower}, we obtain
\[
 \liminf_{X\to\infty}S_{k,X}(\phi,Y)
 \ge\kappa_k\int_{\mathcal S_k}\phi\dd\nu_k.\qedhere
\]
\end{proof}

\section{\texorpdfstring{Upper bounds for $S_{k,X}(\phi,Y)$ when $k\ge4$}
  {Upper bounds for S\string_\{k,X\}(\unichar{981},Y) when k\unichar{8805}4}}\label{sec:high}

For $k\ge4$, we use \eqref{eq:product} and the Cauchy--Schwarz inequality
to bound $S_{k,X}(\phi,Y)$ in terms of second moments of $\prod_{i\in B}Z_i$
with $B\subseteq[k]$. The choice of $B$ depends on the relative sizes of
the sums $a_I=\sum_{i\in I}a_i$, where $I\subseteq[k]$.
Let $\mathcal H_k$ be the union of the following hyperplanes over all
nonempty disjoint subsets $I,J\subseteq[k]$:
\begin{flalign}
 \text{\makebox[2em][l]{(i)}} &\{a\in\Sigma_k:a_I=\tfrac12\}, &&\notag\\
 \text{\makebox[2em][l]{(ii)}} &\{a\in\Sigma_k:a_I=a_J\}, &&\notag\\
 \text{\makebox[2em][l]{(iii)}} &\{a\in\Sigma_k:a_I=2a_J\}. &&\label{eq:cell-hyperplanes}
\end{flalign}
These hyperplanes divide $\mathcal S_k$ into finitely many open convex components. For any
component $U$, the signs of $a_I-\tfrac12$, $a_I-a_J$ and $a_I-2a_J$
do not change. Consequently, the boundary of $U$ in $\Sigma_k$ lies in
$\mathcal H_k$, which includes the hyperplanes $a_i=a_{i+1}$ for $i<k$.

\subsection{\texorpdfstring{Bilinear estimates and second moments of $\prod_{i\in B}Z_i$}{Bilinear estimates and second moments of \unichar{8719}\string_\{i\unichar{8712}B\} Z\string_i}}

For $E\subseteq[k]$, define
\[
V_E(\boldsymbol p)=\prod_{i\in E}T_{p_i,2}(n_i).
\]
In particular, we set $V_\varnothing=1$.
By $U_2(t)=4t^2-1$ and \eqref{eq:local-trace}, we have
$|T_{p_i,2}(n_i)|\le3$ and
\begin{equation}\label{eq:quadratic-trace}
 Z_i^2=1+T_{p_i,2}(n_i).
\end{equation}
For $\mathcal B=\mathcal I_1\times\cdots\times\mathcal I_k$ and a nonempty subset $A\subseteq[k]$, define
\[
P_A=\prod_{i\in A}P_i=P^{b_A},\qquad
\mathcal D_A=\left\{\prod_{i\in A}p_i:
p_i\in\mathbb P\cap\mathcal I_i\text{ for every }i\in A\right\}.
\]

\begin{lemma}\label{lem:split-cancel}
	Let $R,J,K$ be pairwise disjoint nonempty subsets of $[k]$ such that
	$[k]=R\cup J\cup K$, and let $R\subseteq E\subseteq R\cup J$.
	Let $\phi\in C_c(\Sigma_k)$ satisfy
	\[
	\operatorname{supp}\phi
	\subset\{a\in\mathcal S_k:a_R<2a_J,\ a_J<a_K\}.
	\]
	Then
	\[
	\lim_{X\to\infty}S_{k,X}(\phi,V_E)=0.
	\]
\end{lemma}
\begin{proof}
	We may take $\phi\ne0$. Choose $\xi>0$ so that
	\[
	2\xi<\min_{a\in\operatorname{supp}\phi}\quad\min_{1\le i\le k}a_i
	=\min\bigl\{a_i:a\in\operatorname{supp}\phi,\ 1\le i\le k\bigr\}.
	\]
	Fix $\mathcal B\in\mathcal M_X$ with $w_{\mathcal B}(\phi)\ne0$ and
	choose $p_i\in\mathcal I_i$ for each $i\in R$. Put
	\[
	q=\prod_{i\in R}p_i.
	\]
	For sufficiently large $X$, \eqref{eq:ordered-interval-separation} gives
	$(1+h)P_i<P_{i+1}$ for $1\le i<k$. Thus the intervals $\mathcal I_i$
	are pairwise disjoint. For nonempty $A\subseteq[k]$, each $d\in\mathcal D_A$
	has a unique prime factorization $d=\prod_{i\in A}p_i$ with
	$p_i\in\mathbb P\cap\mathcal I_i$ for $i\in A$.
	Since $(1+h)^k<2$,
	\[
	\mathcal D_A\subseteq(P_A,(1+h)^{|A|}P_A]\subseteq(P_A,2P_A].
	\]
	For $p_i\in\mathcal I_i$ with $i\notin R$, define the pair
	$(m,\ell)\in\mathcal D_K\times\mathcal D_J$, where
	\[
	m=\prod_{i\in K}p_i,\qquad \ell=\prod_{i\in J}p_i .
	\]
	Then $m\sim P_K$, $\ell\sim P_J$, $(m\ell,q)=1$ and $n=m\ell q$.
	We define
	\begin{equation}\label{eq:block-gamma-definition}
 \lowerequationtag{15pt}
		\gamma_{m,\ell}=
		\begin{cases}
			\displaystyle\prod_{i\in E\cap J}T_{p_i,2}\!\left(mq\frac{\ell}{p_i}\right),
			&\ell\in\mathcal D_J,\\
			0,&\ell\notin\mathcal D_J .
		\end{cases}
	\end{equation}
	For $\ell\in\mathcal D_J$, let $p_i$ be its prime factor in $\mathcal I_i$
	for $i\in J$. If $m\equiv m'\pmod{\ell}$, then
	\[
	mq\frac{\ell}{p_i}\equiv m'q\frac{\ell}{p_i}\pmod{p_i}.
	\]
	By the periodicity of $T_{p_i,2}$,
	\[
	\gamma_{m,\ell}
	=\prod_{i\in E\cap J}T_{p_i,2}\!\left(mq\frac{\ell}{p_i}\right)
	=\prod_{i\in E\cap J}T_{p_i,2}\!\left(m'q\frac{\ell}{p_i}\right)
	=\gamma_{m',\ell}.
	\]
	By \eqref{eq:local-trace} and \eqref{eq:block-gamma-definition},
	\begin{equation}\label{eq:block-gamma-bound}
		\|\boldsymbol\gamma\|_\infty\le3^{|E\cap J|}.
	\end{equation}
	Since $E=R\cup(E\cap J)$, \eqref{eq:block-gamma-definition} gives
	\begin{equation}\label{eq:block-inner-sum}
	 \sum_{\substack{p_i\in\mathbb P\cap\mathcal I_i\\i\notin R}}
	 \quad\prod_{i\in E}T_{p_i,2}(n_i)
	 =\sum_{\substack{m\sim P_K,\ \ell\sim P_J\\(m\ell,q)=1}}
	 \1_{\mathcal D_K}(m)\1_{\mathcal D_J}(\ell)\gamma_{m,\ell}
	 \prod_{i\in R}T_{p_i,2}\!\left(\frac{m\ell q}{p_i}\right).
	\end{equation}
	To apply \eqref{eq:bilinear}, we take $M=P_K$, $N=P_J$, and
	\[
		\alpha_m=\1_{\mathcal D_K}(m),\qquad
		\beta_\ell=\1_{\mathcal D_J}(\ell)
	\]
	in \eqref{eq:bilinear-form-definition}.
	Now we have
	\begin{equation}\label{eq:block-inner-bilinear-form}
		\sum_{\substack{p_i\in\mathbb P\cap\mathcal I_i\\i\notin R}}
		\prod_{i\in E}T_{p_i,2}(n_i)=\mathcal L_q
	\end{equation}
	and
	\begin{equation}\label{eq:block-bilinear-estimate}
	 |\mathcal L_q|\ll C(\boldsymbol d)\|\1_{\mathcal D_K}\|_2
	 \|\1_{\mathcal D_J}\|_2\sqrt{P_KP_J}\,
	 \|\boldsymbol\gamma\|_\infty
	 \bigl(q^{-1/8}+(q/P_J^2)^{1/8}+(P_J/P_K)^{1/2}\bigr),
	\end{equation}
	by \eqref{eq:bilinear}. Here $\boldsymbol d=(2,\ldots,2)$ has $|R|$ entries.
	For $i\in R$, summing \eqref{eq:block-inner-bilinear-form} over
	$p_i\in\mathbb P\cap\mathcal I_i$ gives
	\begin{equation}\label{eq:block-grouping}
		\begin{aligned}[b]
			\left|\sum_{\substack{p_i\in\mathbb P\cap\mathcal I_i\\1\le i\le k}}
			\quad\prod_{i\in E}T_{p_i,2}(n_i)\right|
			&=\left|\sum_{\substack{p_i\in\mathbb P\cap\mathcal I_i\\i\in R}}
			\mathcal L_q\right|\\
			&\le\sum_{\substack{p_i\in\mathbb P\cap\mathcal I_i\\i\in R}}
			|\mathcal L_q|.
		\end{aligned}
	\end{equation}
	The last sum in \eqref{eq:block-grouping} is taken over
	$p_i\in\mathbb P\cap(P_i,(1+h)P_i]$ independently for $i\in R$.
	
	Take
	\[
	2\delta=\min_{a\in\operatorname{supp}\phi}
	\min(a_R,2a_J-a_R,a_K-a_J).
	\]
	For $w_{\mathcal B}(\phi)\ne0$, we have $b\in\operatorname{supp}\phi$ and
	$P\asymp X$. Since $P_A=P^{b_A}$ and $P_R<q<2P_R$, the definition of
	$\delta$ gives $\min(q,P_J^2/q,P_K/P_J)\gg_k X^{2\delta}$.
	For $A=J,K$, $\mathcal D_A\subseteq(P_A,2P_A]$ gives
	\[
	\|\1_{\mathcal D_A}\|_2^2
	=\sum_{d\sim P_A}|\1_{\mathcal D_A}(d)|^2\le2P_A.
	\]
	Since $C(\boldsymbol d)\ll_k 1$, \eqref{eq:block-bilinear-estimate} and
	\eqref{eq:block-gamma-bound} give
	\begin{equation}\label{eq:block-fixed-modulus-bound}
		\begin{aligned}[b]
			|\mathcal L_q|
			&\ll_k \|\1_{\mathcal D_K}\|_2\|\1_{\mathcal D_J}\|_2
			(P_KP_J)^{1/2}
			\bigl(q^{-1/8}+(q/P_J^2)^{1/8}+(P_J/P_K)^{1/2}\bigr)\\
			&\ll_k P_KP_J X^{-\delta/4}.
		\end{aligned}
	\end{equation}
	Since $\prod_{i\in R}\#(\mathbb P\cap\mathcal I_i)\le2^{|R|}P_R$,
	\eqref{eq:block-grouping} and \eqref{eq:block-fixed-modulus-bound} give
	\begin{equation}\label{eq:block-prime-tuple-bound}
		\begin{aligned}[b]
			\left|\sum_{\substack{p_i\in\mathbb P\cap\mathcal I_i\\1\le i\le k}}
			\quad\prod_{i\in E}T_{p_i,2}(n_i)\right|
			&\ll_k P_RP_KP_J X^{-\delta/4}\\
			&=O_k(PX^{-\delta/4}).
		\end{aligned}
	\end{equation}
	For $\mathcal B\in\mathcal M_X$, we have $P\le2X$ and
	$|w_{\mathcal B}(\phi)|\le\|g\|_\infty\|\phi\|_\infty$.
	Combining \eqref{eq:freeze}, \eqref{eq:interval-product-count} and
	\eqref{eq:block-prime-tuple-bound} gives
	\[
	|S_{k,X}(\phi,V_E)|\ll_{k,\phi,g,\xi,\delta}
	(\log X)^{2k+1}X^{-\delta/4}+o(1).
	\]
	Consequently,
	\[
	\lim_{X\to\infty}S_{k,X}(\phi,V_E)=0 .\qedhere
	\]
\end{proof}

For $B\subseteq[k]$ and $a_B<1/2$, \eqref{eq:local-trace} and
\eqref{eq:quadratic-trace} give
\[
\prod_{i\in B}|Z_i|^2
=\prod_{i\in B}\bigl(1+U_2(Z_i/2)\bigr)
=\sum_{E\subseteq B}\prod_{i\in E}U_2(Z_i/2).
\]
In particular, for $E=\varnothing$, we define the empty product by
\[
\prod_{i\in E}U_2(Z_i/2)=1.
\]
The following lemma shows that the weighted sum corresponding to each
nonempty $E$ tends to zero as $X\to\infty$.

\begin{lemma}\label{lem:subset}
	Let $k\ge4$ and $I\subseteq[k]$. Suppose that $\phi\in C_c(\Sigma_k)$ and
	\[
	\operatorname{supp}\phi\subset\{a\in\mathcal S_k:a_I<1/2\}.
	\]
	For $(d_i)_{i\in I}\in\{0,2\}^I$,
	\begin{equation}\label{eq:proper}
 \lowerequationtag{12.5pt}
		\lim_{X\to\infty}S_{k,X}\!\left(\phi,\prod_{i\in I}U_{d_i}(Z_i/2)\right)
		=\begin{cases}
			\displaystyle\int_{\mathcal S_k}\phi\dd\nu_k,&d_i=0\text{ for all }i\in I,\\
			0,&d_i=2\text{ for some }i\in I .
		\end{cases}
	\end{equation}
\end{lemma}
\begin{proof}
	We may assume that $\phi$ is not identically zero. Set
	$E=\{i\in I:d_i=2\}$. Since $U_0=1$ and
	$U_2(Z_i/2)=T_{p_i,2}(n_i)$,
	\begin{equation}\label{eq:subset-product}
		\prod_{i\in I}U_{d_i}(Z_i/2)
		=\prod_{i\in E}U_2(Z_i/2)=V_E.
	\end{equation}
	If $E=\varnothing$, then $V_E=1$, so \eqref{eq:count} gives the first case
	of \eqref{eq:proper}. We henceforth assume $E\ne\varnothing$.
	For $|E|\ge2$, let $r$ be the smallest index in $E$. Set
	$R=\{r\}$, $J=E\setminus\{r\}$ and $K=[k]\setminus E$.
	For $a\in\operatorname{supp}\phi$, the ordering $a_1<\cdots<a_k$ gives
	$a_r<a_i$ for every $i\in J$. Together with $a_I<1/2$, this yields
	\[
	0<a_R=a_r<a_J\le a_E\le a_I<1/2<1-a_E=a_K .
	\]
	Thus Lemma~\ref{lem:split-cancel} gives
	\begin{equation}\label{eq:subset-multi-limit}
		\lim_{X\to\infty}S_{k,X}(\phi,V_E)=0.
	\end{equation}
	For $E=\{i\}$, choose $\xi>0$ so that
	$2\xi<\min_{a\in\operatorname{supp}\phi}\min_{u\in[k]}a_u$.
	Let $j=\min([k]\setminus\{i\})$ and $K=[k]\setminus\{i,j\}$.
	For $a\in\operatorname{supp}\phi$, the ordering of the coordinates and
	$k\ge4$ give
	\[
	a_j=\min_{u\in[k]\setminus\{i\}}a_u\le\frac{1-a_i}{k-1}\le\frac{1-a_i}{2}.
	\]
	Moreover,
	\[
	2a_K-a_i=(1-2a_i)+(1-a_i-2a_j)\ge1-2a_I>0 .
	\]
	Next, we fix $\mathcal B\in\mathcal M_X$ with $w_{\mathcal B}(\phi)\ne0$
	and choose $p=p_i\in\mathbb P\cap\mathcal I_i$.
	By \eqref{eq:ordered-interval-separation}, the intervals $\mathcal I_u$ are
	pairwise disjoint for sufficiently large $X$. Hence each $m\in\mathcal D_K$
	determines the primes $p_u$, $u\in K$, uniquely.
	Writing $\ell=p_j$ and $m=\prod_{u\in K}p_u$, we obtain
	\begin{equation}\label{eq:subset-single-group}
		\sum_{\substack{p_u\in\mathbb P\cap\mathcal I_u\\1\le u\le k,\ u\ne i}}
		T_{p_i,2}(n_i)
		=\sum_{\substack{m\sim P_K,\,\ell\sim P_j\\(m\ell,p)=1,\ \ell\in\mathcal D_{\{j\}}}}
		\1_{\mathcal D_K}(m)T_{p,2}(m\ell).
	\end{equation}
	Since $\operatorname{supp}\phi$ is compact, we may put
	\[
	2\delta:=\min_{a\in\operatorname{supp}\phi}\min\{a_i,a_j,2a_K-a_i\}>0 .
	\]
	Therefore, for $P_i<p<2P_i$, we have
	\[
	p,\ P_j,\ P_K^2/p\gg_k X^{2\delta}.
	\]
	Consequently, we have
	\[
	p^{-1/4}+P_j^{-1/2}+(p/P_K^2)^{1/4}\sqrt{\log p}
	\ll_{\delta,k} X^{-\delta/4}.
	\]
	For $\alpha_m=\1_{\mathcal D_K}(m)$ and
	$\beta_\ell=\1_{\mathcal D_{\{j\}}}(\ell)$,
	\[
	\|\boldsymbol\alpha\|_2^2
	=\sum_{m\sim P_K}|\1_{\mathcal D_K}(m)|^2\le2P_K,\qquad
	\|\boldsymbol\beta\|_2^2
	=\sum_{\ell\sim P_j}|\1_{\mathcal D_{\{j\}}}(\ell)|^2\le2P_j.
	\]
	Thus \eqref{eq:single}, applied to $T_{p,2}$, yields
	\begin{equation}\label{eq:subset-single-bilinear}
		\left|\sum_{\substack{m\sim P_K,\,\ell\sim P_j\\(m\ell,p)=1}}
		\alpha_m\beta_\ell T_{p,2}(m\ell)\right|
		\ll_{\delta,k}P_KP_j X^{-\delta/4}.
	\end{equation}
	The interval $\mathcal I_i$ contains at most $2P_i$ primes.
	Since $P_iP_KP_j=P\ll X$, \eqref{eq:subset-single-group} and
	\eqref{eq:subset-single-bilinear} give
	\begin{equation}\label{eq:subset-single-tuple-sum}
		\begin{aligned}[b]
			\left|\sum_{\substack{p_u\in\mathbb P\cap\mathcal I_u\\1\le u\le k}}
			T_{p_i,2}(n_i)\right|
			&\le\sum_{p\in\mathbb P\cap\mathcal I_i}
			\left|\sum_{\substack{m\sim P_K,\,\ell\sim P_j\\(m\ell,p)=1}}
			\alpha_m\beta_\ell T_{p,2}(m\ell)\right|\\
			&\ll_{\delta,k}P_iP_KP_j X^{-\delta/4}\\
			&\ll_{\delta,k}X^{1-\delta/4}.
		\end{aligned}
	\end{equation}
	Moreover, we have $|V_{\{i\}}|\le3$ and
	$|w_{\mathcal B}(\phi)|\le\|g\|_\infty\|\phi\|_\infty$.
	By \eqref{eq:interval-product-count}, $\#\mathcal M_X\ll_k(\log X)^{2k}$.
	Together with these bounds, \eqref{eq:freeze} and
	\eqref{eq:subset-single-tuple-sum} give
	\begin{equation}\label{eq:subset-single-global}
		\begin{aligned}[b]
			|S_{k,X}(\phi,V_{\{i\}})|
			&\le\frac{\log X}{X}
			\sum_{\substack{\mathcal B\in\mathcal M_X\\w_{\mathcal B}(\phi)\ne0}}
			|w_{\mathcal B}(\phi)|
			\left|\sum_{\substack{p_u\in\mathbb P\cap\mathcal I_u\\1\le u\le k}}
			T_{p_i,2}(n_i)\right|+o(1)\\
			&\ll_{k,\phi,g,\xi,\delta}
			\frac{\log X}{X}(\log X)^{2k}X^{1-\delta/4}+o(1).
		\end{aligned}
	\end{equation}
	For a nonempty set $E$, \eqref{eq:subset-multi-limit},
	\eqref{eq:subset-single-global} and \eqref{eq:subset-product} give
	\[
	\lim_{X\to\infty}
	S_{k,X}\!\left(\phi,\prod_{i\in I}U_{d_i}(Z_i/2)\right)
	=\lim_{X\to\infty}S_{k,X}(\phi,V_E)=0.\qedhere
	\]
\end{proof}

For every $C\subseteq[k]$, expanding \eqref{eq:quadratic-trace} gives
\begin{equation}\label{eq:second-moment-expansion}
	\prod_{i\in C}Z_i^2
	=\prod_{i\in C}(1+T_{p_i,2}(n_i))=\sum_{E\subseteq C}V_E.
\end{equation}

\begin{corollary}\label{cor:subset-moment}
	Let $k\ge4$ and $B\subseteq[k]$. Suppose that $\phi\in C_c(\Sigma_k)$ and
	\[
	\operatorname{supp}\phi\subset\{a\in\mathcal S_k:a_B<1/2\}.
	\]
	Then
	\[
	\lim_{X\to\infty}S_{k,X}\!\left(\phi,\prod_{i\in B}Z_i^2\right)
	=\int_{\mathcal S_k}\phi\dd\nu_k.
	\]
\end{corollary}
\begin{proof}
	For $E\subseteq B$, put $d_i=2$ if $i\in E$ and $d_i=0$ otherwise.
	By \eqref{eq:subset-product} and Lemma~\ref{lem:subset} with $I=B$,
	\[
	\lim_{X\to\infty}S_{k,X}(\phi,V_E)
	=\begin{cases}
		\displaystyle\int_{\mathcal S_k}\phi\dd\nu_k,&E=\varnothing,\\
		0,&E\ne\varnothing.
	\end{cases}
	\]
	The sum in \eqref{eq:second-moment-expansion} is finite. Hence
	\[
	\lim_{X\to\infty}S_{k,X}\!\left(\phi,\prod_{i\in B}Z_i^2\right)
	=\sum_{E\subseteq B}\lim_{X\to\infty}S_{k,X}(\phi,V_E)
	=\int_{\mathcal S_k}\phi\dd\nu_k .\qedhere
	\]
\end{proof}

\Needspace{9\baselineskip}
\subsection{\texorpdfstring{An upper bound for $S_{k,X}(\phi,Y)$}
  {An upper bound for S\string_\{k,X\}(\unichar{981},Y)}}

To apply the Cauchy--Schwarz inequality in the case $a_k<1/2$,
we first establish the following partition of $[k]$.

\begin{lemma}\label{lem:cell-partition}
	Let $U$ be a connected component of $\mathcal S_k\setminus\mathcal H_k$
	on which $a_k<1/2$. There are disjoint nonempty sets $A,B$ with
	$[k]=A\cup B$ and a nonempty proper subset $J\subsetneq B$ such that,
	for every $x\in U$,
	\begin{equation}\label{eq:cell-signs}
		x_A<\tfrac12,\qquad x_J<x_A,\qquad x_{B\setminus J}<2x_J.
	\end{equation}
\end{lemma}
\begin{proof}
	Fix $a\in U$ and choose $A\subseteq[k]$ such that
	\[
	a_A=\max_{\substack{I\subseteq[k]\\a_I<1/2}}a_I.
	\]
	Put $B=[k]\setminus A$.
	
	We first show that $a_A\ge1/4$. If $a_k\ge1/4$, then
	$a_{\{k\}}=a_k<1/2$. Therefore,
	\[
	a_A\ge a_{\{k\}}=a_k\ge\tfrac14.
	\]
	If $a_k<1/4$, choose
	\[
	j=\min\left\{t\in[k]:\sum_{i=1}^t a_i\ge1/4\right\}.
	\]
	Then
	\[
	\tfrac14\le\sum_{i=1}^j a_i<\tfrac14+a_j<\tfrac12
	\quad\Longrightarrow\quad a_A\ge\tfrac14.
	\]
	In both cases,
	\[
	\tfrac12<a_B=1-a_A\le\tfrac34.
	\]
	
	\Needspace{7\baselineskip}
	Recall $B=[k]\setminus A$ and put $d=|B|$. List its elements as
	$i_1,\ldots,i_d$ with $a_{i_1}>\cdots>a_{i_d}$.
	
	Choose $J=\{i_1,\ldots,i_u\}$, where
	\[
	u=\min\left\{1\le t\le d:\sum_{v=1}^t a_{i_v}>a_B/3\right\}.
	\]
	If $a_{i_1}>a_B/3$, then
	\[
	u=1,\qquad a_B/3<a_J=a_{i_1}\le a_k<1/2.
	\]
	If $a_{i_1}\le a_B/3$, the definition of $u$ gives
	\[
	a_B/3<a_J\le a_B/3+a_{i_u}\le2a_B/3\le1/2.
	\]
	
	Since $a_A\ge1/4$, the set $A$ is nonempty, so $J$ is a nonempty
	proper subset of $[k]$. Recall from \eqref{eq:cell-hyperplanes} that
	$\{x\in\Sigma_k:x_J=1/2\}\subseteq\mathcal H_k$. Since
	$a\notin\mathcal H_k$, the preceding bounds give $a_J<1/2$.
	The inequality $a_B>1/2$ then implies $J\subsetneq B$.
	
	By maximality, we know that $a_J\le a_A$. Since $A$ and $J$ are nonempty and disjoint, $a_J=a_A$ would imply
	$a\in\mathcal H_k$ by \eqref{eq:cell-hyperplanes}, contrary to
	$a\notin\mathcal H_k$. Hence $a_J<a_A$. The inequality $a_J>a_B/3$ also gives
	\[
	a_{B\setminus J}=a_B-a_J<2a_J.
	\]
	
	Next, we prove \eqref{eq:cell-signs}. By \eqref{eq:cell-hyperplanes},
	\begin{equation}\label{eq:cell-boundaries}
		\bigl\{x\in\Sigma_k:x_A=\tfrac12\ \text{or}\ x_A=x_J
		\ \text{or}\ x_{B\setminus J}=2x_J\bigr\}
		\subseteq\mathcal H_k.
	\end{equation}
	Since $U\cap\mathcal H_k=\varnothing$, \eqref{eq:cell-boundaries} shows that
	$1/2-x_A$, $x_A-x_J$ and $2x_J-x_{B\setminus J}$ are
	nonzero on $U$.
	They are continuous and $U$ is connected, so their signs do not change
	on $U$. At $a$, we have
	\[
	a_A<1/2,\qquad a_J<a_A,\qquad a_{B\setminus J}<2a_J.
	\]
	Hence the functions $1/2-x_A$, $x_A-x_J$, and $2x_J-x_{B\setminus J}$
	are positive on $U$, proving \eqref{eq:cell-signs}.
\end{proof}

\Needspace{10\baselineskip}
To estimate the contribution of moduli with at least four prime factors in
Section~\ref{sec:transfer}, we use the following upper bound for
$S_{k,X}(\phi,Y)$. Its proof combines the preceding estimates with the
Cauchy--Schwarz inequality.

\begin{proposition}\label{prop:high-moments}
	Fix $k\ge4$. Let $U$ be a connected component of
	$\mathcal S_k\setminus\mathcal H_k$. If $0\le\phi\in C_c(\Sigma_k)$ and
	$\operatorname{supp}\phi\subset U$, then
	\begin{equation}\label{eq:high-region}
		\limsup_{X\to\infty}S_{k,X}(\phi,Y)
		\le \int_{\mathcal S_k}c_k\phi\dd\nu_k,
	\end{equation}
	where $c_k(a)=1+\1_{a_k>1/2}$ for $a\in\mathcal S_k$.
\end{proposition}
\begin{proof}
	Recall from \eqref{eq:test} that
	\[
	S_{k,X}(\phi,V)=\frac{\log X}{X}
	\sum_{\boldsymbol p\in\mathcal N_k}
	g\!\left(\frac{p_1\cdots p_k}{X}\right)
	\phi(\mathbf a(\boldsymbol p))V(\boldsymbol p).
	\]
	
	As $\{a\in\Sigma_k:a_k=1/2\}\subseteq\mathcal H_k$ and $U$ is connected,
	either $a_k>1/2$ or $a_k<1/2$ holds on $U$.
	
	Suppose first that $a_k>1/2$ on $U$. Take $A=[k-1]$.
	Then $a_A=1-a_k<1/2$.
	
	Since $g,\phi\ge0$, $Y=|Z_k|\prod_{i\in A}|Z_i|$ and $|Z_k|\le2$, we apply
	the Cauchy--Schwarz inequality to the sum
	$S_{k,X}\!\left(\phi,\prod_{i\in A}|Z_i|\right)$ to obtain
	\begin{equation}\label{eq:cell-large-cs}
		0\le S_{k,X}(\phi,Y)
		\le2\left(S_{k,X}(\phi,1)\,
		S_{k,X}\!\left(\phi,\prod_{i\in A}|Z_i|^2\right)\right)^{1/2}.
	\end{equation}
	For the first factor in \eqref{eq:cell-large-cs}, we recall from \eqref{eq:count} that
	\begin{equation}\label{eq:cell-large-first-limit}
		\lim_{X\to\infty}S_{k,X}(\phi,1)
		=\int_{\mathcal S_k}\phi\,\dd\nu_k.
	\end{equation}
	Since $a_A<1/2$ on $\operatorname{supp}\phi$, we apply
	Corollary~\ref{cor:subset-moment} with $B=A$ to obtain
	\begin{equation}\label{eq:cell-large-moment-limits}
		\lim_{X\to\infty}S_{k,X}\!\left(\phi,\prod_{i\in A}|Z_i|^2\right)
		=\int_{\mathcal S_k}\phi\,\dd\nu_k.
	\end{equation}
	By \eqref{eq:cell-large-cs}, \eqref{eq:cell-large-first-limit} and
	\eqref{eq:cell-large-moment-limits}, we obtain
	\begin{equation}\label{eq:cell-large-upper}
		\limsup_{X\to\infty}S_{k,X}(\phi,Y)
		\le2\int_{\mathcal S_k}\phi\,\dd\nu_k .
	\end{equation}
	
	Suppose now that $a_k<1/2$ on $U$. Choose $A,B,J$ as in
	Lemma~\ref{lem:cell-partition}. By \eqref{eq:cell-signs}, we have
	$x_J<x_A<1/2$ for every $x\in U$. Since $\operatorname{supp}\phi\subset U$,
	Corollary~\ref{cor:subset-moment} gives, for $C\in\{A,J\}$,
	\begin{equation}\label{eq:cell-two-moments}
		\lim_{X\to\infty}S_{k,X}\!\left(\phi,\prod_{i\in C}Z_i^2\right)
		=\int_{\mathcal S_k}\phi\dd\nu_k.
	\end{equation}
	Since $x_B=1-x_A>1/2$ on $U$, we use \eqref{eq:second-moment-expansion}
	to compare the second moments for $B$ and $J$. As $J\subsetneq B$, we have
	\begin{equation}\label{eq:cell-b-split}
		S_{k,X}\!\left(\phi,\prod_{i\in B}Z_i^2\right)
		=S_{k,X}\!\left(\phi,\prod_{i\in J}Z_i^2\right)
		+\sum_{\substack{E\subseteq B\\E\nsubseteq J}}S_{k,X}(\phi,V_E).
	\end{equation}
	For each $E\subseteq B$ with $E\nsubseteq J$, put
	$R=E\setminus J$ and $K=[k]\setminus(R\cup J)$. Then $R,J,K$ form
	a partition of $[k]$ into nonempty sets, with $A\subseteq K$ and
	$R\subseteq E\subseteq R\cup J$. For $x\in U$, \eqref{eq:cell-signs} gives
	\[
	x_R\le x_{B\setminus J}<2x_J,\qquad x_J<x_A\le x_K.
	\]
	Thus Lemma~\ref{lem:split-cancel} gives
	\begin{equation}\label{eq:cell-mixed-zero}
		\lim_{X\to\infty}S_{k,X}(\phi,V_E)=0.
	\end{equation}
	Since the sum in \eqref{eq:cell-b-split} is finite, \eqref{eq:cell-mixed-zero}
	shows that \eqref{eq:cell-two-moments} also holds for $C=B$.

	Since $A$ and $B$ partition $[k]$, \eqref{eq:product} gives
	$Y=\prod_{i\in A}|Z_i|\prod_{i\in B}|Z_i|$. As $g,\phi\ge0$,
	the Cauchy--Schwarz inequality and \eqref{eq:cell-two-moments}
	with $C=A$ and $C=B$ give
	\begin{equation}\label{eq:cell-small-upper}
		\begin{aligned}[b]
			\limsup_{X\to\infty}S_{k,X}(\phi,Y)
			&\le\lim_{X\to\infty}\left(
			S_{k,X}\!\left(\phi,\prod_{i\in A}|Z_i|^2\right)
			S_{k,X}\!\left(\phi,\prod_{i\in B}|Z_i|^2\right)\right)^{1/2}\\
			&=\int_{\mathcal S_k}\phi\,\dd\nu_k .
		\end{aligned}
	\end{equation}
	Thus \eqref{eq:cell-large-upper} and \eqref{eq:cell-small-upper} give
	\[
	\limsup_{X\to\infty}S_{k,X}(\phi,Y)
	\le\int_{\mathcal S_k}c_k\phi\dd\nu_k.\qedhere
	\]
\end{proof}

\section{Estimates for integrals of the limiting sieve weight}\label{sec:tails}

The lower and upper bounds for $S_{k,X}(\phi,Y)$ in
Sections~\ref{sec:averages} and~\ref{sec:high} will be used to prove
\eqref{eq:layer-excess}.

For $k\ge2$, $a\in\Sigma_k$ and $\tau>0$, write
\begin{equation}\label{eq:delta-tau-definition}
 \Delta_{k,\tau}(a)=\sum_{J\subseteq[k]}(-1)^{|J|}(1-a_J/\tau)_+^2 .
\end{equation}
At $\tau=1/2$, \eqref{eq:delta-tau-definition} agrees with
\eqref{eq:limiting-weight}. For $\epsilon$ as in \eqref{eq:scales},
$0<d_\epsilon\le4\epsilon(\log^2(1/\epsilon)+2)$, so
$\theta\to1/2$ as $\epsilon\to0^+$. Let $m(a)=\min_{1\le i\le k}a_i$
and define
\begin{equation}\label{eq:approx-weight-definition}
 F_{k,\epsilon}(a)=\1_{m(a)>\epsilon}\Delta_{k,\theta}(a).
\end{equation}
For each $k\ge2$ denote the integral of the absolute value of the limiting weight by
\begin{equation}\label{eq:Ik-Jk}
 I_k=\int_{\mathcal S_k}|\Delta_k(a)|\dd\nu_k(a).
\end{equation}

Here $\kappa_2,\kappa_3$ are defined in \eqref{eq:lower-constants},
and $c_k(a)=1+\1_{a_k>1/2}$ is the coefficient in \eqref{eq:high-region}.

\begin{proposition}\label{prop:comparison}
We have
\begin{equation}\label{eq:limiting-gap}
 \sum_{k=2}^3\kappa_k\int_{\mathcal R_k}|\Delta_k|\dd\nu_k
 -\sum_{k\ge4}\int_{\mathcal S_k}c_k|\Delta_k|\dd\nu_k
   >\frac1{250}.
\end{equation}
The infinite series in \eqref{eq:limiting-gap} converges absolutely.
\end{proposition}

The proof of Proposition~\ref{prop:comparison} is given at the end of
Section~\ref{subsec:comparison-integrals}.

\Needspace{6\baselineskip}
The following lemma shows that the terms with even $k\ge4$ vanish in
\eqref{eq:limiting-gap}.

\begin{lemma}\label{lem:vanish}
Let $k\ge4$ and $a\in\Sigma_k$. If $k$ is even or
$\max_{1\le i\le k}a_i\ge1/2$, then $\Delta_k(a)=0$.
\end{lemma}
\begin{proof}
Let $Q(x)=(1+2x)^2$. For any $b,c>0$, we have
$\nabla_bQ(x)=4b(1+2x-b)$ and $\nabla_c\nabla_bQ(x)=8bc$.
For $I\subseteq[k]$ with $|I|\ge3$, Lemma~\ref{lem:finite-difference}
therefore gives
\begin{equation}\label{eq:quadratic-difference}
 \sum_{J\subseteq I}(-1)^{|J|}Q(-a_J)
 =\left(\prod_{i\in I}\nabla_{a_i}\right)Q(0)=0.
\end{equation}

Suppose first that $k$ is even. For $J\subseteq[k]$,
\[
 a_{[k]\setminus J}=1-a_J,\qquad
 (-1)^{|[k]\setminus J|}=(-1)^{|J|}.
\]
Replacing $J$ by $[k]\setminus J$ in \eqref{eq:limiting-weight} yields
\begin{equation}\label{eq:even-weight-complement}
 \Delta_k(a)=\sum_{J\subseteq[k]}(-1)^{|J|}(2a_J-1)_+^2.
\end{equation}
Adding \eqref{eq:limiting-weight} and \eqref{eq:even-weight-complement}, and
using $t_+^2+(-t)_+^2=t^2$ and \eqref{eq:quadratic-difference}, we obtain
\[
 2\Delta_k(a)
 =\sum_{J\subseteq[k]}(-1)^{|J|}
       \bigl((1-2a_J)_+^2+(2a_J-1)_+^2\bigr)
 =\sum_{J\subseteq[k]}(-1)^{|J|}Q(-a_J)=0.
\]

Now suppose that $\max_i a_i\ge1/2$,
and choose $i\in[k]$ with $a_i\ge1/2$.
For $J\subseteq[k]$, we have $a_J\ge a_i\ge1/2$ if $i\in J$,
and $a_J\le1-a_i\le1/2$ if $i\notin J$. Hence
\[
 (1-2a_J)_+^2=
 \begin{cases}
 0,&i\in J,\\
 Q(-a_J),&i\notin J.
 \end{cases}
\]
Since $|[k]\setminus\{i\}|=k-1\ge3$,
\eqref{eq:limiting-weight} and \eqref{eq:quadratic-difference} give
\[
 \Delta_k(a)=\sum_{J\subseteq[k]\setminus\{i\}}(-1)^{|J|}Q(-a_J)=0.\qedhere
\]
\end{proof}

\subsection{Lower bounds for the integrals over
  \texorpdfstring{$\mathcal R_2$ and $\mathcal R_3$}{\unichar{8475}\unichar{8322} and \unichar{8475}\unichar{8323}}}

We estimate $\int_{\mathcal R_k}\Delta_k\dd\nu_k$ for $k=2,3$.

\begin{lemma}\label{lem:lower-two}
For $k=2$, we have
\[
 \int_{\mathcal R_2}\Delta_2\dd\nu_2=\frac27.
\]
\end{lemma}
\begin{proof}
For $a=(x,1-x)\in\mathcal S_2$,
\[
 \Delta_2(a)=1-(1-2x)^2=4x(1-x),\qquad
 a\in\mathcal R_2\quad\Longleftrightarrow\quad\frac37<x<\frac12.
\]
Consequently,
\[
 \int_{\mathcal R_2}\Delta_2\dd\nu_2
 =4\int_{3/7}^{1/2}\dd x=\frac27.\qedhere
\]
\end{proof}

\begin{lemma}\label{lem:lower-three}
For $k=3$, we have
\[
 \int_{\mathcal R_3}\Delta_3\dd\nu_3
 \ge 8\log(4/3)-\frac53.
\]
\end{lemma}
\begin{proof}
For $a=(x,y,w)\in\mathcal S_3$, \eqref{eq:lower-regions} gives
\[
 a\in\mathcal R_3\quad\Longleftrightarrow\quad 2y>w.
\]
If $w<1/2$, then
\[
 2y>x+y=1-w>w .
\]
Thus $\mathcal R_3\cap\{w<1/2\}=\{a\in\mathcal S_3:w<1/2\}$.
For $a\in\mathcal S_3$ with $w<1/2$, \eqref{eq:limiting-weight} gives
\[
 \begin{aligned}
 \Delta_3&=1-\sum_{t\in\{x,y,w\}}(1-2t)^2\\
 &=16xyw+2(1-2x)(1-2y)(1-2w)\\
 &\ge16xyw .
 \end{aligned}
\]
Write $w=1-x-y$. Taking $k=3$ in \eqref{eq:simplex-density} gives
\begin{equation}\label{eq:three-coordinate-measure}
 \dd\nu_3(a)=\frac{\dd x\dd y}{xyw}.
\end{equation}
In these coordinates,
\[
 0<x<y<w<\tfrac12
 \quad\Longleftrightarrow\quad
 0<x<\tfrac13,\qquad
 \max\bigl(x,\tfrac12-x\bigr)<y<\frac{1-x}{2}.
\]
On this region $\Delta_3/(xyw)\ge16$. Using
\eqref{eq:three-coordinate-measure} and splitting the integral at
$x=1/4$, we obtain
\begin{equation}\label{eq:three-small-w}
 \begin{aligned}[b]
 \int_{\substack{a\in\mathcal S_3\\w<1/2}}\Delta_3\dd\nu_3
 &\ge16\int_{\substack{a\in\mathcal S_3\\w<1/2}}xyw\dd\nu_3\\
 &=16\left(\int_0^{1/4}\int_{1/2-x}^{(1-x)/2}\dd y\dd x
       +\int_{1/4}^{1/3}\int_x^{(1-x)/2}\dd y\dd x\right)\\
 &=\frac13.
 \end{aligned}
\end{equation}
For $w>1/2$ all subsets containing the index of $w$ give zero in
\eqref{eq:limiting-weight}, and $x+y=1-w<1/2$. The four remaining subsets give
\begin{equation}\label{eq:three-large-w-weight}
 \Delta_3=1-(1-2x)^2-(1-2y)^2+(1-2x-2y)^2=8xy .
\end{equation}
For $w>1/2$, write $y=1-w-x$. By \eqref{eq:ordered-simplex} and
\eqref{eq:lower-regions}, the conditions for $a\in\mathcal R_3$ are
$0<x<y<w$ and $2y>w$. Substituting for $y$ gives
\[
 \begin{aligned}
 x<y&\quad\Longleftrightarrow\quad x<(1-w)/2,\\
 y<w&\quad\Longleftrightarrow\quad x>1-2w,\\
 2y>w&\quad\Longleftrightarrow\quad x<1-3w/2.
 \end{aligned}
\]
Since $w>1/2$, we have $1-2w<0$ and $1-3w/2<(1-w)/2$. Therefore
\begin{equation}\label{eq:three-large-w-domain}
 a\in\mathcal R_3,\quad w>1/2
 \quad\Longleftrightarrow\quad
 1/2<w<2/3,\quad 0<x<1-3w/2.
\end{equation}
The change of variables $(x,y)\mapsto(x,w)=(x,1-x-y)$ has Jacobian of
absolute value $1$. By \eqref{eq:three-coordinate-measure} and
\eqref{eq:three-large-w-weight},
\begin{equation}\label{eq:three-large-w-density}
 \Delta_3\dd\nu_3(a)
 =\frac8w\dd x\dd w.
\end{equation}
For $0<x<1/2$,
\[
 \int_0^{1-x}\1_{y=1/2-x}\dd y=0.
\]
Hence \eqref{eq:three-coordinate-measure} gives
\[
 \nu_3(\{a\in\Sigma_3:w=1/2\})
 =\int_0^{1/2}\int_0^{1-x}
   \frac{\1_{y=1/2-x}}{xy(1-x-y)}\dd y\dd x=0.
\]
Splitting the integral at $w=1/2$ and applying \eqref{eq:three-small-w},
\eqref{eq:three-large-w-domain} and \eqref{eq:three-large-w-density}, we obtain
\begin{align*}
 \int_{\mathcal R_3}\Delta_3\dd\nu_3
 &=\int_{\substack{a\in\mathcal R_3\\w<1/2}}\Delta_3\dd\nu_3
   +\int_{\substack{a\in\mathcal R_3\\w>1/2}}\Delta_3\dd\nu_3\\
 &\ge\frac13+\int_{1/2}^{2/3}\int_0^{1-3w/2}\frac8w\dd x\dd w\\
 &=8\log(4/3)-\frac53 .\qedhere
\end{align*}
\end{proof}

\subsection{A Fourier representation of
  \texorpdfstring{$\Delta_{k,\tau}$}{\unichar{916}\string_\{k,\unichar{964}\}}
  and summability of the sieve integrals}

Fix $k\ge3$ and $a\in\Sigma_k$. Let $\xi_1,\ldots,\xi_k$ be
independent random variables, with $\xi_i$ uniform on $[0,a_i]$. Write
$H_a(s)=\Pr(\sum_i\xi_i\le s)$, and let $h_a$ denote the continuous
density of the centered sum $\sum_i(\xi_i-a_i/2)$. The following
representation follows from Fourier inversion for $h_a$.

\begin{lemma}\label{lem:representation}
Let $k\ge3$, $a\in\Sigma_k$ and $\tau>0$. Then
\begin{equation}\label{eq:phase-fourier}
 \Delta_{k,\tau}(a)=\frac{2^{k-1}}{\pi\tau^2}\int_0^\infty
 \Re\!\left(\mathrm{i}^{k-3}e^{\mathrm{i}(2\tau-1)v}\right)
           \prod_i\sin(a_iv)\frac{\dd v}{v^3}.
\end{equation}
\end{lemma}
\begin{proof}
We first compute the density.
The joint density is $1/\prod_i a_i$ on $\prod_i[0,a_i]$.
Integrating it over $\sum_i x_i\le s$ gives
\begin{equation}\label{eq:uniform-simplex-integral}
 H_a(s)=\frac1{\prod_i a_i}
 \int_{\substack{x_1,\ldots,x_k\ge0\\\sum_i x_i\le s}}
 \prod_{i=1}^k\bigl(1-\1_{x_i>a_i}\bigr)\dd x_1\cdots\dd x_k.
\end{equation}
Expanding the product in \eqref{eq:uniform-simplex-integral}, we obtain
\begin{equation}\label{eq:interval-indicator-expansion}
 \prod_{i=1}^k\bigl(1-\1_{x_i>a_i}\bigr)
 =\sum_{J\subseteq[k]}(-1)^{|J|}\prod_{j\in J}\1_{x_j>a_j}.
\end{equation}
For $m\ge1$ and $s\in\mathbb R$, write
\[
 \mathcal V_m(s)=\operatorname{vol}_m\{x\in[0,\infty)^m:
                                      x_1+\cdots+x_m\le s\}
\]
for the volume of the simplex. For $m=1$, we have
\[
 \mathcal V_1(s)=s_+.
\]
By induction, for every integer $m\ge2$, we have
\begin{equation}\label{eq:simplex-volume}
 \begin{aligned}[b]
 \mathcal V_m(s)
 &=\int_0^{s_+}\mathcal V_{m-1}(s-r)\dd r\\
 &=\frac1{(m-1)!}\int_0^{s_+}(s-r)_+^{m-1}\dd r
 =\frac{s_+^m}{m!}.
 \end{aligned}
\end{equation}
For $J\subseteq[k]$ and $x\in[0,\infty)^k$, set $u_j=x_j-a_j$
when $j\in J$, and $u_j=x_j$ otherwise. Then
\[
 \sum_{j=1}^k u_j=\sum_{j=1}^k x_j-a_J,\qquad
 \dd u_1\cdots\dd u_k=\dd x_1\cdots\dd x_k.
\]
For $j\in J$, the inequality $x_j>a_j$ becomes $u_j>0$. The other
coordinates satisfy $u_j\ge0$. Since each hyperplane $u_j=0$ has zero
$k$-dimensional volume, replacing $u_j>0$ by $u_j\ge0$ does not change
the volume. Hence the definition of $\mathcal V_k$ gives
\begin{equation}\label{eq:translated-volume}
 \operatorname{vol}_k\{x\in[0,\infty)^k:
 \textstyle\sum_i x_i\le s,\ x_j>a_j\text{ for every }j\in J\}
 =\mathcal V_k(s-a_J).
\end{equation}
Substituting \eqref{eq:interval-indicator-expansion} into
\eqref{eq:uniform-simplex-integral} and using
\eqref{eq:translated-volume} and \eqref{eq:simplex-volume}, we obtain
\begin{equation}\label{eq:uniform-sum-cdf}
 \begin{aligned}[b]
 H_a(s)
 &=\frac{1}{\prod_i a_i}\sum_{J\subseteq[k]}(-1)^{|J|}
        \mathcal V_k(s-a_J)\\
 &=\frac1{k!\prod_i a_i}\sum_{J\subseteq[k]}(-1)^{|J|}(s-a_J)_+^k .
 \end{aligned}
\end{equation}
For $0\le j\le k-2$, differentiating \eqref{eq:uniform-sum-cdf} gives
\begin{equation}\label{eq:uniform-sum-derivatives}
 H_a^{(j)}(s)=\frac{\sum_{J\subseteq[k]}(-1)^{|J|}(s-a_J)_+^{k-j}}
                     {(k-j)!\prod_i a_i}.
\end{equation}
Since $a\in\Sigma_k$, we have $\sum_i a_i=1$ and hence
\begin{equation}\label{eq:centered-random-sum}
 \sum_i(\xi_i-a_i/2)=\sum_i\xi_i-\tfrac12.
\end{equation}
Thus, for $x\in\mathbb R$, the distribution function of
$\sum_i(\xi_i-a_i/2)$ is given by
\[
 \Pr\!\left(\sum_i(\xi_i-a_i/2)\le x\right)
 =\Pr\!\left(\sum_i\xi_i\le x+\tfrac12\right)
 =H_a(x+\tfrac12).
\]
By \eqref{eq:uniform-sum-derivatives}, we know that $H_a\in C^{k-2}(\mathbb R)$.
Differentiating $x\mapsto H_a(x+1/2)$ therefore gives
\[
 h_a(x)=H_a'(x+\tfrac12),\qquad
 h_a^{(k-3)}(x)=H_a^{(k-2)}(x+\tfrac12).
\]
Combining \eqref{eq:delta-tau-definition} and
\eqref{eq:uniform-sum-derivatives} with $j=k-2$, we obtain
\begin{equation}\label{eq:spline}
 \begin{aligned}[b]
 \Delta_{k,\tau}(a)
 &=\frac1{\tau^2}\sum_{J\subseteq[k]}(-1)^{|J|}(\tau-a_J)_+^2\\
 &=\frac{2\prod_i a_i}{\tau^2}H_a^{(k-2)}(\tau)
  =\frac{2\prod_i a_i}{\tau^2}h_a^{(k-3)}(\tau-1/2).
 \end{aligned}
\end{equation}

We now use Fourier inversion to compute $h_a^{(k-3)}(\tau-1/2)$ in \eqref{eq:spline}.
The sum $\sum_i(\xi_i-a_i/2)$ is supported in $[-1/2,1/2]$. Hence
\begin{equation}\label{eq:centered-bounded-fourier}
 \begin{aligned}[b]
 \widehat h_a(t)
 &=\int_{-1/2}^{1/2}e^{-\mathrm{i}tx}h_a(x)\dd x\\
 &=\mathbb E\!\left[\exp\!\left(-\mathrm{i}t\sum_i(\xi_i-a_i/2)\right)\right]\\
 &=\frac1{\prod_i a_i}\int_0^{a_1}\!\cdots\!\int_0^{a_k}
       e^{-\mathrm{i}t\sum_i(x_i-a_i/2)}\dd x_k\cdots\dd x_1 .
 \end{aligned}
\end{equation}
In \eqref{eq:centered-bounded-fourier}, set $y_i=x_i-a_i/2$ for $1\le i\le k$.
Then $\dd x_i=\dd y_i$, and as $x_i$ ranges over $[0,a_i]$,
$y_i$ ranges over $[-a_i/2,a_i/2]$.
Since $e^{-\mathrm{i}t\sum_i y_i}=\prod_i e^{-\mathrm{i}t y_i}$,
Fubini's theorem gives, for $t\ne0$,
\begin{equation}\label{eq:centered-density-fourier}
 \begin{aligned}[b]
 \widehat h_a(t)
 &=\frac{1}{\prod_i a_i}
   \int_{-a_1/2}^{a_1/2}\!\cdots\!\int_{-a_k/2}^{a_k/2}
   e^{-\mathrm{i}t\sum_i y_i}\dd y_k\cdots\dd y_1\\
 &=\prod_{i=1}^k\left(\frac{1}{a_i}\int_{-a_i/2}^{a_i/2}
   e^{-\mathrm{i}t y_i}\dd y_i\right)\\
 &=\prod_{i=1}^k\frac{e^{\mathrm{i}a_it/2}-e^{-\mathrm{i}a_it/2}}
                       {\mathrm{i}a_it}
  =\prod_{i=1}^k\frac{\sin(a_it/2)}{a_it/2}.
 \end{aligned}
\end{equation}
At $t=0$ the normalized integrals equal $1$.

For $t\ne0$, \eqref{eq:centered-density-fourier} and
$|\sin u|\le\min(1,|u|)$ give
\begin{equation}\label{eq:fourier-pointwise-bound}
 |\widehat h_a(t)|\le\min\left(1,\frac{2^k}{|t|^k\prod_i a_i}\right),
\end{equation}
Moreover, integrating \eqref{eq:fourier-pointwise-bound} yields
\begin{equation}\label{eq:fourier-integrability}
 \int_{\mathbb R}(1+|t|^{k-3})|\widehat h_a(t)|\dd t
 \le4+\frac{2^{k+2}}{\prod_i a_i}\int_1^\infty t^{-3}\dd t<\infty .
\end{equation}

By \eqref{eq:fourier-integrability}, both $\widehat h_a$ and
$t^{k-3}\widehat h_a(t)$ are integrable. Fourier inversion
\cite[\S8.3]{Folland} gives
\[
 h_a(x)=\frac1{2\pi}\int_{\mathbb R}e^{\mathrm{i}tx}\widehat h_a(t)\dd t.
\]
Since $\widehat h_a$ is real and even by \eqref{eq:centered-density-fourier},
differentiation under the integral sign gives
\begin{equation}\label{eq:inverted-centered-density}
 \begin{aligned}[b]
 h_a^{(k-3)}(x)
 &=\frac1{2\pi}\int_{\mathbb R}(\mathrm{i}t)^{k-3}
       e^{\mathrm{i}tx}\widehat h_a(t)\dd t\\
 &=\frac1\pi\int_0^\infty t^{k-3}
       \Re(\mathrm{i}^{k-3}e^{\mathrm{i}tx})\widehat h_a(t)\dd t\\
 &=\frac{2^k}{\pi\prod_i a_i}\int_0^\infty
   \Re(\mathrm{i}^{k-3}e^{\mathrm{i}tx})
     \prod_i\sin(a_it/2)\frac{\dd t}{t^3}.
 \end{aligned}
\end{equation}
In \eqref{eq:inverted-centered-density} take $x=\tau-1/2$ and set $t=2v$,
so $\dd t/t^3=\dd v/(4v^3)$. Inserting the resulting integral for
$h_a^{(k-3)}(\tau-1/2)$ into \eqref{eq:spline} proves \eqref{eq:phase-fourier}.
\end{proof}

\begin{corollary}\label{cor:odd-fourier}
For odd $k\ge3$ and $a\in\Sigma_k$,
\begin{equation}\label{eq:QFourier}
 \Delta_k(a)=(-1)^{(k-3)/2}\frac{2^{k+1}}{\pi}
             \int_0^\infty\prod_i\sin(a_it)\frac{\dd t}{t^3}.
\end{equation}
\end{corollary}
\begin{proof}
For $\tau=1/2$ and odd $k$, we have
\[
 e^{\mathrm{i}(2\tau-1)v}=1,\qquad
 \mathrm{i}^{k-3}=(-1)^{(k-3)/2},\qquad
 \frac{2^{k-1}}{\pi\tau^2}=\frac{2^{k+1}}{\pi}.
\]
Hence \eqref{eq:phase-fourier} gives \eqref{eq:QFourier}.
\end{proof}

For $u>0$, put
\begin{equation}\label{eq:laplace-absolute}
 A(u)=\int_0^\infty e^{-ux}\frac{|\sin x|}{x}\dd x.
\end{equation}
The Fourier representation \eqref{eq:phase-fourier} will be used to prove
the following lemma.

\begin{lemma}\label{lem:weight-limit}
Let $I_k$ be defined by \eqref{eq:Ik-Jk}. Then
\[
 \sum_{k\ge2}I_k<\infty
\]
and
\begin{equation}\label{eq:critical-limit}
 \lim_{\epsilon\to0^+}\sum_{k\ge2}\int_{\mathcal S_k}
             |F_{k,\epsilon}-\Delta_k|\dd\nu_k=0 .
\end{equation}
\end{lemma}
\begin{proof}
We first give a bound for $|\Delta_{k,\tau}|$ which is uniform for
$1/4\le\tau\le1/2$. Put $G_2(a)=8a_1a_2$ and, for $k\ge3$, let
\[
 G_k(a)=\frac{2^{k+1}}{\pi}\int_0^\infty
          \prod_{i=1}^k|\sin(a_iv)|\frac{\dd v}{v^3}.
\]
For $k=2$, Lemma~\ref{lem:finite-difference} and \eqref{eq:fd-bound} give
\[
 0\le\Delta_{2,\tau}(a)
 =\left(\nabla_{a_1/\tau}\nabla_{a_2/\tau}\Phi\right)(1)
 \le\frac{2a_1a_2}{\tau^2}.
\]
Combining this with \eqref{eq:phase-fourier} for $k\ge3$, we obtain
\begin{equation}\label{eq:majorant-pointwise}
 |\Delta_{k,\tau}(a)|\le\frac{G_k(a)}{4\tau^2}\le4G_k(a)
 \qquad(k\ge2,\ a\in\Sigma_k,\ 1/4\le\tau\le1/2).
\end{equation}

We next integrate $G_k$ over $\mathcal S_k$. Set $x_i=va_i$ for
$a\in\Sigma_k$ and $v>0$. This gives a bijection onto $(0,\infty)^k$,
with inverse $v=\sum_i x_i$ and $a_i=x_i/v$. By
\eqref{eq:simplex-density} and \eqref{eq:log-coordinate-jacobian},
\begin{equation}\label{eq:radial-volume}
 \dd x_1\cdots\dd x_k=v^{k-1}\dd a\dd v,\qquad
 \prod_{i=1}^k\frac{\dd x_i}{x_i}=\dd\nu_k(a)\frac{\dd v}{v}.
\end{equation}
Permuting the $x_i$ leaves both $\prod_i(\dd x_i/x_i)$ and $v$ unchanged.
Integrating the second identity in \eqref{eq:radial-volume} over $1<v<e$,
we see that $\nu_k$ is invariant under permutations of the coordinates.
The $k!$ permutations of $\mathcal S_k$ partition $\Sigma_k$ up to the
hyperplanes $a_i=a_j$ with $i\ne j$, which have $\nu_k$-measure zero by
\eqref{eq:simplex-density}. Thus, for every nonnegative symmetric
measurable function $H$,
\begin{equation}\label{eq:ordered-simplex-partition}
 \int_{\mathcal S_k}H\dd\nu_k=\frac1{k!}\int_{\Sigma_k}H\dd\nu_k.
\end{equation}
For $k\ge3$, we apply \eqref{eq:radial-volume} and
\eqref{eq:ordered-simplex-partition} to $G_k$. Using
$v^{-2}=\int_0^\infty u e^{-uv}\dd u$ and Tonelli's theorem, we obtain
\begin{equation}\label{eq:majorant-laplace-integral}
 \begin{aligned}[b]
 \int_{\mathcal S_k}G_k\dd\nu_k
 &=\frac{2^{k+1}}{\pi k!}\int_{(0,\infty)^k}
 \frac{1}{(\sum_i x_i)^2}\prod_i\left(|\sin x_i|\frac{\dd x_i}{x_i}\right)\\
 &=\frac{2^{k+1}}{\pi k!}\int_0^\infty uA(u)^k\dd u.
 \end{aligned}
\end{equation}

Since $|\sin x|\le x$ for $x\ge0$, we have $A(u)\le1/u$.
To estimate $A(u)$ near zero, we use
\[
 |\sin x|\le\frac{1+\sin^2x}{2}=\frac{3-\cos(2x)}4.
\]
For $u>0$, exponential decay justifies differentiation under the integral
sign in \eqref{eq:laplace-absolute}. Thus
\[
 -A'(u)=\int_0^\infty e^{-ux}|\sin x|\dd x
 \le\frac{3}{4u}-\frac{u}{4(u^2+4)}\le\frac{3}{4u}.
\]
Integrating from $u$ to $1$ and using $A(1)\le1$, we obtain
\[
 A(u)\le1+\frac34\log(1/u)\qquad(0<u\le1).
\]
For $u\ge1$ we have $A(u)\le1$, so the exponential series gives
$\sum_{k\ge3}(2A(u))^k/k!\ll A(u)^3$. Hence
\[
 u\sum_{k\ge3}\frac{(2A(u))^k}{k!}
 \ll\begin{cases}
 u e^{2A(u)}\ll u^{-1/2},&0<u\le1,\\
 u A(u)^3\ll u^{-2},&u\ge1.
 \end{cases}
\]
Since $\int_{\mathcal S_2}G_2\dd\nu_2=8\int_0^{1/2}\dd a_1=4$,
we sum \eqref{eq:majorant-laplace-integral} and apply Tonelli's theorem to obtain
\begin{equation}\label{eq:majorant-integral}
 \sum_{k\ge2}\int_{\mathcal S_k}G_k\dd\nu_k
 =4+\frac2\pi\int_0^\infty u\sum_{k\ge3}\frac{(2A(u))^k}{k!}\dd u<\infty.
\end{equation}
Taking $\tau=1/2$ in \eqref{eq:majorant-pointwise}, we deduce that
$\sum_{k\ge2}I_k<\infty$.

Finally, fix $k\ge2$ and $a\in\mathcal S_k$. For $0<\epsilon<m(a)$,
\eqref{eq:approx-weight-definition} gives $F_{k,\epsilon}(a)=\Delta_{k,\theta}(a)$.
Since $\theta\to1/2$ as $\epsilon\to0^+$ and $\Delta_{k,\tau}(a)$ is
continuous in $\tau>0$ by \eqref{eq:delta-tau-definition}, we have
\[
 \lim_{\epsilon\to0^+}F_{k,\epsilon}(a)=\Delta_k(a).
\]
Moreover, $1/4\le\theta<1/2$, so \eqref{eq:majorant-pointwise} gives
$|F_{k,\epsilon}(a)-\Delta_k(a)|\le8G_k(a)$.
In view of \eqref{eq:majorant-integral}, the dominated convergence theorem on the disjoint union
$\bigcup_{k\ge2}\mathcal S_k$, equipped with the measure $\nu_k$ on each component,
gives \eqref{eq:critical-limit}.
\end{proof}

\subsection{Upper bounds for \texorpdfstring{$I_5$ and $\sum_{j\ge3}I_{2j+1}$}
  {I\unichar{8325} and \unichar{8721}\string_\{j\unichar{8805}3\}I\string_\{2j+1\}}}\label{subsec:comparison-integrals}

Recall the definition $I_k=\int_{\mathcal S_k}|\Delta_k|\dd\nu_k$
in \eqref{eq:Ik-Jk}. To bound $I_5$, we prove that $\Delta_5\le0$ and
derive a one-dimensional integral formula for it.

We use the classical bounds
\begin{equation}\label{eq:rational-pi}
 \pi_-:=\frac{157}{50}<\pi<\frac{355}{113}=:\pi_+ .
\end{equation}

\Needspace{9\baselineskip}
\begin{lemma}\label{lem:fifth}
With $I_5$ as in \eqref{eq:Ik-Jk}, one has
\[
 I_5<0.147.
\]
\end{lemma}
\begin{proof}
Fix $a\in\Sigma_5$. We first prove that $\Delta_5(a)\le0$.
Let $f$ be an even probability density, nonincreasing on $[0,\infty)$.
For $\delta>0$, its convolution with the uniform density on
$[-\delta,\delta]$ is the even, locally absolutely continuous function
\[
 f_\delta(x)=\frac1{2\delta}\int_{x-\delta}^{x+\delta}f(t)\dd t.
\]
For almost every $x>0$, evenness and monotonicity give
\[
 f_\delta'(x)=\frac{f(x+\delta)-f(x-\delta)}{2\delta}
 =\frac{f(x+\delta)-f(|x-\delta|)}{2\delta}\le0.
\]
By absolute continuity, $f_\delta$ is also nonincreasing on $[0,\infty)$.

For $1\le i\le5$, the density of $\xi_i-a_i/2$ is
\[
 \rho_i(x)=a_i^{-1}\1_{[-a_i/2,a_i/2]}(x).
\]
Starting with $\rho_1$
and applying the preceding argument successively with $\delta=a_j/2$
for \mbox{$2\le j\le5$}, we see that $\rho_1*\cdots*\rho_5$ is continuous,
even and nonincreasing on $[0,\infty)$. By independence, this convolution
and $h_a$ are continuous densities of the same sum, so they agree
everywhere. Hence $h_a$ attains its maximum at zero. Since
$h_a\in C^2(\mathbb R)$ by \eqref{eq:uniform-sum-derivatives}, we have
$h_a''(0)\le0$. Taking $(k,\tau)=(5,1/2)$ in \eqref{eq:spline}, we obtain
\[
 \Delta_5(a)=8\left(\prod_{i=1}^5 a_i\right)h_a''(0)\le0.
\]

By \eqref{eq:majorant-laplace-integral} and \eqref{eq:majorant-integral},
$\int_0^\infty uA(u)^5\dd u<\infty$. Thus Fubini's theorem allows us
to repeat the calculation in \eqref{eq:majorant-laplace-integral} with
$\sin x_i$ in place of $|\sin x_i|$. By
\eqref{eq:QFourier} and \eqref{eq:ordered-simplex-partition},
\begin{equation}\label{eq:fifth-laplace-integral}
 \begin{aligned}[b]
 I_5&=-\frac1{5!}\int_{\Sigma_5}\Delta_5\dd\nu_5\\
 &=\frac{64}{\pi\,5!}\int_0^\infty u
 \left(\int_0^\infty e^{-ux}\frac{\sin x}{x}\dd x\right)^5\dd u.
 \end{aligned}
\end{equation}
The inner integral is bounded in absolute value by $A(u)\le1/u$.
For $u>0$, differentiation under the integral sign, justified as in the
proof of Lemma~\ref{lem:weight-limit}, gives
\[
 \frac{\dd}{\dd u}\int_0^\infty e^{-ux}\frac{\sin x}{x}\dd x
 =-\int_0^\infty e^{-ux}\sin x\dd x=-\frac{1}{1+u^2}.
\]
Since the inner integral tends to zero as $u\to\infty$, it equals
$s(u)=\arctan(1/u)$. The bound $0<s(u)\le\min(\pi/2,1/u)$ gives
$u^2s(u)^5\to0$ at both endpoints. Integrating by parts in
\eqref{eq:fifth-laplace-integral} and then setting $u=\cot s$, we obtain
\begin{equation}\label{eq:signed-integrals}
 \begin{aligned}[b]
 I_5&=\frac{64}{\pi\,5!}\int_0^\infty us(u)^5\dd u
 =\frac{64}{\pi\,5!}\frac52\int_0^\infty\frac{u^2s(u)^4}{1+u^2}\dd u\\
 &=\frac4{3\pi}\int_0^{\pi/2}s^2(s\cot s)^2\dd s.
 \end{aligned}
\end{equation}

For $0<s\le\pi/2$, put $R(s)=1-s\cot s$ and set $R(0)=0$ by continuity.
Direct differentiation gives $(sR(s))'=s^2+R(s)^2$. Integrating from
$0$ to $s$, we obtain
\[
 R(s)=\frac{s^2}{3}+\frac1s\int_0^sR(t)^2\dd t\ge\frac{s^2}{3}.
\]
Substituting this lower bound into the integral gives
\[
 R(s)\ge\frac{s^2}{3}+\frac1s\int_0^s\frac{t^4}{9}\dd t
 =\frac{s^2}{3}+\frac{s^4}{45}.
\]
Since $\cot s\ge0$ on $(0,\pi/2]$, it follows that
\begin{equation}\label{eq:cotangent-polynomial-bound}
 0\le s\cot s\le 1-\frac{s^2}{3}-\frac{s^4}{45}.
\end{equation}
We insert \eqref{eq:cotangent-polynomial-bound} into \eqref{eq:signed-integrals}.
Since the resulting integrand is nonnegative, \eqref{eq:rational-pi} gives
\begin{align*}
 I_5&\le\frac4{3\pi_-}\int_0^{\pi_+/2}s^2
        \left(1-\frac{s^2}{3}-\frac{s^4}{45}\right)^2\dd s\\
 &=\frac4{3\pi_-}\left[
       \frac{s^3}{3}-\frac{2s^5}{15}+\frac{s^7}{105}
       +\frac{2s^9}{1215}+\frac{s^{11}}{22275}
     \right]_0^{\pi_+/2}
 <0.147.\qedhere
\end{align*}
\end{proof}

For odd $k\ge7$
we bound $I_k$ by a second moment and sum the resulting majorants.

\begin{lemma}\label{lem:odd-tail}
With $I_k$ defined by \eqref{eq:Ik-Jk},
\[
 \sum_{j=3}^\infty I_{2j+1}<0.157.
\]
\end{lemma}
\begin{proof}
Fix an odd $k\ge7$, let $\alpha=4/k\in(0,1)$, and set
\[
 \mathcal Q_k=\int_{\Sigma_k}\Delta_k(a)^2\prod_{i=1}^k a_i^{-1-\alpha}\dd a.
\]
The integral in \eqref{eq:QFourier} converges absolutely for each
$a\in\Sigma_k$, since the integrand is $O(t^{k-3})$ at zero and
$O(t^{-3})$ at infinity. We square \eqref{eq:QFourier} and use symmetry
in the two integration variables $s,t$ to restrict the integral to
$0<s<t$ with a factor of $2$.

Set $s=ut$ and $x_i=ta_i$. Then $0<u<1$, $x\in(0,\infty)^k$
and $t=\sum_i x_i$. By \eqref{eq:radial-volume} and $k\alpha=4$,
\[
 \frac{\dd s\dd t}{s^3t^3}\prod_i a_i^{-1-\alpha}\dd a
 =\frac{\dd u}{u^3}\,t^{k\alpha-4}\prod_i\frac{\dd x_i}{x_i^{1+\alpha}}
 =\frac{\dd u}{u^3}\prod_i\frac{\dd x_i}{x_i^{1+\alpha}}.
\]
For $0<u<1$, we have
\[
 \int_0^\infty|\sin x\sin(ux)|\frac{\dd x}{x^{1+\alpha}}
 \le u\int_0^{1/u}x^{-\alpha}\dd x+\int_{1/u}^\infty x^{-1-\alpha}\dd x
 =\frac{u^\alpha}{\alpha(1-\alpha)}.
\]
Thus, by Tonelli's theorem,
\[
 \int_0^1\int_{(0,\infty)^k}
 \prod_i\left(|\sin x_i\sin(ux_i)|\frac{\dd x_i}{x_i^{1+\alpha}}\right)
 \frac{\dd u}{u^3}
 \ll_k\int_0^1 u^{k\alpha-3}\dd u=\frac12.
\]
Hence Fubini's theorem gives
\begin{equation}\label{eq:odd-square}
 \mathcal Q_k=2\left(\frac{2^{k+1}}{\pi}\right)^2
 \int_0^1\mathcal K_\alpha(u)^k\frac{\dd u}{u^3},
 \qquad
 \mathcal K_\alpha(u)=\int_0^\infty\sin x\sin(ux)\frac{\dd x}{x^{1+\alpha}}.
\end{equation}

We next evaluate $\mathcal K_\alpha(u)$. Put
\[
 J_\alpha=\int_0^\infty(1-\cos x)\frac{\dd x}{x^{1+\alpha}}.
\]
By Euler's gamma integral \cite[(5.9.1)]{Olver2010} and Tonelli's theorem,
\[
 \begin{aligned}
 \Gamma(1+\alpha)J_\alpha
 &=\int_0^\infty v^\alpha\left(\int_0^\infty
              e^{-vx}(1-\cos x)\dd x\right)\dd v\\
 &=\int_0^\infty v^\alpha\left(\frac1v-\frac{v}{1+v^2}\right)\dd v
 =\int_0^\infty\frac{v^{\alpha-1}}{1+v^2}\dd v.
 \end{aligned}
\]
Setting $y=v^2/(1+v^2)$ and applying the beta integral and Euler's
reflection formula \cite[(5.12.1), (5.5.3)]{Olver2010}, we obtain
\[
 \Gamma(1+\alpha)J_\alpha
 =\frac12\,\mathrm B\left(\frac\alpha2,1-\frac\alpha2\right)
 =\frac{\pi}{2\sin(\pi\alpha/2)}.
\]
For $\lambda>0$, a change of variables gives
$\int_0^\infty(1-\cos(\lambda x))x^{-1-\alpha}\dd x=\lambda^\alpha J_\alpha$.
Using this identity with $\lambda=1\pm u$ and
$2\sin x\sin(ux)=\cos((1-u)x)-\cos((1+u)x)$, we obtain
\begin{equation}\label{eq:scaled-odd-kernel}
 \begin{aligned}[b]
 \Gamma(\alpha)\mathcal K_\alpha(u)
 &=b(\alpha)\big((1+u)^\alpha-(1-u)^\alpha\big),\\
 b(\alpha)&:=\frac{\Gamma(\alpha)J_\alpha}{2}
 =\frac{\pi}{4\alpha\sin(\pi\alpha/2)}.
 \end{aligned}
\end{equation}

By \eqref{eq:ordered-simplex-partition} and Cauchy--Schwarz,
\begin{equation}\label{eq:odd-cauchy-schwarz}
 \begin{aligned}[b]
 (k!I_k)^2
 &=\left(\int_{\Sigma_k}|\Delta_k|\prod_i a_i^{-(1+\alpha)/2}
                  \prod_i a_i^{(\alpha-1)/2}\dd a\right)^2\\
 &\le\mathcal Q_k\int_{\Sigma_k}\prod_i a_i^{\alpha-1}\dd a
 =\mathcal Q_k\,\frac{\Gamma(\alpha)^k}{6}.
 \end{aligned}
\end{equation}
The last equality follows from the Dirichlet integral
\cite[(5.14.2)]{Olver2010}, since $k\alpha=4$ and $\Gamma(4)=6$.
Substituting \eqref{eq:odd-square} and \eqref{eq:scaled-odd-kernel}
into \eqref{eq:odd-cauchy-schwarz}, we obtain
\begin{equation}\label{eq:odd-power-bound}
 I_k^2\le\left(\frac{2^{k+1}}{\pi k!}\right)^2
 \frac{b(4/k)^k}{3}\int_0^1\big((1+u)^\alpha-(1-u)^\alpha\big)^k
 \frac{\dd u}{u^3}.
\end{equation}

In \eqref{eq:odd-power-bound} set $y=((1-u)/(1+u))^{4/k}$, so that
$u=(1-y^{k/4})/(1+y^{k/4})$. Then
\[
 -\frac{\dd u}{\dd y}=\frac{k\,y^{k/4-1}}{2(1+y^{k/4})^2},\qquad
 \big((1+u)^\alpha-(1-u)^\alpha\big)^k
 =\frac{16(1-y)^k}{(1+y^{k/4})^4}.
\]
For $0<y<1$, we have
\[
 0\le(1-y^{k/2})^{-3}-1
 \le\frac{3y^{k/2}}{(1-y^{k/2})^3}
 \le\frac{3y^{k/2}}{(1-y)^3}.
\]
Consequently,
\begin{equation}\label{eq:odd-beta-bound}
 \begin{aligned}[b]
 \int_0^1\big((1+u)^\alpha-(1-u)^\alpha\big)^k\frac{\dd u}{u^3}
 &=8k\int_0^1\frac{y^{k/4-1}(1-y)^k}{(1-y^{k/2})^3}\dd y\\
 &\le8k\big\{\mathrm B(k/4,k+1)+3\mathrm B(3k/4,k-2)\big\}
 =:z_k.
 \end{aligned}
\end{equation}
Since $\sin x\ge x-x^3/6$ for $x\ge0$ and $\pi^2<10$ by
\eqref{eq:rational-pi}, we have
\[
 b(4/k)=\frac{k^2}{32}\frac{2\pi/k}{\sin(2\pi/k)}
 \le\frac{k^2}{32(1-c/k^2)},
\]
where $c=\frac{20}{3}$.
Combining this with \eqref{eq:odd-power-bound} and \eqref{eq:odd-beta-bound}
and using $\pi>\pi_-$, we obtain
\begin{equation}\label{eq:odd-majorant}
 I_k\le I_k^+:=
 \frac{2^{k+1}}{\pi_- k!}
 \left(\frac{k^2}{32}\right)^{k/2} V_k\sqrt{\frac{z_k}{3}},
\end{equation}
where $V_k=(1-c/k^2)^{-k/2}$.

We now show that $I_{k+2}^+<I_k^+/2$. Replacing $k$ by $k+2$ in the two
beta integrals defining $z_k/(8k)$ multiplies their integrands by
$\sqrt y(1-y)^2$ and $y^{3/2}(1-y)^2$, respectively.
Both factors are bounded by $\sqrt y(1-y)^2$, which attains its maximum
at $y=1/5$. Hence
\begin{equation}\label{eq:odd-beta-ratio}
 \frac{z_{k+2}}{z_k}\le\left(1+\frac2k\right)\frac{16}{25\sqrt5}.
\end{equation}
Also,
\[
 2\log V_k=\int_0^c\frac{k}{k^2-t}\dd t,\qquad
 (k+1)\log(1+2/k)=2\int_0^1\frac{\dd t}{1-t^2/(k+1)^2}.
\]
The second identity follows by pairing $t$ with $-t$ in
$\int_{-1}^1\frac{k+1}{k+1+t}\dd t$. Both integrands in the display
decrease with $k$ for $t>0$, so $V_k$ and $(1+2/k)^{k+1}$ decrease with $k$.
Taking the quotient in \eqref{eq:odd-majorant} and using
\eqref{eq:odd-beta-ratio} and $\sqrt{k(k+2)}\le k+1$, we obtain
\begin{equation}\label{eq:odd-geometric-ratio}
 \begin{aligned}[b]
 \frac{I_{k+2}^+}{I_k^+}
 &=\frac18\,\frac{k+2}{k+1}\left(1+\frac2k\right)^k
   \frac{V_{k+2}}{V_k}\sqrt{\frac{z_{k+2}}{z_k}}\\
 &\le\frac18\sqrt{\frac{16}{25\sqrt5}}\,\frac{k+2}{k+1}
 \left(1+\frac2k\right)^{k+1/2}\\
 &\le\frac18\sqrt{\frac{16}{25\sqrt5}}\left(1+\frac2k\right)^{k+1}
 <\frac12.
 \end{aligned}
\end{equation}

Finally, for $x>0$ and every integer $n\ge1$, we have
$\mathrm B(x,n)=(n-1)!/\prod_{r=0}^{n-1}(x+r)$.
Using this formula in \eqref{eq:odd-beta-bound}, we obtain
$z_7<1.4731$ and $z_9<0.42325$. Substituting these bounds and
$\pi_-=157/50$ into \eqref{eq:odd-majorant} gives
\[
 10^6(I_7^+)^2<7060<85^2,\qquad 10^6(I_9^+)^2<1053<33^2.
\]
By \eqref{eq:odd-geometric-ratio}, $I_{9+2m}^+\le2^{-m}I_9^+$ for $m\ge0$.
Thus
\[
 \sum_{j=3}^\infty I_{2j+1}
 \le I_7^++2I_9^+<0.085+2(0.033)=0.151<0.157.\qedhere
\]
\end{proof}

We are now ready to prove Proposition~\ref{prop:comparison}.

\begin{proof}[Proof of Proposition~\ref{prop:comparison}]
The series in \eqref{eq:limiting-gap} converges absolutely since
$1\le c_k\le2$ and $\sum_{k\ge2} I_k<\infty$ by
Lemma~\ref{lem:weight-limit}. For $k\ge4$, Lemma~\ref{lem:vanish}
gives $c_k|\Delta_k|=|\Delta_k|$ and $I_{2j}=0$ for $j\ge2$.
For $k=2,3$, the inequality $|\Delta_k|\ge\Delta_k$ allows us to
apply Lemmas~\ref{lem:lower-two} and~\ref{lem:lower-three}. Hence the
left-hand side of \eqref{eq:limiting-gap} is bounded below by
\begin{equation}\label{eq:comparison-lower-integrals}
 \frac{2\kappa_2}{7}+\kappa_3\!\left(8\log(4/3)-\frac53\right)
       -I_5-\sum_{j\ge3}I_{2j+1}.
\end{equation}
For $u=1/7$,
\begin{equation}\label{eq:log-four-thirds}
 \log(4/3)=2\int_0^u\frac{\dd t}{1-t^2}
 =2\int_0^u\!\left(1+t^2+\frac{t^4}{1-t^2}\right)\dd t
 >2(u+u^3/3).
\end{equation}
Substituting \eqref{eq:log-four-thirds} and \eqref{eq:lower-constants}
in the first two terms of \eqref{eq:comparison-lower-integrals}, we obtain
\begin{equation}\label{eq:small-prime-integral-contribution}
 \begin{aligned}[b]
 \frac{2\kappa_2}{7}+\kappa_3\!\left(8\log(4/3)-\frac53\right)
 &>\frac8{63}+\frac27\!\left(16(u+u^3/3)-\frac53\right)\\
 &=\frac{6662}{21609}>0.308 .
 \end{aligned}
\end{equation}
Lemmas~\ref{lem:fifth} and~\ref{lem:odd-tail} bound the total
contribution from odd $k\ge5$ by
\begin{equation}\label{eq:odd-integral-contribution}
 I_5+\sum_{j\ge3}I_{2j+1}<0.147+0.157=0.304 .
\end{equation}
Use \eqref{eq:small-prime-integral-contribution} for the positive terms
in \eqref{eq:comparison-lower-integrals} and
\eqref{eq:odd-integral-contribution} for the terms to be subtracted.
The resulting lower bound is strictly greater than $0.308-0.304=1/250$,
which proves \eqref{eq:limiting-gap}.
\end{proof}

\section{A comparison of the absolute sieve sums}\label{sec:transfer}

In this section we prove Proposition~\ref{prop:layers} by comparing the
absolute sieve sums according to the number of prime factors.

\subsection{Approximation of the sieve weight}

For $k\ge2$ and $a\in\Sigma_k$, recall from \eqref{eq:delta-tau-definition}
and \eqref{eq:approx-weight-definition} that
\[
 F_{k,\epsilon}(a)=\1_{m(a)>\epsilon}\Delta_{k,\theta}(a),
\]
where
\[
 m(a)=\min_{1\le i\le k}a_i
\]
and
\[
 \Delta_{k,\theta}(a)=\sum_{J\subseteq[k]}(-1)^{|J|}
 \left(1-\frac{a_J}{\theta}\right)_+^2.
\]
For fixed $k$ and $\epsilon$, the following lemma uses $F_{k,\epsilon}$
to approximate the divisor weight in the prime-tuple sum. Define the compact set
\[
 K_{k,\epsilon}=\{a\in\Sigma_k:m(a)\ge\epsilon/2\}.
\]

\begin{lemma}\label{lem:layer-transfer}
Fix $\epsilon$ as in \eqref{eq:scales} and an integer $k\ge2$. As $X\to\infty$,
\begin{equation}\label{eq:layer-replace}
 M_{k,\epsilon}(X)=S_{k,X}(|F_{k,\epsilon}|,Y)+o_{k,\epsilon}(1).
\end{equation}
\end{lemma}
\begin{proof}
Let $X<n=p_1\cdots p_k\le2X$ with $p_1<\cdots<p_k$.
Put $a=\mathbf a(\boldsymbol p)$ and $r=\log n/\log X$. For $X\ge2$,
\begin{equation}\label{eq:layer-r-bound}
 0<r-1=\frac{\log(n/X)}{\log X}
 \le\frac{\log2}{\log X}\le1.
\end{equation}
For each $J\subseteq[k]$, we have
\begin{equation}\label{eq:layer-log-normalization}
 \begin{aligned}[b]
 \frac{\log(\prod_{i\in J}p_i)}{\theta\log X}
 &=\frac{\sum_{i\in J}\log p_i}{\theta\log X}\\
 &=\frac{\log n}{\theta\log X}\sum_{i\in J}a_i
  =\frac{a_J}{\theta/r}.
 \end{aligned}
\end{equation}
In particular, when $J=\varnothing$, we use
\[
 \prod_{i\in J}p_i=1.
\]
Since $p_1<\cdots<p_k$, $P^-(n)=p_1$ and $a_i=\log p_i/\log n$, we have
\[
 m(a)=a_1=\frac{\log P^-(n)}{\log n}.
\]
And the monotonicity of the logarithm together with the definition of $r$ gives
\begin{equation}\label{eq:layer-rough-condition}
 P^-(n)>X^\epsilon
 \quad\Longleftrightarrow\quad \log P^-(n)>\epsilon\log X
 \quad\Longleftrightarrow\quad m(a)>\epsilon/r.
\end{equation}
By \eqref{eq:weight} and \eqref{eq:divisor-weight-definition}, we shall get
\[
 W_{X,\epsilon}(n)
 =\1_{P^-(n)>X^\epsilon}\sum_{d\mid n}\mu(d)
  \left(1-\frac{\log d}{\theta\log X}\right)_+^2.
\]
For $J\subseteq[k]$, put $d=\prod_{i\in J}p_i$. Using
\eqref{eq:layer-log-normalization}, \eqref{eq:layer-rough-condition} and
\eqref{eq:delta-tau-definition}, we obtain
\[
 \begin{aligned}
 W_{X,\epsilon}(n)
 &=\1_{m(a)>\epsilon/r}\sum_{J\subseteq[k]}
   \mu\!\left(\prod_{i\in J}p_i\right)
   \left(1-\frac{a_J}{\theta/r}\right)_+^2\\
 &=\1_{m(a)>\epsilon/r}\Delta_{k,\theta/r}(a).
 \end{aligned}
\]
For $u,v\ge0$, we have
\begin{equation}\label{eq:layer-cutoff-lipschitz}
 |(1-u)_+^2-(1-v)_+^2|\le 2|u-v|.
\end{equation}
Each $i\in[k]$ belongs to $2^{k-1}$ subsets of $[k]$. Hence
\begin{equation}\label{eq:layer-subset-sum}
 \sum_{J\subseteq[k]}a_J
 =\sum_{i=1}^k a_i\sum_{J\subseteq[k]}\1_{i\in J}
 =2^{k-1}\sum_{i=1}^k a_i=2^{k-1}.
\end{equation}
By \eqref{eq:delta-tau-definition} and \eqref{eq:layer-cutoff-lipschitz}, we obtain
\begin{equation}\label{eq:layer-weight-difference}
 \begin{aligned}[b]
 |\Delta_{k,\theta/r}(a)-\Delta_{k,\theta}(a)|
 &\le\sum_{J\subseteq[k]}
 \left|(1-ra_J/\theta)_+^2-(1-a_J/\theta)_+^2\right|\\
 &\le\frac{2(r-1)}{\theta}\sum_{J\subseteq[k]}a_J\\
 &\le\frac{2^{k+2}\log2}{\log X}.
 \end{aligned}
\end{equation}
The last inequality follows from \eqref{eq:layer-subset-sum},
\eqref{eq:layer-r-bound} and $\theta\ge1/4$.

For $0<\eta<\epsilon/2$ put
\[
 B_\eta=\{a\in K_{k,\epsilon}:|m(a)-\epsilon|\le\eta\}.
\]
For $X$ sufficiently large, $\epsilon-\epsilon/r\le\epsilon(r-1)
\le\epsilon\log2/\log X<\eta$. Hence
\[
 \bigl|\1_{m(a)>\epsilon/r}-\1_{m(a)>\epsilon}\bigr|
 \le\1_{B_\eta}(a).
\]
Since $\epsilon/r>\epsilon-\eta>\epsilon/2$,
$\1_{m(a)>\epsilon/r}=\1_{m(a)>\epsilon}=0$ for
$a\notin K_{k,\epsilon}$. By \eqref{eq:delta-tau-definition},
$|\Delta_{k,\theta}(a)|\le2^k$. Together with
\eqref{eq:layer-weight-difference}, this gives
\begin{equation}\label{eq:pointwise-cutoff-error}
 \begin{aligned}[b]
 &\bigl||W_{X,\epsilon}(n)|-|F_{k,\epsilon}(a)|\bigr|\\
 &\quad\le \1_{m(a)>\epsilon/r}
   |\Delta_{k,\theta/r}(a)-\Delta_{k,\theta}(a)|\\
 &\qquad{}+\bigl|\1_{m(a)>\epsilon/r}-\1_{m(a)>\epsilon}\bigr|
   |\Delta_{k,\theta}(a)|\\
 &\quad\le \frac{2^{k+2}\log2}{\log X}\1_{K_{k,\epsilon}}(a)
   +2^k\1_{B_\eta}(a).
 \end{aligned}
\end{equation}
The relative boundaries of $K_{k,\epsilon}$ and $B_\eta$ lie in the
hyperplanes $a_i=\epsilon/2$ or $a_i=\epsilon\pm\eta$ and therefore have
$\nu_k$-measure zero. On $K_{k,\epsilon}\cap\mathcal S_k$, one has
$m(a)=a_1$ and $1/(a_1\cdots a_k)\le(2/\epsilon)^k$. Integrating in
$a_1,\ldots,a_{k-1}$ gives
\begin{equation}\label{eq:cutoff-compact-measure}
 \nu_k(K_{k,\epsilon}\cap\mathcal S_k)\le (2/\epsilon)^k.
\end{equation}
For $a\in B_\eta\cap\mathcal S_k$, we have
$\epsilon-\eta\le a_1\le\epsilon+\eta$. Hence
\begin{equation}\label{eq:cutoff-strip-measure}
 \nu_k(B_\eta\cap\mathcal S_k)\le(2/\epsilon)^k
 \int_{\epsilon-\eta}^{\epsilon+\eta}\dd a_1
 =2\eta(2/\epsilon)^k .
\end{equation}
In the sums below, write $n=p_1\cdots p_k$ and
$a=\mathbf a(\boldsymbol p)$. By \eqref{eq:absolute-layers},
\eqref{eq:test} and \eqref{eq:pointwise-cutoff-error},
\begin{equation}\label{eq:weighted-cutoff-sum}
 \begin{aligned}[b]
 \bigl|M_{k,\epsilon}(X)-S_{k,X}(|F_{k,\epsilon}|,Y)\bigr|
 &\le\frac{\log X}{X}
 \sum_{\substack{\boldsymbol p\in\mathcal N_k\\X<n\le2X}}
 g(n/X)Y(\boldsymbol p)
 \bigl||W_{X,\epsilon}(n)|-|F_{k,\epsilon}(a)|\bigr|\\
 &\le\frac{\log X}{X}
 \sum_{\substack{\boldsymbol p\in\mathcal N_k\\X<n\le2X}}
 g(n/X)Y(\boldsymbol p)\mathcal E_X(a),
 \end{aligned}
\end{equation}
where $\mathcal E_X(a)=
\frac{2^{k+2}\log2}{\log X}\1_{K_{k,\epsilon}}(a)+2^k\1_{B_\eta}(a)$.
By \eqref{eq:product}, $0\le Y(\boldsymbol p)\le2^k$. Hence
\eqref{eq:weighted-cutoff-sum} gives
\begin{equation}\label{eq:summed-cutoff-error}
 \begin{aligned}[b]
 |M_{k,\epsilon}(X)-S_{k,X}(|F_{k,\epsilon}|,Y)|
 &\le\frac{2^{2k+2}\log2}{\log X}S_{k,X}(\1_{K_{k,\epsilon}},1)
         +4^k S_{k,X}(\1_{B_\eta},1).
 \end{aligned}
\end{equation}
For fixed $\eta$ and $\epsilon$, we apply \eqref{eq:count} to
$\1_{K_{k,\epsilon}}$ and use \eqref{eq:cutoff-compact-measure} to obtain
\[
 \lim_{X\to\infty}S_{k,X}(\1_{K_{k,\epsilon}},1)
 =\int_{\mathcal S_k}\1_{K_{k,\epsilon}}\dd\nu_k
 =\nu_k(K_{k,\epsilon}\cap\mathcal S_k)\le(2/\epsilon)^k<\infty.
\]
It follows that
\[
 \lim_{X\to\infty}\frac{S_{k,X}(\1_{K_{k,\epsilon}},1)}{\log X}=0.
\]
Applying \eqref{eq:count} to $\1_{B_\eta}$ and using
\eqref{eq:cutoff-strip-measure} and \eqref{eq:summed-cutoff-error}, we obtain
\[
 \begin{aligned}
 \limsup_{X\to\infty}
 \bigl|M_{k,\epsilon}(X)-S_{k,X}(|F_{k,\epsilon}|,Y)\bigr|
 &\le4^k\lim_{X\to\infty}S_{k,X}(\1_{B_\eta},1)\\
 &=4^k\nu_k(B_\eta\cap\mathcal S_k)
 \le2\cdot4^k(2/\epsilon)^k\eta.
 \end{aligned}
\]
Letting $\eta\to0^+$ proves \eqref{eq:layer-replace}.
\end{proof}

\subsection{\texorpdfstring{Bounds for $M_{k,\epsilon}(X)$}
  {Bounds for M\string_\{k,\unichar{1013}\}(X)}}

We use the moment estimates in Propositions~\ref{prop:low-moments}
and~\ref{prop:high-moments} to bound the sum in \eqref{eq:layer-replace}
for $k=2,3$ and $k\ge4$, respectively.

\begin{lemma}\label{lem:layer-low}
Fix $\epsilon$ as in \eqref{eq:scales}. For $k=2,3$,
\begin{equation}\label{eq:fixed-layer-lower}
 \liminf_{X\to\infty}M_{k,\epsilon}(X)
 \ge\kappa_k\int_{\mathcal R_k}F_{k,\epsilon}\dd\nu_k.
\end{equation}
\end{lemma}
\begin{proof}
By Lemma~\ref{lem:finite-difference}, \eqref{eq:fd-bound} and
\eqref{eq:approx-weight-definition}, for $k=2,3$ one has
\begin{equation}\label{eq:lower-layer-positive-weight}
 F_{k,\epsilon}(a)
 =\1_{m(a)>\epsilon}
  \left(\prod_{i=1}^k\nabla_{a_i/\theta}\right)\Phi(1)\ge0.
\end{equation}
Set $\mathcal R_{k,\epsilon}=\mathcal R_k\cap\{a:m(a)>\epsilon\}$
and define
\begin{equation}\label{eq:lower-layer-phi-properties}
 \psi(a)=\1_{\mathcal R_k}(a)F_{k,\epsilon}(a)
        =\1_{\mathcal R_{k,\epsilon}}(a)\Delta_{k,\theta}(a).
\end{equation}
By \eqref{eq:lower-layer-positive-weight} and
\eqref{eq:lower-layer-phi-properties}, $0\le\psi\le |F_{k,\epsilon}|$.

For $\boldsymbol p\in\mathcal N_k$, write $n=p_1\cdots p_k$.
Since $g,Y\ge0$, \eqref{eq:test} gives, for $X\ge2$,
\[
 \begin{aligned}
 S_{k,X}(\psi,Y)
 &=\frac{\log X}{X}\sum_{\boldsymbol p\in\mathcal N_k}
   g(n/X)\psi(\mathbf a(\boldsymbol p))Y(\boldsymbol p)\\
 &\le\frac{\log X}{X}\sum_{\boldsymbol p\in\mathcal N_k}
   g(n/X)|F_{k,\epsilon}(\mathbf a(\boldsymbol p))|Y(\boldsymbol p)\\
 &=S_{k,X}(|F_{k,\epsilon}|,Y).
 \end{aligned}
\]
Using \eqref{eq:layer-replace}, we obtain
\begin{equation}\label{eq:lower-layer-liminf-comparison}
 \liminf_{X\to\infty} M_{k,\epsilon}(X)
 =\liminf_{X\to\infty}S_{k,X}(|F_{k,\epsilon}|,Y)
 \ge\liminf_{X\to\infty}S_{k,X}(\psi,Y).
\end{equation}
If $\mathcal R_{k,\epsilon}=\varnothing$, \eqref{eq:fixed-layer-lower}
holds trivially. We may therefore assume that $\mathcal R_{k,\epsilon}$ is nonempty.
By \eqref{eq:lower-regions},
$\mathcal R_{k,\epsilon}$ is open in $\Sigma_k$.
By \eqref{eq:delta-tau-definition} and \eqref{eq:lower-layer-phi-properties},
the function $\psi$ is bounded and compactly supported in $\Sigma_k$.
It is continuous on $\mathcal R_{k,\epsilon}$ and vanishes on
$\Sigma_k\setminus\mathcal R_{k,\epsilon}$.

Write $\partial_{\Sigma_k}$ for the boundary relative to $\Sigma_k$.
By \eqref{eq:lower-regions}, for $k=2,3$,
\begin{equation}\label{eq:lower-layer-boundary}
 \partial_{\Sigma_k}\mathcal R_{k,\epsilon}
 \subseteq \bigcup_{i=1}^k\{a\in\Sigma_k:a_i=\epsilon\}
 \cup\bigcup_{i=1}^{k-1}\{a\in\Sigma_k:a_i=a_{i+1}\}
 \cup\mathcal Z_k,
\end{equation}
where $\mathcal Z_2=\{a\in\Sigma_2:4a_1=3a_2\}$ and
$\mathcal Z_3=\{a\in\Sigma_3:2a_2=a_3\}$.
Each set on the right of \eqref{eq:lower-layer-boundary} has
$\nu_k$-measure zero.

\Needspace{8\baselineskip}
For nonnegative $\phi\in C_c(\Sigma_k)$ supported in
$\mathcal R_{k,\epsilon}$, \eqref{eq:low} gives
\[
 \liminf_{X\to\infty}S_{k,X}(\phi,Y)
 \ge\kappa_k\int_{\mathcal S_k}\phi\,\dd\nu_k.
\]
Since $0\le Y\le2^k$ by \eqref{eq:product}, we apply the lower-bound part of
Lemma~\ref{lem:cutoff} to $\psi$ with $U=\mathcal R_{k,\epsilon}$,
$V=Y$ and $c=\kappa_k$. This gives
\begin{equation}\label{eq:lower-layer-region-limit}
 \liminf_{X\to\infty}S_{k,X}(\psi,Y)
 \ge\kappa_k\int_{\mathcal S_k}\psi\dd\nu_k
 =\kappa_k\int_{\mathcal R_k}F_{k,\epsilon}\dd\nu_k .
\end{equation}
Equations \eqref{eq:lower-layer-liminf-comparison} and
\eqref{eq:lower-layer-region-limit} give \eqref{eq:fixed-layer-lower}.
\end{proof}

\begin{lemma}\label{lem:layer-high}
Fix $\epsilon$ as in \eqref{eq:scales} and an integer $k\ge4$. Then
\begin{equation}\label{eq:fixed-layer-upper}
 \limsup_{X\to\infty}M_{k,\epsilon}(X)
 \le\int_{\mathcal S_k}c_k|F_{k,\epsilon}|\dd\nu_k.
\end{equation}
\end{lemma}
\begin{proof}
Let $\mathcal C_k$ be the finite family of connected components of
$\mathcal S_k\setminus\mathcal H_k$ in \eqref{eq:cell-hyperplanes}.
For each $U\in\mathcal C_k$ put
\[
 U_\epsilon=U\cap\{m(a)>\epsilon\},\qquad
 \psi_U=\1_U|F_{k,\epsilon}|=\1_{U_\epsilon}|\Delta_{k,\theta}|.
\]
The function $\psi_U$ is continuous on $U_\epsilon$. We also have
\[
 0\le\psi_U\le2^k,\qquad
 \operatorname{supp}\psi_U\subseteq K_{k,\epsilon},\qquad
 \left.\psi_U\right|_{\Sigma_k\setminus U_\epsilon}=0.
\]
The boundary of $U_\epsilon$ in $\Sigma_k$ satisfies
\[
 \partial_{\Sigma_k}U_\epsilon\subseteq\partial_{\Sigma_k}U
 \cup\bigcup_{i=1}^k\{a\in\Sigma_k:a_i=\epsilon\}.
\]
By \eqref{eq:cell-hyperplanes} and \eqref{eq:simplex-density},
\[
 \nu_k(\partial_{\Sigma_k}U_\epsilon)=0.
\]
For nonnegative $\phi\in C_c(\Sigma_k)$ supported in $U_\epsilon$,
\eqref{eq:high-region} gives
\[
 \limsup_{X\to\infty}S_{k,X}(\phi,Y)
 \le\int_{\mathcal S_k}c_k\phi\,\dd\nu_k,
\]
where $c_k$ is defined immediately after \eqref{eq:high-region} and is
constant on $U$. We apply Lemma~\ref{lem:cutoff} to
$\psi_U$ when $U_\epsilon\ne\varnothing$. If $U_\epsilon=\varnothing$,
then $\psi_U=0$. In either case,
\begin{equation}\label{eq:component-moment-bound}
 \limsup_{X\to\infty} S_{k,X}(\psi_U,Y)
 \le\int_U c_k|F_{k,\epsilon}|\dd\nu_k .
\end{equation}
The remaining tuples satisfy $\mathbf a(\boldsymbol p)\in\mathcal H_k$.
The set $K_{k,\epsilon}\cap\mathcal H_k$ is compact and has $\nu_k$-measure
zero. By \eqref{eq:count},
\[
 \lim_{X\to\infty}S_{k,X}(\1_{K_{k,\epsilon}\cap\mathcal H_k},1)
 =\int_{\mathcal S_k}\1_{K_{k,\epsilon}\cap\mathcal H_k}\,\dd\nu_k=0.
\]
By \eqref{eq:product}, \eqref{eq:delta-tau-definition} and
\eqref{eq:approx-weight-definition}, for $\boldsymbol p\in\mathcal N_k$,
\[
 |F_{k,\epsilon}(\mathbf a(\boldsymbol p))|Y(\boldsymbol p)\le4^k.
\]
Hence
\begin{equation}\label{eq:component-wall-error}
 \begin{aligned}[b]
 0&\le S_{k,X}(|F_{k,\epsilon}|,Y)-\sum_{U\in\mathcal C_k}S_{k,X}(\psi_U,Y)\\
  &\le4^k S_{k,X}(\1_{K_{k,\epsilon}\cap\mathcal H_k},1)=o_{k,\epsilon}(1).
 \end{aligned}
\end{equation}
By \eqref{eq:layer-replace} and \eqref{eq:component-wall-error},
\[
 \limsup_{X\to\infty}M_{k,\epsilon}(X)
 \le\sum_{U\in\mathcal C_k}\limsup_{X\to\infty}S_{k,X}(\psi_U,Y).
\]
Summing \eqref{eq:component-moment-bound} over $U\in\mathcal C_k$ and
using $\nu_k(\mathcal H_k)=0$, we obtain
\[
 \limsup_{X\to\infty}M_{k,\epsilon}(X)
 \le\sum_{U\in\mathcal C_k}\int_U c_k|F_{k,\epsilon}|\dd\nu_k
 =\int_{\mathcal S_k} c_k|F_{k,\epsilon}|\dd\nu_k .\qedhere
\]
\end{proof}

We are now ready to prove Proposition~\ref{prop:layers}.

\begin{proof}[Proof of Proposition~\ref{prop:layers}]
Fix $\epsilon$ and put $k_0=\lceil2/\epsilon\rceil$.
For $k>k_0$, \eqref{eq:finite-layers} gives
\[
 M_{k,\epsilon}(X)=0.
\]
For $k>k_0$ and $a\in\Sigma_k$, we have $\min_i a_i\le1/k<\epsilon$. Hence
\eqref{eq:approx-weight-definition} yields
\[
 F_{k,\epsilon}(a)=0.
\]
Thus the sums in \eqref{eq:layer-excess} are finite for fixed $\epsilon$.
Moreover, $M_{1,\epsilon}(X)\ge0$. Applying \eqref{eq:fixed-layer-lower}
and \eqref{eq:fixed-layer-upper}, we obtain
\begin{equation}\label{eq:layer-finite-comparison}
 \begin{aligned}[b]
 &\liminf_{X\to\infty}
 \left(\sum_{k=1}^3M_{k,\epsilon}(X)-\sum_{k\ge4}M_{k,\epsilon}(X)\right)
 \ge \sum_{k=2}^3\liminf_{X\to\infty}M_{k,\epsilon}(X)
        -\sum_{k=4}^{k_0}\limsup_{X\to\infty}M_{k,\epsilon}(X)\\
 &\quad\ge\sum_{k=2}^3\kappa_k\int_{\mathcal R_k}|F_{k,\epsilon}|\dd\nu_k
          -\sum_{k\ge4}\int_{\mathcal S_k}c_k|F_{k,\epsilon}|\dd\nu_k .
 \end{aligned}
\end{equation}
By \eqref{eq:lower-layer-positive-weight}, $F_{k,\epsilon}\ge0$ for $k=2,3$.
As $\epsilon\to0^+$, \eqref{eq:critical-limit} gives
\[
 2\sum_{k\ge2}\int_{\mathcal S_k}|F_{k,\epsilon}-\Delta_k|\dd\nu_k
 \ \longrightarrow\ 0.
\]
Since $0<\kappa_2,\kappa_3<1$ and $c_k\le2$, it follows that
\[
 \lim_{\epsilon\to0^+}\left(
 \sum_{k=2}^3\kappa_k\int_{\mathcal R_k}|F_{k,\epsilon}|\dd\nu_k
 -\sum_{k\ge4}\int_{\mathcal S_k}c_k|F_{k,\epsilon}|\dd\nu_k
 \right)
 =\sum_{k=2}^3\kappa_k\int_{\mathcal R_k}|\Delta_k|\dd\nu_k
 -\sum_{k\ge4}\int_{\mathcal S_k}c_k|\Delta_k|\dd\nu_k.
\]
By \eqref{eq:layer-finite-comparison} and \eqref{eq:limiting-gap},
\[
 \liminf_{\epsilon\to0^+}\liminf_{X\to\infty}
 \left(\sum_{k=1}^3M_{k,\epsilon}(X)-\sum_{k\ge4}M_{k,\epsilon}(X)\right)
 >\frac1{250}.\qedhere
\]
\end{proof}

\section*{Acknowledgements}
The work of Jinghai Liu and Yu Zhang was supported by the National Key
Research and Development Program of China (Grant No.~2021YFA1000700).
The work of Guang Hu was supported by the Shandong Provincial Natural
Science Foundation (Grant No.~ZR2024QA184).

\section*{Use of artificial intelligence}
OpenAI Codex was used to assist with English-language editing, \LaTeX{}
typesetting, consistency checks, the drafting of numerical code, and the
organization and checking of proofs. The authors take full responsibility
for the mathematical statements, computations, and final text.

\Needspace{45\baselineskip}


\begin{thebibliography}{99}
\setlength{\itemsep}{1.3pt}\raggedright
\bibitem{Banks2026} W. D. Banks,
On the OpenAI proof that Landau--Siegel zeros do not exist,
\mbox{preprint (2026), \href{https://arxiv.org/abs/2610.15483v1}{\mbox{arXiv:2610.15483v1}}.}

\bibitem{DeshouillersIwaniec1982} J.-M. Deshouillers and H. Iwaniec,
Kloosterman sums and Fourier coefficients of cusp forms,
\emph{Invent. Math.} \mbox{\textbf{70} (1982),
\href{https://doi.org/10.1007/BF01390728}{219--288}.}

\bibitem{DM2019} S. Drappeau and J. Maynard,
Sign changes of Kloosterman sums and exceptional characters,
\emph{Proc. Amer. Math. Soc.}
\mbox{\textbf{147} (2019), \href{https://doi.org/10.1090/proc/14239}{61--75}.}

\bibitem{Folland} G. B. Folland,
\emph{Real Analysis: Modern Techniques and Their Applications},
2nd ed., John Wiley \& Sons, New York, 1999.

\bibitem{FordHalberstam2000} K. Ford and H. Halberstam,
The Brun--Hooley sieve,
\emph{J. Number Theory} \mbox{\textbf{81} (2000),
\href{https://doi.org/10.1006/jnth.1999.2479}{335--350}.}

\bibitem{FouvryIwaniec1992} \'E. Fouvry and H. Iwaniec,
The divisor function over arithmetic progressions,
with an appendix by N. M. Katz,
\emph{Acta Arith.} \mbox{\textbf{61} (1992),
\href{https://doi.org/10.4064/aa-61-3-271-287}{271--287}.}

\bibitem{FouvryKowalskiMichel2014} \'E. Fouvry, E. Kowalski and Ph. Michel,
Algebraic trace functions over the primes,
\emph{Duke Math. J.} \mbox{\textbf{163} (2014),
\href{https://doi.org/10.1215/00127094-2690587}{1683--1736}.}

\bibitem{FM2007} \'E. Fouvry and Ph. Michel,
Sur le changement de signe des sommes de Kloosterman,
\emph{Ann. of Math.} (2) \mbox{\textbf{165} (2007),
\href{https://doi.org/10.4007/annals.2007.165.675}{675--715}.}

\bibitem{Hooley1994} C. Hooley,
On an almost pure sieve,
\emph{Acta Arith.} \mbox{\textbf{66} (1994),
\href{https://doi.org/10.4064/aa-66-4-359-368}{359--368}.}

\bibitem{Katz1980} N. M. Katz,
\href{https://www.numdam.org/item/AST_1980__79__1_0/}{\emph{Sommes exponentielles}}, Ast\'erisque \textbf{79},
Soci\'et\'e Math\'ematique de France, Paris, 1980.

\bibitem{Kloosterman1926} H. D. Kloosterman,
On the representation of numbers in the form $ax^2+by^2+cz^2+dt^2$,
\emph{Acta Math.} \mbox{\textbf{49} (1926),
\href{https://doi.org/10.1007/BF02564120}{407--464}.}

\bibitem{Mat2011} K. Matom\"aki,
A note on signs of Kloosterman sums,
\emph{Bull. Soc. Math. France}
\mbox{\textbf{139} (2011), \href{https://doi.org/10.24033/bsmf.2609}{287--295}.}

\bibitem{MatXi} K. Matom\"aki and P. Xi,
Sign changes of Kloosterman sums,
preprint.

\bibitem{Mertens1874} F. Mertens,
Ein Beitrag zur analytischen Zahlentheorie,
\emph{J. Reine Angew. Math.} \mbox{\textbf{78} (1874),
\href{https://doi.org/10.1515/crll.1874.78.46}{46--62}.}

\bibitem{Michel1995} Ph. Michel,
Autour de la conjecture de Sato--Tate pour les sommes de Kloosterman~I,
\emph{Invent. Math.} \mbox{\textbf{121} (1995),
\href{https://doi.org/10.1007/BF01884290}{61--78}.}

\bibitem{Michel1998} Ph. Michel,
Autour de la conjecture de Sato--Tate pour les sommes de Kloosterman~II,
\emph{Duke Math. J.} \mbox{\textbf{92} (1998),
\href{https://doi.org/10.1215/S0012-7094-98-09205-5}{221--254}.}

\bibitem{Olver2010} F. W. J. Olver, D. W. Lozier, R. F. Boisvert and C. W. Clark (eds.),
\emph{NIST Handbook of Mathematical Functions},
Cambridge University Press, Cambridge, 2010.

\bibitem{OpenAI2026} OpenAI,
\href{https://github.com/openai/math/tree/main/preprints/Uniform-exclusion-of-Landau-Siegel-zeros-October-1-2026}{Uniform exclusion of Landau--Siegel zeros},
preprint (1 October 2026).

\bibitem{SF2009} J. Sivak-Fischler,
Crible asymptotique et sommes de Kloosterman,
\emph{Bull. Soc. Math. France}
\mbox{\textbf{137} (2009), \href{https://doi.org/10.24033/bsmf.2568}{1--62}.}

\bibitem{Xi2015} P. Xi,
Sign changes of Kloosterman sums with almost prime moduli,
\emph{Monatsh. Math.} \mbox{\textbf{177} (2015), \href{https://doi.org/10.1007/s00605-014-0653-z}{141--163}.}

\bibitem{Xi2018} P. Xi,
Sign changes of Kloosterman sums with almost prime moduli. II,
\emph{Int. Math. Res. Not. IMRN} \mbox{\textbf{2018}, \href{https://doi.org/10.1093/imrn/rnw276}{1200--1227}.}

\bibitem{Xi2022} P. Xi,
Sign changes of Kloosterman sums with almost prime moduli. II: Corrigendum,
\emph{Int. Math. Res. Not. IMRN} \mbox{\textbf{2022}, \href{https://doi.org/10.1093/imrn/rnaa179}{556--574}.}

\bibitem{Xiao2026} Y. Xiao,
Kloosterman sign changes with moduli having at most five prime factors,
\mbox{preprint (2026), \href{https://arxiv.org/abs/2607.10862v1}{\mbox{arXiv:2607.10862v1}}.}

\bibitem{XLII} Y. Xiao and H. Li,
Selberg sieve weights and sign changes of Kloosterman
sums. II. Square-free moduli with at most four prime factors,
\mbox{preprint (2026), \href{https://arxiv.org/abs/2609.24255v2}{\mbox{arXiv:2609.24255v2}}.}

\bibitem{ZZ2026} T. Zhang and M. Zhong,
Sign changes of Kloosterman sums with moduli having at most six prime factors,
\mbox{preprint (2026), \href{https://arxiv.org/abs/2411.13170v2}{\mbox{arXiv:2411.13170v2}}.}

\end{thebibliography}
\end{document}